\documentclass[a4paper]{amsart}
\usepackage[utf8]{inputenc}
\usepackage[T1]{fontenc}

\usepackage{times}
\usepackage{cancel}

\usepackage[pagebackref,colorlinks=true,pdfpagemode=none,urlcolor=blue,
linkcolor=blue,citecolor=blue]{hyperref}

\usepackage{amsmath,amsfonts,amssymb,amsthm}
\usepackage{amsthm, amssymb, amsmath, amsfonts, mathrsfs}

\usepackage{mathrsfs}
\usepackage{MnSymbol}
\usepackage{scalerel} 

\usepackage{color}
\usepackage{accents}

\usepackage{bbm}

\definecolor{labelkey}{gray}{.8}
\definecolor{refkey}{gray}{.8}

\definecolor{darkred}{rgb}{0.9,0.1,0.1}
\definecolor{darkgreen}{rgb}{0,0.5,0}

\newcommand{\tnorm}[1]{{\left\vert\kern-0.25ex\left\vert\kern-0.25ex\left\vert #1 
    \right\vert\kern-0.25ex\right\vert\kern-0.25ex\right\vert}}

\newtheorem{theorem}{Theorem}[section]
\newtheorem{lemma}[theorem]{Lemma}

\newtheorem{corollary}[theorem]{Corollary}
\newtheorem{proposition}[theorem]{Proposition}

\theoremstyle{remark}
\newtheorem{remark}[theorem]{Remark}

\renewenvironment{proof}[1][Proof]{ {\itshape \noindent {#1.}} }{$\Box$
\medskip}

\numberwithin{equation}{section}

\newcommand{\bw}{\mathbf{w}}
\newcommand{\bD}{\mathbf{D}}
\newcommand{\R}{\mathbb{R}}

\newcommand{\bZ}{\mathbb{Z}}

\newcommand{\La}{\Lambda}

\newcommand{\bba}{\mathbf a}
\newcommand{\bbb}{\mathbf b}

\newcommand{\bbH}{\mathbbm{H}}

\newcommand{\bbE}{\mathbb{E}}

\newcommand{\bbR}{\mathbb{R}}
\newcommand{\bbP}{\mathbb{P}}

\newcommand{\cal}{\mathcal}
\newcommand{\Om}{\Omega}
\newcommand{\om}{\omega}

\newcommand{\al}{\alpha}

\begin{document}
\title[Motions in a compressible random environment,
  Part I]{Motions in a compressible random environment\\
  Part I: Absolute continuity of the tracer position and the law of
  large numbers}
\author{Tomasz Komorowski}
\address{Tomasz Komorowski\\ IMPAN,  \'{S}niadeckich 8, 00-656, Warsaw, Poland
}
 \email{\tt tkomorowski@impan.pl}

\thanks{T.K acknowledges the support of
the NCN grant 2024/53/B/ST1/00286}

\maketitle

\begin{abstract}
   Suppose that  $\big(V(t,x)\big)_{(t,x)\in\bbR^{1+d}}$ is a zero mean, $\bbR^d$-valued, Gaussian random
field that is time stationary and spatially homogeneous. In the
present paper we consider the motion of a tracer in such a field. Its
trajectory $\big(x(t)\big)_{t\in\bbR}$ is the solution of  the equation
$\frac{dx(t)}{dt}=V(t,x(t))$, with $x(0)=0$. Most of the results in
the existing literature concern the case when the realizations of the
vector field are incompressible, i.e. $\nabla_x\cdot V(t,x)
:=\sum_{i=1}^d\partial_{x_i}V_i(t,x)\equiv0$. Under this assumption
the process $\big(V(t,x(t))\big)_{t\in\bbR}$ is stationary. The process need not be stationary
when $\nabla_x\cdot V(t,x)\not\equiv 0$. We consider this
case in the present paper. Under the assumption that the field
$\big(V(t,x)\big)_{(t,x)\in\bbR^{1+d}}$ is Markovian, its temporal
dynamics has spectral gap property and the spectrum is non-singular at
some point, we prove that the law of the
position of the tracer $x(t)$ is absolutely continuous with respect
to the Lebesgue measure and its density is almost everywhere strictly
positive. We also show the law of large numbers for $x(t)/t$, as
$t\to+\infty$. The central limit theorem is proven in our companion
paper \cite{K26b}.
\end{abstract}

\section{Introduction}

\label{sec1}

In the present paper we shall consider random
$d$-dimensional vector fields  that are Gaussian, Markovian 
and 
  mixing in time. More specifically,  suppose
that:
\begin{itemize}
\item[V 1)] $V: \R^{1+d}\times
\Omega\rightarrow \R^d$ is a zero mean, Gaussian  
field  
over a probability space $(\Om,{\cal F},\bbP)$,
\item[V 2)] the
co-variance matrix of the field is given by
\begin{equation}\label{4201}
R(t-s,x-y):=\bbE[V(t,x)\otimes V(s,y)]
\end{equation}
\[
=\int\limits_{\R^d}
\cos((x-y)\cdot k)\,e^{-\al(k)|t-s|}\hat{\Gamma}(k)\,dk,
\quad(t,x),(s,y)\in \R\times
\R^d.
\]

Here $\bbE$ is the expectation corresponding to 
$\bbP$ and 
   $\hat{\Gamma}(\cdot)$ 
is a certain continuous function taking values in
  the space ${\cal S}_+(d)$ consisting of all $d\times d$, real,
  symmetric, $d\times d$-positive matrices. We assume that it is even
  (i.e. $\hat\Gamma(-k)=\hat\Gamma(k)$, $k\in\R^d$) and
\begin{equation}\label{112101}
\int\limits_{\R^d}\,(1+|k|^2)^m\,\hat{\Gamma}(k)\,dk\,<+\infty,\quad\forall\,
m\geq0.
\end{equation}

\item[V 3)] The function $\al:\R^d\rightarrow[0,+\infty)$ is continuous, even  and satisfies
  \begin{equation}
    \label{V3}
    a^{-1}\ge\al (k)\geq a,\quad k\in\bbR^d\mbox{ for some }a\in(0,1).
\end{equation}

\item[V 4)]  We shall assume that there exists $k_0\in\bbR^d$ such
  that $\hat{\Gamma}(k_0)$ is non-singular.
\end{itemize}
It is well known, thanks to (\ref{112101}),  that such a random field
 possesses a modification that is $\bbP$ a.s.
jointly continuous in $(t,x)\in   \R^{1+d}$ and $C^\infty$
smooth in $x$ for any fixed $t\in \R$, see e.g.  \cite[Sections 1.4.1--1.4.2]
{AdlerTaylor}. Moreover, for any
$(t_j,x_j)\in\bbR^{1+d}$, $j=1,\ldots,N$, the laws of
$\big(V(t_1+h,x_1+y),\ldots, V(t_N+h,x_N+y)\big)$ do not depend on $(h,y)\in\bbR^{1+d}$.

\subsection{Formulation of the main results}

Consider the motion of  a tracer  in the random
velocity field $\big(V(t,x)\big)_{(t,x)\in\bbR^{1+d}}$ starting at the
origin. Its trajectory  $\big(x(t)\big)$   is a stochastic process
over $(\Om,{\cal F},\bbP)$  given by the solution of an ordinary differential
equation
\begin{equation}
\label{ODE1}\left\{
\begin{array}{l}
  \dfrac{d x(t)}{dt}=V\big(t,x(t)\big)\,\quad t\in\bbR,\\
  \\
  x(0)=0.
\end{array}\right.  \end{equation}
As a conclusion of Propositions \ref{AC} and \ref{thm011009-26} below we obtain.
\begin{theorem}
  \label{thm012811-26}
  Under the assumptions V1)-V4), for each $t>0$ the law of $x(t)$ is absolutely continuous with
  respect to the $d$-dimensional Lebesgue measure ${\rm m}_d$ on
  $\bbR^d$. Moreover its density $p_t(\cdot)$ is strictly positive ${\rm
    m}_d$ a.e.
\end{theorem}
Next we wish to explore asymptotic properties of the process
$\big(x(t)\big)$. We prove the following result,  see Section \ref{sec6.6} below.
\begin{theorem}[The law of large numbers]
  \label{thm022811-26}
  Under the assumptions of Theorem \ref{thm012811-26} we have
  \begin{equation}
    \label{LLN1}
    \lim_{t\to+\infty}\frac{x(t)}{t} =0,\quad \bbP\,\mbox{a.s.}
  \end{equation}
\end{theorem}
In our companion paper \cite{K26b} we show that the fluctuations of the tracer
position satisfy the central limit theorem,
i.e. 
  \begin{equation}
    \label{082711-26}
     \frac{x(t)}{\sqrt{t}}\Rightarrow N(0,\Sigma),\quad \mbox{as }t\to+\infty.
   \end{equation}
   where  $N(0,\Sigma)$ is the law of  a mean zero normal vector whose
   covariance matrix $\Sigma=[\sigma_{p,q}]_{p,q=1,\ldots,d}\not=0$.

\subsection{Context} The study of particle motion in a random velocity
field arises naturally in statistical hydrodynamics in the context of
{\em passive tracer} and {\em passive scalar} models, used to describe transport phenomena in turbulent flows.

The problem of turbulent diffusion of a
passive tracer has a long history in the physics literature, dating
back to the pioneering work of G. I. Taylor \cite{Taylor1921}, who
related the large-time behavior of the mean square displacement of a
fluid particle to the temporal correlations of its Lagrangian
velocity. Subsequent developments in the statistical theory of
turbulent transport can be found in \cite{Richardson1926,
  Batchelor1952}.

A line of research in the theory of turbulent diffusion particularly relevant to the present paper was pursued by Kraichnan \cite{Kraichnan1968,
Kraichnan1970}. 
  The underlying idea is to replace the actual turbulent flow by a
  random velocity field $\big(V(t,x)\big)$, with prescribed
  statistical properties. This field is commonly referred to as the {\em
    Eulerian velocity} field. Motivated by the theory of fully
  developed turbulence formulated by Kolmogorov and Obukhov, see \cite{Frisch1995}, it is usually assumed that the field is
  stationary in $t$ and homogeneous in space.
  We refer
to the comprehensive reviews \cite{MajdaKramer1999, Warhaft2000,
  FalkovichGawedzkiVergassola2001} for a more detailed account of the
physical background of the topic.

The mathematical study of the diffusive behavior of solutions of
ordinary differential equations with random right-hand sides dates
back to the pioneering works of Khasminskii
\cite{Khasminskii1966a,Khasminskii1966b} and subsequently in
\cite{PapanicolaouVaradhan1973,PapanicolaouKohler1974,Borodin1977,KestenPapanicolaou1979},
who considered particle motion 
 in the so-called weak-coupling
regime. In this regime the strength of the velocity decreases with the
scaling of the particle trajectory. Results concerning diffusive
asymptotics of tracer trajectories in the fully coupled random
environment, i.e. when the velocity field is large, 
can be found in
\cite{KomorowskiPapanicolaou1997,carmona-xu,fk,koralov,KomorowskiOlla2003sector,
Chojecki2019}. 

Most of the mathematical results concerning turbulent
diffusion in the fully coupled regime have been
obtained under the assumption of incompressibility
of the Eulerian  velocity field, i.e. $\nabla_x\cdot
V(t,x)\equiv0$. This assumption implies in particular  that the
process $\big(V(t,x(t))\big)_{t\in\bbR}$ is stationary, which is
fundamental for studying the asymptotics of the trajectory $\big(x(t)\big)$. 
More generally, under incompressibility assumption, 
 the law of the
Eulerian velocity statistics $V(t,\cdot)$ (the field is stationary in $t$) is invariant under
the {\em Lagrangian dynamics}, see \cite{PortStone}.
By the Lagrangian process we mean the process
\(
\eta_t:=V(t,x(t)+\cdot),
\)
which describes the velocity field as seen from
the position of the tracer.
This property is, in general,
lost when the incompressibility assumption is dropped.
The construction of an invariant measure for the
Lagrangian process and the study of its ergodic
properties constitute then an essential part of
the problem.
The existence of such an invariant measure for
a class of compressible Gaussian Markovian velocity
fields was established in \cite{KomorowskiOlla2003},
under the assumption that the temporal spectral
gap is sufficiently large relative to the magnitude
of the velocity fluctuations.
The argument therein   relies
on a perturbative construction of the invariant
density, an approach that we shall not pursue
in the present paper.
Furthermore, in the absence of molecular diffusion,
the invariant measure was shown to be absolutely
continuous with respect to the law of the Eulerian
velocity field, but the equivalence of the two
measures was not shown.
Hence, even though ergodicity of the invariant measure
is established in \cite{KomorowskiOlla2003}, one cannot
directly use the ergodic theorem to establish the law
of large numbers for almost every realization of the Eulerian
velocity field.

Ergodic properties of the Lagrangian process in
compressible Gaussian random velocity fields were
also studied in
\cite{KomorowskiPeszatSzarek2010,
SzarekSleczkaUrbanski2010}.
An important restriction in both papers is that
the realizations of the velocity field are spatially
periodic, whereas in the present paper we consider
spatially homogeneous velocity fields on $\mathbb R^d$,
without any periodicity assumption.
Moreover, the temporal decorrelation rates of the
Fourier modes are required to grow at a sufficiently
fast rate as the spatial frequency tends to infinity,
cf.
 \cite[condition (2.17) ]{KomorowskiPeszatSzarek2010} and 
 in \cite[condition (4.5)]{SzarekSleczkaUrbanski2010},
whereas in our setting these rates remain 
 bounded both from above and away from zero.

 \subsection{Outline of the argument}

 Our first task is to give a rigorous interpretation of the Markovian
 nature of  the dynamics of  the velocity field $\big(V(t,x)\big)$ on a suitable state space ${\cal E}$, see Section
 \ref{sec2.3}.
 In the case when the field has incompressible
 realizations,   this has been done in
 \cite{fk}. In addition, as we have already mentioned, under this assumption, the law $\pi$ of
 $V(0,\cdot)$ is invariant under the dynamics corresponding to the
 Lagrangian process  
\(
\eta_t:=V(t,x(t)+\cdot)
\), that describes the environment from
 the point of view of the tracer.  This is no longer true
 in general, when the field is not divergence free,
 i.e. $\nabla_x\cdot V(t,x)\not \equiv 0$.

 The difficulty in defining the dynamics
 starting with an arbitrary initial state $w\in {\cal E}$ 
 lies in the fact that it requires some additional assumptions on
 smoothness of the spectrum of  the velocity field, in particular on the
 time relaxation function $\al(\cdot)$, which are not
 necessary for our purposes. To circumvent
 this problem
 we define the Markov property of the Eulerian velocity field using the $L^p(\pi)$ semigroup of transition
 operators for $p\in[1,+\infty]$, see Section  \ref{sec2.6}. This however creates a
 difficulty in defining the transition probability semigroup for the
 Lagrangian process $(\eta_t)$, as in this case the trajectory $x(t)$
 need not be defined for every realization of the random velocity
 field. In addition, to construct the transition semigroup  for the Lagrangian
 process  in the $L^\infty(\pi)$ sense,  we need the fact the law of \(x(t)\), conditioned
 on \(V(0,\cdot)\), is absolutely continuous with respect to Lebesgue
 measure ${\rm m}_d$ on $\bbR^d$. This is  shown in  Proposition
 \ref{AC}. The proof of the proposition relies on an
 application of the Malliavin calculus, in particular the Bouleau–
 Hirsch criterion.

 To show  the existence of a probability measure $\nu_*$ that is  invariant
 under the dynamics of the Lagrangian process $(\eta_t)$ and
 absolutely continuous with respect to $\pi$  (the invariant measure
 for the Eulerian dynamics), see Theorem \ref{thm010812-26},  we prove that
 the relative entropy of the law of $\eta_t$ with respect to $\pi$
 remains bounded as $t\to+\infty$. This task is achieved by showing
 this property for a suitably constructed 
 finite dimensional approximation of  the Lagrangian dynamics, where
 the  constant bounding the relative entropy does not depend, neither
 on $t$, nor the approximation. To prove that the  density of
 $\Phi_*:=\frac{d\nu_*}{d\pi}$ is $\pi$ a.e. strictly positive we use
 Proposition \ref{thm011009-26} that shows strict positivity of the
 density of the law of $x(t)$. This fact results from another
 application of the Malliavin calculus.  As an application of the
 individual ergodic theorem we conclude Theorem \ref{thm022811-26}.

\subsection{Organization of the paper}

Section \ref{sec:MEV} is devoted to construction of the  Markovian dynamics that
corresponds to the field $\big(V(t,x)\big)_{(t,x)\in\bbR^{1+d}}$. In
Section \ref{RKHS} we construct a state space ${\cal E}$ that supports
the Gaussian law $\pi$ of $V(0,\cdot)$.  In Sections \ref{sec2.3}--\ref{sec2.5} we
describe the corresponding  Gaussian chaos expansion and homogeneous
Sobolev spaces that arise, due to the spatial homogeneity of the
Eulerian velocity. In Section \ref{sec2.6} we construct, using second
quantization, the transition probability semigroup that corresponds to
the dynamics of the  velocity field. The field
$\big(V(t,x)\big)_{(t,x)\in\bbR^{1+d}}$ can be also rewritten using a
stochastic convolution, analogous, to the standard description of an
Ornstein-Uhlenbeck process, see Section \ref{sec2.7}.

In Section \ref{sec3.1} we prove some properties of the trajectory $(x(t))$. Sections
\ref{sec3.2} and \ref{sec3.3} are devoted to the proof of Theorem
\ref{thm012811-26}. In Section \ref{sec4} we construct a transition
probability semigroup on $L^\infty(\pi)$ that  corresponds to the ${\cal E}$-valued, Lagrangian process
$\eta_t=V(t,x(t)+\cdot) $, $t\ge0$. Section \ref{sec5z} is devoted to the construction of
approximations of both the Eulerian dynamics, see Section \ref{sec10.1}, and
the Lagrangian dynamics, see Section \ref{sec5.2}. Finally in Section
\ref{sec6} we prove the existence of a unique invariant probability  measure $\nu_*$
for
the Lagrangian dynamics, that is absolutely continuous with respect to
$\pi$. In Section \ref{sec6.5} we show that the density of $\nu_*$, with respect to
$\pi$ is strictly positive, $\pi$-a.e., which allows us to conclude
Theorem \ref{thm022811-26}.

Finally in the Appendix we show some, rather standard, facts that are
used in Sections  \ref{sec3} and \ref{sec5}. 

\section{Markovian evolution of the velocity field}

\label{sec:MEV}

In this section we define an appropriate state space and construct the
dynamics of the Eulerian velocity process, that  describes its
Markovian evolution

\subsection{Some weighted Sobolev spaces}

\label{sec2.1a}

Suppose that $s,m\in \bbR$.
Denote by $H_{s,m}$ the completion of ${\cal S}(\bbR^d)$ under the norm
\begin{equation}
  \label{sm}
\|\psi\|_{s,m}^2:=\int_{\bbR^d} \theta_s(x)\big|{\cal F}^{-1}\big(\hat\psi\theta_m\big)(x)\big|^2dx.
\end{equation}
Here
\begin{equation}
  \label{ts}
  \theta_s(x):=(1+|x|^2)^{s/2}, \quad s\in\bbR,
\end{equation}
and
$$
{\cal F}(g)(k)=\hat g(k)=\int_{\bbR^d} e^{-ik\cdot x}g(x)dx,\quad {\cal
  F}^{-1}(\hat g)(x)=\frac{1}{(2\pi)^d}\int_{\bbR^d} e^{ik\cdot x}\hat g(k)dk
$$ is the Fourier transform and its inverse. 

\subsection{State space of the realizations of  $V(0,\cdot)$}

\label{sec2.1}

\subsubsection{Reproducing kernel Hilbert space}
\label{RKHS}
Let $H$ be a (real) Hilbert space obtained as the closure of ${\cal
  S}(\bbR^d )$ in
the norm $\|\cdot\|_{H}$ induced by the scalar product
\begin{equation}
\label{l2s}
\langle\varphi_1,\varphi_2\rangle_{H}:=\int_{\bbR^d}\hat \Gamma(k)\hat\varphi_1(k)\cdot\hat\varphi_2(k)dk,\quad
\varphi_1,\varphi_2 \in {\cal S}(\bbR^d),
\end{equation}
where $\hat\varphi_j(k)$, $j=1,2$ are the Fourier transforms of the
respective spaces.
Suppose that $({\frak e}_j)$ is an orthonormal base of $H$, i.e.
$$
\langle {\frak e}_j, {\frak e}_{j'}\rangle_{H}=\delta_{j,j'},\quad j,j'=1,2\ldots.
$$
We have
\(
 \hat{\frak e}_j^\star(k)= \hat{\frak e}_j(-k).
\)
Suppose that ${\cal H}_1$ is the $L^2$-closure of the linear space
spanned by the random variables 
\begin{equation}
\label{w-phi}
W(\varphi;\om)=\int_{\bbR^d}V(0,x)\cdot \varphi(x)dx,\quad \varphi\in{\cal S}(\bbR^d),\quad \om\in \Om,
\end{equation}
defined over the probability space $\left(\Om,
  {\cal F},\bbP\right)$.
 It can easily be seen, by an approximation
argument, that  the  {\em isonormal} stochastic process $W:H\to {\cal H}_1$,
see \cite[Section 1.1]{Nualart}, satisfying
\begin{equation}
\label{unitary}
\bbE\big[W(\varphi_1)W(\varphi_2)\big]=\langle\varphi_1,\varphi_2\rangle_H,\quad
\varphi_1,\varphi_2\in H.
\end{equation}

\subsubsection{Some functional spaces}

\label{sec2.2}

\begin{proposition}
  \label{prop013011-26}
  For any $m\in\bbR$ and $s> d$ we have
 \begin{align}
 \label{012610a}
{\frak R}:=\Big(\sum_{n=1}^{+\infty}\|{\cal F}^{-1}  (\hat \Gamma \hat{\frak e}_n
   )\|_{-s,m}^2\Big)^{1/2}<+\infty.
   \end{align}
\end{proposition}
\proof
  Let $e_x(k):=e^{i k\cdot x}$. Then,  
\begin{align}
 \label{012610}
 &
\sum_{n=1}^{+\infty}\|{\cal F}^{-1}  (\hat \Gamma \hat{\frak e}_n 
   )\|_{-s,m}^2 
=\frac{1}{(2\pi)^{2d}}\int_{\bbR^d}
     \theta_{-s}^2(x)dx\left\{\sum_{n\ge1}|\int_{\bbR^d}
    e^{ik\cdot x}  \hat \Gamma (k) \hat{\frak e}_n (k) \theta_{m}(k) dk|^2\right\}\\
  &
    =\frac{1}{(2\pi)^{2d}}\int_{\bbR^d}
    \theta_{-s}^2(x) \|e_x \theta_{m}\|_H^2 dx 
                                                                                                \le C\int_{\bbR^d} \theta_{-s}^2(x)dx\int_{\bbR^d}  | 
                                                                                          \theta_{m}(k)|^2{\rm
                                                                                               tr}\,\hat
                                                                                               \Gamma(k) dk <+\infty  \notag
\end{align}
for some constant $C>0$.
\qed

Given $\varphi \in H$ define $J:H\to H_{-s.m}$ by letting
\begin{equation}\label{032205-25}
J\varphi=(2\pi)^d
\mathcal F^{-1}(\hat\Gamma\hat\varphi).
\end{equation}
Using Proposition \ref{prop013011-26} we conclude easily.
\begin{corollary}
The mapping $J:H\to H_{-s,m}$ is a Hilbert-Schmidt embedding (i.e. it
is $1-1$) for an arbitrary
$m\in\bbR$ and $s>d$. 
\end{corollary}

\medskip

Choose an arbitrary $m> d+2$ and $s>d$. Denote by ${\cal E}$ the
closure of  $J(H)$  in  $H_{-s,m}$.
Suppose, as before, that $\left({\frak e}_j\right)$ is an orthonormal base (ONB)
in $H$. Let ${\cal E}'$ be the dual space to ${\cal E}$, with the
duality pairirng obtained by the continuous extension of
\begin{equation}
  \label{060211-26}
\vphantom{1}_{\cal E'}\langle f,w \rangle _{\cal
  E}=\frac{1}{(2\pi)^d}\int_{\bbR^d}f(x)\cdot w(x)dx,\quad (f,w)\in {\cal
  S}(\bbR^d)\times {\cal
  S}(\bbR^d).
\end{equation}
Define the adjoint $J^\star : {\cal E}'\to H$ for any $f\in {\cal E}'$ by the relation
\begin{align*}
 \langle J^\star f,\varphi   \rangle _H= \vphantom{1}_{\cal E'}\langle f,J\varphi   \rangle _{\cal
  E},\quad \varphi\in H.
\end{align*}
By standard properties of adjoint operators, see e.g. \cite[Theorem VI.22]{ReedSimonI}, the mapping $J^\star$ is Hilbert-Schmidt and
 $J^\star\big({\cal E}'\big)$ is dense in $H$.

 
  \medskip

  \subsection{The law of the field $V(0,\cdot)$}
  \label{sec2.3}

Let ${\cal B}({\cal E})$
be the Borel $\sigma$-algebra of ${\cal E}$.
Let ${\cal V}_0:\Om\to {\cal E}$ be given by 
\begin{equation}
  \label{WJ}
{\cal V}_0:=\sum_{j=1}^{+\infty}W({\frak e}_j)J{\frak e}_j.
\end{equation}
The series is $\bbP$ a.s. convergent in ${\cal E}$, as 
\(
    \bbE\|{\cal V}_0\|_{\cal E}^2 
   = \sum_{j=1}^{+\infty}\| J{\frak e}_j,\|^2_{\cal
  E}={\frak R}^2<+\infty.
\)
Suppose that $\pi$ is the law of ${\cal V}$ on $({\cal E},{\cal
  B}({\cal E}))$. 
Note that for any $w_1,\ldots,w_n\in {\cal E}$ the random vector 
$
\big(\langle w_1,{\cal V}_0\rangle_{\cal E},\ldots, \langle w_n,{\cal V}_0\rangle_{\cal E}\big)
$
is a zero mean Gaussian with the covariance given by
\begin{equation}
  \label{010112-26}
\bbE\left[\langle w_j,{\cal V}_0\rangle_{\cal E}\langle w_{j'},{\cal
    V}_0\rangle_{\cal E}\right]=\sum_{m=1}^{+\infty}\langle w_j,J{\frak
  e}_m\rangle_{\cal E}\langle w_{j'},J{\frak
  e}_m\rangle_{\cal E}.
\end{equation}
Since $({\frak e}_m)$ is an O.N.B. in $H$ we conclude from
\eqref{010112-26}  that 
  \begin{align*}
     \int_{\cal E}\vphantom{1}_{\cal E'} \langle f_1,w\rangle_{\cal
    E}\, \vphantom{1}_{\cal E'}\langle f_2,w\rangle_{\cal E}\pi(d w)&
     =  \langle J^\star f_1,  J^\star f_2
      \rangle_{H} ,\quad f_1,f_2\in {\cal E}'.
    \end{align*}

    \medskip

Define the stochastic process  $\Big({\cal
  W}({\varphi})\Big)_{\varphi\in H}$ over $({\cal E},{\cal
  B}({\cal E}),\pi)$ by letting 
\begin{equation}
  \label{W}
{\cal W}(\varphi;w):=\vphantom{1}_{\cal E'}\langle
(J^\star)^{-1}\varphi,w\rangle_{\cal E}
,\quad w\in{\cal E},\quad \varphi \in J^\star({\cal E}').
\end{equation}
Note that
\begin{align}
  \label{W1}
  &{\cal W}(\varphi;{\cal V}(\om))=\sum_{j=1}^{+\infty} \vphantom{1}_{\cal E'}\langle
(J^\star)^{-1}\varphi, J{\frak e}_{j}\rangle_{\cal E} W({\frak
    e}_{j}) 
    =\sum_{j=1}^{+\infty}\langle
\varphi, {\frak e}_{j}\rangle_HW({\frak
    e}_{j})=W(\varphi;\om). 
\end{align}
Using formula \eqref{W1} we can extend the definition of the process
to an arbitrary $\varphi \in H$.
\begin{proposition}
  \label{prop022205-25}
  We have
  \begin{equation}
    \label{062205-25}
   \int_{\cal E} {\cal W}(\varphi_1)  {\cal W}(\varphi_2)d\pi=\langle
   \varphi_1,\varphi_2\rangle_H,\quad  \varphi_1,\varphi_2\in H.
 \end{equation}
 In addition, we also have
\begin{align*}
&
{\cal W}(\al\varphi)=\al {\cal W}( \varphi),\quad\al\in
\bbR,\,\varphi\in H,\\
&
{\cal W}( \varphi)=\sum_{j=1}^{+\infty}{\cal W}( \varphi_j),\quad \varphi=\sum_{j=1}^{+\infty}\varphi_j.
\end{align*}
The above equalities are understood in the $L^2$-sense.
  \end{proposition}

  \subsection{Gaussian chaos expansion}
  \label{sec3.1a}

Let ${\cal P}_n$ be the space of the $n$-th
degree polynomials over ${\cal E}$, defined as the $L^2(\pi)$-closure
of the linear  space
spanned by the monomials on ${\cal E}$
\begin{equation}
  \label{020112-26}
{\cal E}\ni w\mapsto \prod_{j=1}^m{\cal W}({\varphi_j};w),\quad 0\le m\le n ,\quad
\varphi_1,\ldots,\varphi_n\in H.
\end{equation}
For $m=0$, by convention, the respective monomial is 
equal $1$.
Let ${\cal H}_n:={\cal P}_n\ominus{\cal P}_{n-1}$, $n\ge1$ be the space of the $n$-th degree Hermite polynomials.
By convention ${\cal H}_0={\cal P}_0={\rm span}\,(1)$.  It is well known, see
e.g. Theorem 2.6, p. 18 of \cite{janson}, that
$L^2(\pi)=\bigoplus_{n=0}^{+\infty}{\cal H}_n$. Denote by ${\frak p}_n$ the
orthogonal 
projection onto ${\cal H}_n$ and $\Pi_n:=\sum_{k=0}^n{\frak p}_k$.
 
Define  ${\cal P}_n^{reg}$ as the the space of the $n$-th
degree smooth polynomials over ${\cal E}$,  as the linear  space
spanned by the monomials \eqref{020112-26} with $\varphi_1,\ldots,\varphi_n\in {\cal S}(\bbR^d)$.
Let ${\cal P}:=\bigcup_{n=0}^{+\infty}{\cal P}_n$ and ${\cal P}^{reg}:=\bigcup_{n=0}^{+\infty}{\cal P}_n^{reg}$.

\subsection{Homogeneous Sobolev spaces}

\label{sec2.5}

Let $(\tau_x)_{x\in\bbR^d}$ be a strongly continuous group of isometries on $H$
defined by
\(
\tau_x\varphi(y):=\varphi(x+y)\), \(x,y\in\bbR^d\).
Note that
\begin{align*}
\widehat{\tau_x\varphi}(k)={\cal
  F}(\tau_x\varphi)(k):=\int_{\bbR^d}e^{-ik\cdot
  x'}\varphi(x'+x)dx'=e^{ik\cdot x}\hat{ \varphi}(k).
\end{align*}
For $\varphi_i\in {\cal S}(\bbR^d)$, $i=1,2$ we have
\begin{align*}
  &\langle \tau_x\varphi_1, \tau_x\varphi_2\rangle_H
    =\int_{\bbR^d}\hat
    \Gamma(k)  \hat\varphi_1(k)\cdot \hat\varphi_2(k) dk=\langle
    \varphi_1,  \varphi_2\rangle_H
  \end{align*} 
In addition, for $w\in {\cal E}$ we define in an obvious way
$\tau_xw$. Let $e_x(k):=e^{i k\cdot x}$. We have
$$
\|\tau_xw\|_{\cal E}^2=\int \theta_{-s}(x')\big|{\cal
  F}^{-1}\big(e_x\hat w\theta_m\big)(x')\big|^2dx'\le C_x \| w\|_{\cal E}^2,
$$
with the constant $C_x$ depending on $x$.
For $f\in {\cal E}'$ we let
\begin{equation}
  \label{012205-25} 
\vphantom{1}_{\cal E'}\langle \tau_x f,w \rangle _{\cal
  E}=\vphantom{1}_{\cal E'}\langle f, \tau_{-x} w \rangle _{\cal
  E}.
\end{equation}
Directly from \eqref{032205-25} and \eqref{012205-25} we have
\begin{equation}
  \label{042205-25}
\tau_x J=J\tau_x\quad\mbox{and}\quad \tau_x J^\star=J^\star\tau_x.
  \end{equation}

  Suppose that  $\varphi_1,\ldots,\varphi_n, \psi_1,\ldots,\psi_n\in
  H$. Let
  \begin{align*}
    F(w):=\prod_{j=1}^n {\cal W}({\varphi_j};w),\quad
    G(w):=\prod_{j=1}^n {\cal W}({\psi_j};w),\quad w\in{\cal E}.
  \end{align*}
  and
  \begin{align*}
    T_x F(w):=\prod_{j=1}^n {\cal W}(\tau_{-x}{\varphi_j};w),\quad  T_x
    G(w):=\prod_{j=1}^n {\cal W}(\tau_{-x}{\psi_j};w),\quad x\in\bbR^d.
  \end{align*}
  Then
  \(
    \int_{{\cal E}}T_x F T_x Gd\pi =\int_{{\cal E}} F   Gd\pi 
  \)
  and
  \(
     T_x F(w) = F\tau_{x}(w).
    \)
   It follows from the rules of computing the moments of
Gaussian random variable  that
  \begin{align*}
     \int_{{\cal E}}T_x F T_x Gd\pi =\bbE\Big[\prod_{j=1}^n {\cal
    W}\big(\tau_x{\varphi_j};{\cal V}(\om)\big) \prod_{j=1}^n {\cal W}\big(\tau_x{\psi_j};{\cal V}(\om)\big)\Big].
    \end{align*}
We extend the definition of $T_x$ by linearity to a mapping of
$L^p(\pi)$ onto itself, $p\in[1,+\infty]$.
We have
\begin{equation}
\label{hn}
T_xF(w) =F(\tau_{x}w),\quad x\in\bbR^d,\quad F\in L^p(\pi).
\end{equation}
The following result is standard, see e.g. \cite[Section 12.8]{KLO}.
\begin{proposition}
  \label{prop012205-25}
 $(T_x)$ extends to a strongly continuous group of isometries on
  $L^p(\pi)$ for $p\in[1,+\infty)$.
$$
\|T_xF\|_{L^p(\pi)}=\|F\|_{L^p(\pi)}.
$$
In particular, the group $(\tau_x)$ acting on ${\cal E}$ preserves
measure $\pi$.
\end{proposition}

Denote by  $D=(D_1,\ldots,D_d)$ the $L^p$
generators of the group
$(T_x)_{x\in\bbR^d}$.
 Let ${\mathbb W}^{k,p}(\pi)$  be the Banach space made of such
$F\in L^p(\pi)$ that 
belong to the domain $D^m=\prod_{j=1}^dD_j^{m_j}$ for any
non-negative integer
multi-index $m=(m_1,\ldots,m_d)$, with $|m|:=\sum_{i=1}^dm_i\le
k$, equipped with the norm
$$
\|F\|_{k,p}:=\left\{\sum_{|m|\le k}\|D^mF\|_{L^p(\pi)}^p\right\}^{1/p}.
$$ 
Let
$
{\mathbb W}^{\infty}(\pi):=\bigcap_{k\ge1,\,p>1}{\mathbb W}^{k,p}(\pi).$

We have
$T_x({\cal P}_n)={\cal P}_n$, and since $T_x$ is unitary on
$L^2(\pi)$, we also get $T_x({\cal H}_n)={\cal H}_n$ for all $n\ge0$.
Due to the assumption  V 2), we
conclude easily that  ${\cal P}^{reg}:=\bigcup_{n\ge0}{\cal P}_n^{reg}\subset
{\mathbb W}^\infty(\pi)$.
Suppose that ${\rm e}_1,\ldots,{\rm e}_d$ is the canonical base in $\bbR^d$.
\begin{proposition}
  \label{prop031807-25}
  For any $F,G\in {\mathbb W}^{1,2}(\pi)$ we have
  \begin{equation}
    \label{041807-25}
    \langle D_jF,G\rangle_{L^2(\pi)}=-\langle F, D_jG\rangle_{L^2(\pi)}.
    \end{equation}
  \end{proposition}
  \proof
  Formula \eqref{041807-25} is an immediate consequence of the fact
  that
  \begin{align*}
    \langle T_{h{\rm e}_j}F,G\rangle_{L^2(\pi)}= \langle T_{h{\rm
    e}_j}F,T_{h{\rm e}_j}T_{-h{\rm e}_j}G\rangle_{L^2(\pi)}=\langle F, T_{-h{\rm e}_j}G\rangle_{L^2(\pi)}.
  \end{align*}
  Differentiating w.r.t. $h$ at $h=0$ we conclude \eqref{041807-25}.
  \qed

\subsection{Markovian dynamics of the velocity field}

\label{sec2.6}

 \subsubsection{Definition of the process  $\left({\cal V}_t\right)$}
For any $t\in\bbR$ 
define $W:\bbR\times H\times \Om\to \bbR$ as the stochastic process
\begin{equation}
  \label{Wt}
W_t(\varphi;\om):=\int_{\bbR^d}V(t,x;\om)\cdot\varphi(x)dx,\quad \varphi\in H,\,t\in\bbR.
\end{equation}
Let $\left({\cal V}_t\right)$ be an ${\cal E}$-valued  stochastic process
defined over $(\Om,{\cal V},\bbP)$  as follows
$$
{\cal V}_t:= \sum_{j=1}^{+\infty}W_t({\frak e}_j)J{\frak e}_j,\quad\,t\in\bbR. 
$$
Note that for any $j,n\ge1$ we have
$$
\bbE[W_t({\frak e}_j)-W_s({\frak
  e}_j)]^{2n}=c_n\left[\int_{\bbR^d}\left(e^{-\al(k)|t-s|}-1\right)\hat\Gamma(k)\hat{\frak
  e}_j(k) \cdot \hat{\frak
  e}_j(k) dk\right]^n.
$$
Here and below $c_n$, $c_n'$ are   some constants depepnding only on $n$.
We have an event of $\pi$-null measure $N$ such that for $\om\in
\Om_0:=\Om\setminus N$ all processes  $\left(W_t({\frak e}_j)\right)$,
$j=1,2\ldots$ are defined as continuous trajectory Gaussian
processes. According to  \cite[Corollary 2.17]{daza} there exists
$c_n'>0$ such that for any $
t,s\in \mathbb Q$ - rationals
\begin{align*}
&
\bbE
\|{\cal V}_t-{\cal V}_s\|^{2n}_{\cal E}\le c_n' \left\{\bbE
                 \|{\cal V}_t-{\cal V}_s\|^{2}_{\cal E}\right\}^n\\
  &
    =c_n' \left\{\int_{\bbR^d}\left(1-e^{-\al(k)|t-s|}\right) \hat\Gamma(k)\left(\sum_{j=1}^{+\infty}a_j^{-2}|\hat{\frak
  e}_j(k)|^2\right)dk\right\}^n 
\le C|t-s|^n.
\end{align*}
We can increase  therefore 
the event $N$ if necessary in order to guarantee that for $\om\in
\Om_0$ the ${\cal E}$-valued function $\mathbb Q\ni t\mapsto {\cal
  V}_t(\om)$ is uniformly continuous, see \cite[Corollary 11.8 p. 308]{ledoux}. Thus on $\Om_0$ we redefine
$\left({\cal V}_t\right)_{t\in\bbR}$ as the continuous
extension of $\left({\cal V}_t\right)_{t\in\mathbb Q}$. It is an ${\cal E}$-valued 
Gaussian process. One can easily verify, by calculating the mean and covariance operator, that 
the law of the ${\cal E}$-valued random element
 ${\cal V}_t$ equals $\pi$ for any   $t\in\bbR$. 
Note that $\delta_x\in {\cal E}'$ and we can write
\begin{equation}
\label{V}
V(t,x)=\vphantom{1}_{\cal E'}\langle \delta_x,{\cal V}_t\rangle_{\cal E},\quad (t,x)\in\bbR^{1+d}.
\end{equation}
 The random field is a zero mean Gaussian and its covariance matrix is
 given by \eqref{4201}.

\subsubsection{Construction of the transition probability semigroup}

Given $t\in\bbR$ define $S_t:H\to H$ as 
\begin{equation}
\label{012801}
\widehat{S_t\varphi}(k):=e^{-\al(k)t}\widehat\varphi(k),\quad \varphi\in
H,
\end{equation}
see V3) of Section \ref{sec1}.
The family $(S_t)_{t\ge0}$ forms 
a $C_0$-semigroup of symmetric contractions on $H$. Its minus generator is given
by 
\begin{align}
  \label{A}
&\widehat{A\varphi}(k):=\al(k)\hat\varphi(k),  \quad \varphi\in {\cal
                 D}(A),\quad\mbox{with}\\
 &  {\cal D}(A):=[\varphi\in H:\,\int_{\bbR^d}\al^2(k) |\hat\varphi(k)|^2dk<+\infty].\notag
\end{align}

We let 
\begin{equation}
\label{022801}
P_t\big({\cal W}(\varphi;\cdot)\big)(w):={\cal W}(S_t\varphi;w),\quad t\ge0,\quad \varphi \in H.
\end{equation}
Using Proposition \ref{prop022205-25} one can easily verify that $(P_t)_{t\ge0}$ forms a semigroup of 
$L^2(\pi)$-contractions on ${\cal H}_1$.
Let
$
F:={\frak p}_n\left(\prod_{j=1}^n {\cal W}({\varphi_j})\right).
$
We define
\begin{equation}
\label{hn1}
P_tF:={\frak p}_n\left(\prod_{j=1}^n{\cal  W}(S_t\varphi_j)\right).
\end{equation}
According to Theorem 4.5 of \cite{janson} $\left(P_t\right)_{t\ge0}$ defines a
semigroup of $L^2(\pi)$ -contractions on ${\cal H}_n$ for each $n$. As a result it
determines a semigroup of contractions on the entire $L^2(\pi)$. 
It can be easily checked that $(P_t)$ forms a strongly
continuous semigroup of symmetric operators  (the latter can be concluded easily using e.g.
Theorem 3.9, p. 26 of \cite{janson}). Let
\begin{align}
  &
     \label{011807-25a}
    LF:=\lim_{t\to0+}\frac{1}{t}\big(
    F-P_tF\big),\quad F\in {\cal D}(L),\\
  &
     \label{011807-25b}
    {\cal E}_L(F):=\lim_{t\to0+}\frac{1}{t}\langle
    F-P_tF,F\rangle_{L^2(\pi)},\quad F\in{\cal D}\big({\cal E}_L\big).
  \end{align}
Here ${\cal D}(L)$ is the set of functions for which the limit in  \eqref{011807-25a}
exists in the $L^2(\pi)$ sense. Furthermore ${\cal D}\big({\cal
  E}_L\big)$ is the set of functions for which the limit in \eqref{011807-25b}
is finite. We extend  the definition of ${\cal E}_L(\cdot)$ to
$L^2(\pi)$ admiting
an infinite value of   outside ${\cal D}\big({\cal E}_L\big)$.

Let ${\frak V}_s$ be the $L^2$ closure of the linear span
of ${\cal W}({\varphi}; {\cal V}_u)$, see \eqref{W}, for any $u\le s$ and $\varphi\in H$. It can easily be checked that for any $t\ge s$ and
$\varphi\in H$ the orthogonal projection of
${\cal W} (\varphi; {\cal V}_t)$ onto ${\frak V}_s$ equals 
\begin{equation}
  \label{Ptf}{\cal W} (S_{t-s}\varphi; {\cal V}_s)=P_{t-s}\big({\cal W} (\varphi)\big)({\cal V}_s).
\end{equation}
 Therefore, according to Theorem 4.9, p. 46 of \cite{janson}
 we conclude the following
 \begin{corollary}[Markov property of $({\cal V}_t)$]
   For any $F\in L^2(\pi)$  and $t\ge s$ we have
   \begin{equation}
     \label{MaP}
\bbE\left[F({\cal V}_t)\left|\right.{\cal F}_s\right]=P_{t-s}F({\cal V}_s),
\end{equation}
where $\left({\cal F}_s\right)_{s\ge0}$ is the natural filtration of
$\left({\cal V}_t\right)_{t\ge0}$.
\end{corollary}
Note that for any $x\in \bbR^d$, $t\ge0$ we have
$S_t(\tau_x(\varphi))=\tau_x(S_t\varphi)$. Due to \eqref{hn1},
we conclude also that
\begin{equation}
\label{PT}
P_tT_x=T_xP_t,\quad t\ge0,\,x\in\bbR^d.
\end{equation}

It follows from \eqref{012801} and \eqref{022801} that
\begin{equation}
  \label{022801a}
  \begin{split}
&{\cal E}_L(F)\ge a \|F\|_{L^2(\pi)}^2,\\
    &\|P_tF\|_{L^2(\pi)}\le e^{-a t}\|F\|_{L^2(\pi)},\quad t\ge0,\quad F
\in {\cal H}_1.
\end{split}
\end{equation}
Using Theorem 4.5, p. 46 of \cite{janson} we conclude that
\eqref{022801a} holds for any $F\in L^2(\pi)$ satisfying $\langle
F,1\rangle_{L^2(\pi)}=0$. We denote by $L:{\cal D}(L)\to L^2(\pi)$ its 
$L^2$-generator, which, due to the symmetry of the semigroup, is self-adoint. Since ${\cal P}$ is  dense in $L^2(\pi)$ and
invariant under $(P_t)_{t\ge0}$ it is a core of $L$, see
e.g. Proposition 3.3, p. 17 of \cite{ethier-kurtz}.  
In fact we can state the following estimate that allows us to compare
the Dirichlet form with the $L^2$ norm and $\|\cdot\|_{1,2}$ on the
space of the $n$-th degree Hermite polynomials.

\begin{theorem}
\label{thm013101}
The following estimates hold:
\begin{itemize}
\item[i)]
\begin{equation}
\label{043101}
 a n\|F\|_{L^2(\pi)}^2 \le  {\cal E}_L(F)\le  \frac{n}{a}\|F\|_{L^2(\pi)}^2,\quad F\in {\cal
  H}_n,\quad n\ge0.
\end{equation}
\item[ii)]
For any $\varphi\in H$ there exists a constant $C>0$ such that
\begin{equation}
\label{042101}
\|{\cal W}(\varphi) F\|_{L^2(\pi)}\le C{\cal E}_{L}^{1/2}(F)\|\varphi\|_H,\quad
F\in {\cal H}_n,\quad n\ge 1.
\end{equation}
Recall that $\|{\cal W}(\varphi) \|_{L^2(\pi)}=\|\varphi\|_H$.
\end{itemize}
\end{theorem}
\proof
Part i) follows from the tensor product representation of the second
quantization operator (see  \cite[Chapter 4, Section 2, in particular
Theorem 4.5]{janson}  and the operator inequalities \(e^{-t/a}I\leq S_t\leq e^{-at}I\).
From   \cite[Theorem 13.7]{janson} it follows that there exists $C>0$
such that 
\[
  \|{\cal W}(\varphi)
F\|_{L^2(\pi)}\le C\sqrt{n}\| 
F\|_{L^2(\pi)}\|\varphi\|_H,\quad F\in {\cal H}_n,\,n=1,2,\ldots.
\]
Then,  \eqref{042101} follows from part i).
\qed

 Given $s\in[0,+\infty)$ we introduce the  space ${\frak H}_s$
made of those $F\in L^2(\pi)$ for which   the seminorm
\begin{equation}
\label{Hs}
\|F\|_{{\frak H}_s}:=\left\{\sum_{n=1}^{+\infty}(1+n)^{s}\|{\frak p}_n F\|_{L^2(\pi)}^2\right\}^{1/2}<+\infty.
\end{equation}
As a direct conclusion from the above result we obtain the following
(cf \eqref{Hs}).
\begin{corollary}
\label{cor011204}
We have ${\cal D}({\cal E}_L)={\frak H}_{1}$ and  ${\cal D}(L^k) ={\frak H}_{2k}$. In addtion,
\begin{equation}
\label{022801b}
{\cal E}_L(F)\ge a\|F\|_{L^2(\pi)}^2,\quad F
\in {\cal D}(L),\,F\perp 1.
\end{equation}
\end{corollary}

\begin{proposition}
  \label{prop010412-26}
The space of regular polynomials $\mathcal P^{\rm reg}$ defined in Section \ref{sec3.1a}
is a core for the generator $L$ and, consequently,
a form core for the Dirichlet form $\mathcal E_L$.
\end{proposition}
\proof
  Since $L$ is the second quantization
of $A$, cf \eqref{A}, assumption (\ref{V3}) implies that
\[
\|LF\|_{L^2(\pi)}
\leq \frac{n}{a}\|F\|_{L^2(\pi)},
\qquad F\in\mathcal P_n.
\]
On the other hand, since $\mathcal S(\mathbb R^d)$
is dense in $H$, the space $\mathcal P_n^{\rm reg}$
is dense in $\mathcal P_n$ in the $L^2(\pi)$ norm.
The above estimate shows that this density also
holds in the graph norm of the generator $L$.
Since $\mathcal P$
is a core for $L$, we conclude that
$\mathcal P^{\rm reg}$ is also a core for $L$.

Finally, since $L$ is nonnegative and self-adjoint,
convergence in the graph norm implies convergence
in the form norm
\(
\big\{\|F\|_{L^2(\pi)}^2+\mathcal E_L(F,F)\big\}^{1/2}.
\)
Consequently, $\mathcal P^{\rm reg}$ is also a
form core for $\mathcal E_L$.
\qed


\subsubsection{Path measures}

\label{sec4.4aa}

Denote by  ${\cal M}$ the $\sigma$-algebra   of Borel measurable sets on
${\cal C}:=C\big([0,+\infty);{\cal E}\big)$ is generated by the
co-ordinate maps $z_t: {\cal C}\to {\cal E}$, $z_t(v):=v(t)$,
$v\in {\cal C}$.

Suppose that $F_1,\cdots,F_n:{\cal E}\rightarrow \bbR$ are bounded, Borel
functions  and $0\le t_1<\ldots<t_n$. Let $\Phi: {\cal C}\to \bbR$
\begin{equation}
  \label{101101}
\Phi(v):=\prod_{j=1}^nF_j\big(v(t_j)\big),\quad v\in {\cal C}.
\end{equation}
Define the $L^2(\pi)$ element
\begin{equation}
  \label{1000}
w\mapsto \bbE_{w}\Big[\Phi\big({\cal V}\big)\Big]:=P_{t_1}(F_1\cdots(F_{n-1}P_{t_n-t_{n-1}}F_n)\cdots)(w),\quad
w\in {\cal E}.
\end{equation}
It is  the "{\em conditional expectation of $\Phi$ given the initial
configuration} $w\in {\cal E}$". Here
we have used the quotation marks in reference to $\bbE_{\bullet}\Phi$ because
(\ref{1000}) does not define  a measurable function on ${\cal E}$ pointwise
but rather  an element of $L^2(\pi)$ that is defined up to a set of  
$\pi$-measure null. We have
\begin{equation}
\label{markow} \bbE_{{\cal V}_t}\Phi=\bbE\left[\Phi(\Theta_{t,0}({\cal V}))\left|
  \right.{\cal F}_{ t}\right],\qquad P\mbox{ a.s.}
\end{equation} for any
function of the form (\ref{101101}). Here
$\Theta_{s,x}: {\cal C}\rightarrow {\cal C}$ is a {\em shift} operator
defined by
$$
\Theta_{s,x}(v)(t):=\tau_{x}(v(t+s)),\quad v\in {\cal C}.
$$
After an
elementary calculation we obtain that
$$
\int|\bbE_{w}\Phi|^2\pi(dw)\leq \|\Phi({\cal V})\|_{L^2}^2
$$ thus
$\bbE_{\bullet}$ extends to a positivity preserving, linear
contraction mapping of $L^2(\Omega,{\cal F}_{\infty},\bbP)$ into
$L^2(\pi)$ that satisfies $\bbE_{\bullet}1=1$.
Here ${\cal F}_{\infty}$ is the $\sigma$-algebra generated by all
${\cal F}_{s}$, $s\ge0$. It coincides with  the $\sigma$-algebra generated by
$z_t$, $t\geq0$. 
We will call this
operator a conditional expectation. Using the aforementioned
properties one can prove in exactly the same fashion as it is done
for "true" conditional expectations,   that the Jensen's inequality holds i.e. that
\begin{equation}
\label{100811}
|\bbE_{w}\Phi|\leq (\bbE_{w}|\Phi|^p)^{1/p}\qquad\forall \Phi:{\cal C}\to\bbR
\quad\mbox{bounded and measurable}.
\end{equation}
Using (\ref{100811})  we can extend the conditional expectation
operator to
\(
\bbE_{\bullet}:L^p(\Omega,{\cal F}_{\infty},\bbP)\rightarrow
L^p(\pi).
\)
Thanks to the translation invariance of both the
Markovian semigroup and the invariant measure we conclude that
\begin{equation}
  \label{010312-26}
\bbE_{\tau_x(w)}\Phi=\bbE_{w} \Phi\circ \Theta_{0,x}\quad
\mbox{and}\quad \bbE \Phi\circ \Theta_{t,x}=
\bbE \Phi.
\end{equation}
for any  $\Phi\in L^\infty(\Omega,{\cal F}_{\infty},\bbP)$, $x\in
\bbR^d$ and
$t\geq0$.
The Markov property \eqref{MaP} can be formulated in terms of  path
measures as follows
\begin{equation}
  \label{EPhi}
    \bbE\Big[\Phi\circ \Theta_{t,0}\Big|{\cal F}_t\Big]=\bbE_{{\cal
        V}_t}\Phi,\quad t\ge0
  \end{equation}
  for any   $\Phi:{\cal C}\to\bbR$ belonging to $
  L^\infty(\Omega,{\cal F}_{\infty},\bbP)$.

\subsection{Representation of the Eulerian field using stochastic convolution}
\label{sec2.7}
We let $
\left(V_t(\varphi)\right)_{(t,\varphi)\in \bbR\times H}$ be a
stochastic process over $(\Om,{\cal F},\bbP)$ defined by
\begin{align}
  \label{Vtp}
       V_t(\varphi):={\cal
    W}(\varphi;{\cal V}_t).
\end{align}
Consider  a zero mean, continuous trajectory  Gaussian,
random $d$-dimensional vector field
$\big(B(t,x)\big)_{(t,x)\in [0,+\infty)\times \bbR^{d}}$ over $(\Om,{\cal F},\bbP)$
whose covariance function equals 
\begin{equation}
  \label{040112-26}
  \begin{split}
    &\bbE\big[B_{j}(t,x) B_{j'}(s,y)\big] R_\al(x)\\
    &
    =(t\wedge
 s)\int_{\bbR^d}e^{ik\cdot (x-y)}\al(k)\hat\Gamma_{j,j'}(k)dk,\quad
 (t,x), (s,y)\in [0,+\infty)\times \bbR^{d}.
\end{split}
\end{equation}
Define  $B(t,\varphi) :=\int_{\bbR^d}B(t,x)\cdot \varphi(x)dx $  for
any $\varphi\in H$.
Let  $\varphi_j\in H$, $j=1,\ldots,n$  and  $B_j(t):=B(t,\varphi_j)$,
$j=1,\ldots,n$. Then,
 $(B_1(t),\ldots,B_n(t))_{t\in\bbR}$ is an $n$-dimensional, zero
mean,  Brownian motion process with the covariance matrix
\begin{equation}
\label{cB}
E[B_i(t)B_j(s)]=(t\wedge s)\langle A \varphi_i,\varphi_j\rangle_H,\quad i,j=1,\ldots,n,\,t,s\ge0.
\end{equation}
The Gaussian process
$
 \left(V_t(\varphi_1),\ldots,V_t(\varphi_n)\right),\quad t\ge 0.
$ 
is a semimartingale and  
\begin{equation}
\label{sde}
dV_t(\varphi_j)=-V_t(A\varphi_j)dt+\sqrt{2}dB_j(t),\quad
j=1,\ldots,n,\quad t\ge s.
\end{equation}
Let $H_\al$ be the Hilbert space defined using \eqref{l2s} with   the spectral
  measure $\al(k)\hat\Gamma(k)$ replacing $\hat\Gamma(k)$.
 Recall that the field
$\big(W(\varphi)\big) _{\varphi\in   H}$ is defined in \eqref{w-phi}.
\begin{proposition}
  Suppose that the random fields $\big(W(\varphi)\big) _{\varphi\in   H}$
  and  $\big(B(t,\varphi)\big)_{(t,\varphi)\in \bbR\times H_\al}$ are
  independent. The the process $\big(\tilde V_t(\varphi)\big)_{(t,\varphi)\in
    \bbR\times H}$ given by 
  \begin{equation}
\label{011606a}
\tilde V_t(\varphi)=W\big(S(t)\varphi\big)+\sqrt{2}\int_{0}^t\langle S(t-s)\varphi,dB(s)\rangle_{H_{\al}},\quad
t\ge0,\,\varphi\in H
\end{equation}
has the same law as the one defined in  \eqref{Vtp}. Here the stochastic convolution
  is defined with the help of the Wiener integral.
  \end{proposition}
  \proof
  The first part of the proposition can be concluded by comparing the
  covariance matrices of $\big(V_t(\varphi)\big)_{(t,\varphi)\in
    \bbR\times H}$ and $\big(\tilde V_t(\varphi)\big)_{(t,\varphi)\in
    \bbR\times H}$. The second part is a direct consequence of
  \cite[Theorem 5.2, p. 120]{adler}. 
  \qed

  \section{Tracer process. Proof of Theorem \ref{thm012811-26}}

  \label{sec3}

  \subsection{Definition}
   \label{sec3.1}
Denote by
\begin{align}
  \label{Em}
  {\rm E}_m:=\big[w\in{\cal
  E}:\,M_m(w)<+\infty\big] ,\quad\mbox{where} \quad 
 M_m(w):=   \sup_{x\in\bbR^d}\frac{\sum_{\ell=0}^m|D^\ell
    w(x)|}{|x|+1}.
    \end{align}
Suppose that $m=1,2,\ldots$ and $\beta\in(0,1/2)$. For $T>0$, define
\begin{equation}
  \label{Mm}
M^{\beta,m}_T({\cal V})
:=
\sup_{t\in[0,T]}\sup_{x\in\bbR^d}\frac{\sum_{\ell=0}^m|D^\ell V^w(t,x)   |}{1+|x|} +\sup_{t\not=
   s\in[0,T]}\sup_{x\in\bbR^d}\frac{\sum_{\ell=0}^m|D^\ell V^w(t,x)
   -D^\ell V^w(s,x)|}{|t-s|^{\beta}(1+|x|)} .
\end{equation}
We shall sometimes write $V^w(t,x;\om):=V(t,x;w,\om)$.
\begin{proposition}
  \label{prop030411-26}
 The realizations of the field
  $\Big(V(t,x)\Big)_{(t,x)\in[0,+\infty)\times \bbR^{d}}$ are
  $\bbP $ a.s. $\beta$-H\"older continuous in $t$ and  $C^m$ regular in
  $x$. More precisely, for any $T>0$, $m=1,2,\ldots$ and $\beta\in(0,1/2)$ we have
  \begin{equation}
    \label{060406-25}
    M^{\beta,m}_T( {\cal V})<+\infty,\quad  \bbP\,\mbox{a.s.}
\end{equation}
    In addition, we have
  \begin{equation}
    \label{070406-25}
    \pi\big({\rm E}_m\big)=1.
    \end{equation}
  \end{proposition}
  \proof
Condition \eqref{060406-25} follows from a standard regularity theory
of Gaussian random fields, see e.g.
  \cite[Theorem 5.2, p. 120]{adler}. This in turn implies that 
\(
\mathbb P\big(M_m(\tilde{\cal V}_0)<+\infty\big)=1
\)
and \eqref{070406-25} follows.
   \qed

   \medskip

   Recall that the field $\big(V(t,x)\big)$ is given by
   \eqref{V}. Denote by $\Om_{reg}\subset \Om$ such that
   \eqref{060406-25} holds for   $\big({\cal V}_t(\om)\big)$ for all
   $T>0$ and $m\ge2$. We have $\bbP(\Om_{reg})=1$. For a given $y\in
   \bbR^{d}$ and $\om\in \Om_{reg}$
define the tracer trajectory $\big(x(t;s,y,{\cal V})\big)$ as the solution of an ordinary differential
equation
\begin{equation}
\label{aaab1}\left\{
\begin{array}{l}
  \dfrac{d x(t;s,y,{\cal V})}{dt}=V\big(t,x(t;s,y,{\cal V});{\cal
  V}\big)\,\quad t\geq s,\\
  \\
  x^y(s;s,y,{\cal V})=y.
\end{array}\right.  \end{equation}
Note that the process $\big(x(t,s;y)\big)$ is $\big({\cal
  F}_{[s,t]}\big)$-adaptowany, where ${\cal
  F}_{[s,t]}=\sigma\big({\cal V}_r,\,s\le r\le t\big)$.
In the particular case $s=0$, or $y=0$ we shall write
$$
x(t;y,{\cal V})=x(t;0,y,{\cal V}),\quad x(t;s,{\cal V})=x(t;s,0,{\cal
  V}),\quad x(t;{\cal V})=x(t;0,0,{\cal V}).
$$
When it is obvious from the context, we omit writing the process $\big({\cal V}_t\big)$ in our
notation.
\begin{proposition}
  \label{prop011807-25}
  We have the following identity
  \begin{align}
    x(t+h;s,y, {\cal V})=x(t;s,y, {\cal V})+ 
    x\Big(h;\Theta_{t,x(t;s,y,{\cal V})}({\cal
    V}\big)\Big) 
  \end{align}
  for all $\om\in \Om_{reg}$.
  \end{proposition}
  \proof
  Denote
  \begin{align}
    z(h; {\cal V}):=x(t+h;s,y, {\cal V})-x(t;s,y, {\cal V}).
  \end{align}
  By a direct calculation one can verify that
     \begin{align*}
 &
   z(h;,{\cal V})= \int_0^{h}  V\big(r,
      z(r;w);\Theta_{t, x(t;s,y, {\cal V})} {\cal V}\big)dr,\quad h\ge0.
   \end{align*}
   Hence
   $$
 z(h;{\cal V})= x(h; \Theta_{t, x(t;s,y, {\cal V})} {\cal V}) 
 $$
 and the conclusion of the proposition follows.
  \qed

  \medskip

  \subsection{Absolute continuity of the tracer position}

\label{sec3.2}

  In this section we fix $m\ge2$ and shall write ${\rm E}:={\rm E}_m$.
Let us condition on the initial velocity configuration
$
V(0,x)=w(x).
$
Then $V(t,x)$ can be represented as
\begin{equation}
\label{012808-26}
V^w(t,x)
=w(t,x)+V_c(t,x).
\end{equation}
Here
\begin{align*}
&w(t,x):=(2\pi)^{-d/2}\int_{\bbR^d}e^{ikx}e^{-\al(k)t}\hat\Gamma^{1/2}(k)\hat W_0(dk),\\
&
V_c(t,x):=(2\pi)^{-d/2}\int_0^t\int_{\bbR^d}e^{ikx}e^{-\al(k)(t-s)}\big(2\al(k)\hat \Gamma(k)\big)^{1/2}\hat W(ds,dk),
\end{align*}
where $(2\pi)^{-d/2}\hat W_0(dk)$ and $(2\pi)^{-d/2}\hat W(ds,dk)$ are two independent Gaussian
white noises on $H_{0,0}:=L^2(\bbR^d;\bbR^d)$ and
$H_{0}:=L^2(\bbR^{1+d};\bbR^d)$, respectively, i.e.
\begin{align}
  \label{011209-26}
&\bbE\big[\hat W_0(dk) \hat W_0^\star(dk')\big]= (2\pi)^d\delta(k-k') dk dk',\\
&\bbE\big[\hat W(ds,dk) \hat
    W^\star(ds',dk')\big]= (2\pi)^d\delta(s-s')\delta(k-k') ds ds'dk dk'.\notag
\end{align}
  Fix $Y\in\bbR^d$.
Define the tracer trajectory $\big(X^Y(t)\big)$ as the solution of an ordinary differential
equation
\begin{equation}
\label{aaab}\left\{
\begin{array}{l}
  \dfrac{d X^Y(t)}{dt}=V(t,X^Y(t))\,\quad t\geq0,\\
  \\
  X^Y(0)=Y.
\end{array}\right.  \end{equation}
We write $X(t)=X^0(t)$. 
In what follows we shall prove the following result.
\begin{proposition}
    \label{AC} For any $T>0$ and
    $\pi(0,T)$ a.e. realization of   $(V(0),V(T))$  the law ${\cal
      L}_{V(0),V(T)}$ of $X(T;
    \hat W_0,\hat W_1)$, conditioned on the realization $(V(0),V(T))$,
    is absolutely continuous w.r.t. the Lebesgue measure ${\rm
      m}_d$. We denote the respective conditional density
    \begin{equation}
  \label{Lw1}
p_{V(0),V(T)}(T,y):=\frac{d{\cal L}_{V(0),V(T)}}{d {\rm
    m}_d}(y).
\end{equation}
\end{proposition}
The above result obviously implies that the law of $x(t)$ is absolutely continuous with
  respect to the $d$-dimensional Lebesgue measure ${\rm m}_d$, which
  is a part of   the conclusion of Theorem
\ref{thm012811-26}. Indeed,  for any Borel measurable set $A\subset\bbR^d$
we have
$$
\bbP\big(X(T)\in A\big)=\int_A \bbE p_{V(0),V(T)}(T,y) dy.
$$
  Proposition
 \ref{AC}  is shown in Section \ref{sec3.2.3}. 
  
\subsubsection{Ornstein--Uhlenbeck bridge}
\label{sec8.1}

According to \eqref{012808-26} we can decompose the velocity field as follows
\begin{equation}
\label{eq:OU-fixed-initial}
    V(t,x)=V_0(t,x)+Z(t,x),
\end{equation}
where
\begin{equation}
  \label{eq:OU-noise-part-a}
   V_0(t,x) := (2\pi)^{-d/2}\int_{\bbR^d}e^{ik\cdot
     x}e^{-\al(k)t}\hat\Gamma^{1/2}(k)\hat W_0(dk),\end{equation}
 and
  \begin{equation}
  \label{eq:OU-noise-part-b}
   Z(t,x)
    =
  (2\pi)^{-d/2}\int_0^t  \int_{\bbR^d}e^{ik\cdot x}e^{-\al(k)(t-s)}\big(2\al(k)\hat \Gamma(k)\big)^{1/2}\hat W(ds,dk).
\end{equation}
Here $(2\pi)^{-d/2}\hat W_0$ and $(2\pi)^{-d/2}\hat W$ are independent Gaussian white noises, as
defined in \eqref{011209-26}.
Note that $Z(T,\cdot)$ is a spatially homogeneous random field with
the covariance matrix
\begin{equation}
  \label{cov1}
  \begin{split}
  R_T(x) 
  =  \int_{\bbR^d}e^{ik\cdot
    x}\big(1-e^{-2\al(k)T}\big) \hat \Gamma(k) dk
\end{split}
\end{equation}
Suppose now that $(2\pi)^{-d/2}\hat W_1(dk)$ is a white noise, independent
of $(2\pi)^{-d/2}\hat W_0(dk)$. Let
\begin{equation}
  \label{ZT}
 Z_T(x):= (2\pi)^{-d/2}\int_{\bbR^d}e^{ik\cdot
    x}\big[\big(1-e^{-2\al(k)T}\big) \hat \Gamma(k)\big]^{1/2} \hat W_1(dk).
  \end{equation}
Consider now the random vector $\big(V_0,V_T\big)$, where $V_T:=V_0(T)+Z_T$. Its
law is identical with that of $(V(0),V(T))$.
Define a Gaussian random field
\begin{equation}
  \begin{split}
\label{eq:bridge-mean-Fourier}
      & U(t,x;T):=(2\pi)^{-d/2}\int_{\bbR^d}e^{ik\cdot x}e^{-\al(k)t}\hat\Gamma^{1/2}(k)\hat
  W_0(dk)\\
  &
  +
 (2\pi)^{-d/2} \int_{\bbR^d}e^{ik\cdot x} \frac{\sinh(\al(k)t)}
         {\sinh(\al(k)T)}\big[\big(1-e^{-2\al(k)T}\big) \hat \Gamma(k)\big]^{1/2} \hat W_1(dk)
              \end{split}
            \end{equation}
            Suppose now that $(2\pi)^{-d/2}\hat W(ds,dk)$ is a Gaussian 
        space-time    noise independent of $\big(\hat W_0, \hat
        W_1\big)$ satisfying \eqref{011209-26}.
  Let
  \begin{align}
\label{eq:centered-bridge}
&  \widehat Z(t,x)
    =(2\pi)^{-d/2}\int_0^T\int_{\bbR^d}e^{ikx}\big(2\al(k)\hat
    \Gamma(k)\big)^{1/2}{\cal K}(t,s,T,k)\hat W(ds,dk)  
  \end{align}
  where
  \begin{equation}
    \label{tKst-a}
 {\cal K}(t,s,T,k):=1_{[0,t]}(s)
  \frac{\sinh(\al(k)(T-t))}{\sinh(\al(k) (T-s))}
\end{equation}
for $t<T$ and \(K(T,s,T,k)=0\).
         Define
         \begin{equation}
           \label{VW0W1}
         V_{\hat W_0,\hat W_1}(t,x):=U(t,x;T)+\widehat Z(t,x),\quad (t,x)
         \in[0,T]\times\bbR^d.
         \end{equation}
\begin{proposition}
  \label{condition}
Let $\pi(0,T)$ be the joint law of the random vector
$\big(V(0),V(T)\big)$ on ${\rm E}\times{\rm E}$.  For $\pi(0,T)$ a.s. realization of $\big(V(0),V(T)\big)$,
the law of the Gaussian  random field $V_{\hat W_0,\hat W_1}$
coincides with that of $V$, conditioned on $\big(V(0),V(T)\big)$.
\end{proposition}
The proof of the result is standard and relies on calculation of
covariances of the respective Gaussians. We present it for
completeness sake in Section \ref{AppB.1} of the Appendix

  \subsubsection{Conditional tracer dynamics}

Recall that $V_{\hat W_0,\hat W_1}(t,x)$ the velocity process,
conditioned on the initial and final data (O-U bridge) is given by
\eqref{VW0W1}. Denote by $X(t; \hat W_0,\hat W_1)$ the solution of
\begin{equation}
  \label{TVW}
  \begin{split}
     &\frac{dX}{dt}(t; \hat W_0,\hat W_1)  =  V_{\hat W_0,\hat
       W_1}\big(t,X(t; \hat W_0,\hat W_1) \big)\\
     &
     =U \big(t,X(t; \hat W_0,\hat W_1) ;T\big)+\widehat Z \big(t,X(t; \hat W_0,\hat W_1) \big)),\quad 
     t  \in[0,T]\\
     &
    X(0; \hat W_0,\hat W_1) =0.
       \end{split}
     \end{equation}


The Malliavin derivative of  $D_{s,y} X(t)$, where we omit $\hat
W_0,\hat W_1$ in our notation, satisfies
\begin{align*}
  \frac{d}{dt}D_{s,y} X(t)&=\nabla V_{\hat W_0,\hat
   W_1}\big(t,X(t; \hat W_0,\hat W_1) \big) D_{s,y} X(t)\\
  &+
   D_{s,y}\widehat Z \big(t,X(t; \hat W_0,\hat W_1) \big),\\
    D_{s,y} X(0)=0.&
  \end{align*}

The Malliavin derivative of the bridge $\widehat Z(t,x)$ is
\begin{equation}
    \label{eq:Malliavin-bridge}
    \begin{split}
     & D_{s,y}\widehat Z(t,x)
    =
    \frac{1}{(2\pi)^{d/2}}
    \int_{\mathbb R^d}
    e^{ik\cdot(x-y)}
    \big(2\alpha(k)\widehat\Gamma(k)\big)^{1/2}
    {\cal K}(t,s,T,k)\,dk 
    \end{split}
  \end{equation}

    \subsubsection{Proof of  Proposition \ref{AC}}
    \label{sec3.2.3}
Let $J_{t,r}$ denote the fundamental matrix associated with the
linearized tracer flow, i.e.
\begin{equation}
    \label{eq:Jacobian-bridge}
    \partial_tJ_{t,r}
    =
    \nabla_x V_{\hat W_0,\hat
   W_1}(t,X(t))J_{t,r},
    \qquad
    J_{r,r}=I.
  \end{equation}
  Then,
\begin{equation}
    \label{eq:Malliavin-tracer-bridge}
    \begin{split}
      &D_{s,y}X(T)
    =
    \int_0^T
    J_{T,r}\,
    D_{s,y}\widehat Z(r,X(r))\,dr\\
     &=
 \frac{1}{(2\pi)^{d/2}}
 \int_s^T J_{T,r}
 \left(
 \int_{\mathbb R^d}
 e^{ik\cdot(X(r)-y)}
 [2\alpha(k)\widehat\Gamma(k)]^{1/2}
 \frac{\sinh(\alpha(k)(T-r))}
      {\sinh(\alpha(k)(T-s))}\,dk
 \right)dr.
    \end{split}
\end{equation}
The Malliavin covariance matrix of $X(T)$ is therefore
\begin{equation}
    \label{eq:Malliavin-covariance-bridge}
    \gamma_T
    =
    \int_0^T\int_{\mathbb R^d}
    D_{s,y}X(T)\otimes D_{s,y}X(T)\,ds \,dy.
  \end{equation}
  In order to prove absolute continuity of the conditional law of
$X(T)$ by the Bouleau--Hirsch criterion, see e.g. \cite[Theorem 2.1.2]{Nualart}, it suffices to prove that
\begin{equation}
    \label{eq:bridge-nondegeneracy}
    \xi^\top\gamma_T\xi>0
    \qquad\text{for every }\xi\in\mathbb R^d\setminus\{0\},
    \quad\text{a.s.}
\end{equation}
Equivalently, if for some $\xi\in\mathbb R^d$
\begin{equation}
    \label{eq:bridge-zero-covariance}
    \xi^\top\gamma_T\xi=0,
\end{equation}
then
\begin{equation}
    \label{eq:bridge-zero-derivative}
    \xi\cdot D_{s,y}X(T)=0
    \end{equation}
    for a.e. $(s,y)\in[0,T]\times\mathbb R^d$.
    Taking the Fourier transform with respect to $y$ in
the above equality and using (\ref{eq:Malliavin-tracer-bridge}), we obtain, after
multiplication by $\sinh(\alpha(k)(T-s))$,
\begin{align*}
 0=\int_s^T \xi^\top J_{T,r}
 e^{ik\cdot X(r)}
 \sinh(\alpha(k)(T-r)) 
 [2\alpha(k)\widehat\Gamma(k)]^{1/2}\,dr
\end{align*}
for a.e. $(s,k)\in[0,T]\times\mathbb R^d$.
Differentiating with respect to $s$, we conclude that
\[
 \xi^\top J_{T,s}e^{ik\cdot X(s)}
 \sinh(\alpha(k)(T-s))
 [2\alpha(k)\widehat\Gamma(k)]^{1/2}=0
\]
for a.e. $(s,k)\in[0,T]\times\mathbb R^d$.
Since $J_{T,s}$ is non-singular for all $s\in[0,T]$
and, thanks to assumption V4), the matrix
$\widehat\Gamma(k)$ is non-singular in a neighborhood
of $k_0$, the above implies that $\xi=0$.
This concludes the proof of Proposition \ref{AC}.\qed

\subsection{Positivity of $p_{V(0),V(T)}(T,\cdot)$}
\label{sec3.3}
Recall, see \eqref{VW0W1}, that
\begin{align}
  \label{011609-26a}
 V(t,x)
  =
   U (t,x ;T)&+   (2\pi)^{-d/2}
  \int_0^t\int_{\bbR^d}e^{ik\cdot x}\big(2\al(k)\hat
   \Gamma(k)\big)^{1/2}\\
  &
    \times  {\cal K}(t,s,T,k) \hat W(ds,dk)  , \notag
\end{align}
where ${\cal K}(t,s,T,k)$ is given by \eqref{tKst-a}.
Here   $(2\pi)^{-d/2}\hat W(ds,dk)$ is a Gaussian space-time
            noise independent of $\big(\hat W_0, \hat W_1\big)$. To
            simplify, we
            shall drop $\big(\hat W_0, \hat W_1\big)$ from the
            notation throughout this section.
            
            The field $U(t,x;T)$ is measurable w.r.t.
            the
$\sigma$-algebra $\sigma\big(V(0,\cdot), V(T,\cdot)\big)$ generated by
the field $\big(V(0,x), V(T,y)\big)_{(x,y)\in\bbR^{2d}}$.
The realizations of $U(t,x;T)$ are smooth in both $x$ and $t$ variables,
with sublinear growth in $x$ a.s. We can treat $U(t,x;T)$ as a given path that belongs to  the space
$C^1\big([0,T];{\rm E}\big)$ with
\begin{align}
  \label{022309-26}
   & \partial_tU(t,x;T)=U^{(1)}(t,x):=-(2\pi)^{-d/2}\int_{\bbR^d}e^{ik\cdot x}e^{-\al(k)t}\al(k)\hat\Gamma^{1/2}(k)\hat
  W_0(dk)\\
  &
  +
 (2\pi)^{-d/2} \int_{\bbR^d}e^{ik\cdot x} \frac{\cosh(\al(k)t)}
         {\sinh(\al(k)T)}\al(k)\big[\big(1-e^{-2\al(k)T}\big) \hat \Gamma(k)\big]^{1/2} \hat W_1(dk)\notag
\end{align}
and
\begin{align}
\label{032309-26}
   &
     \nabla_xU(t,x;T)=U^{(2)}(t,x):=i(2\pi)^{-d/2}\int_{\bbR^d}e^{ik\cdot x}e^{-\al(k)t} k\otimes\hat\Gamma^{1/2}(k)\hat
  W_0(dk)\\
  &
  +i
 (2\pi)^{-d/2} \int_{\bbR^d}e^{ik\cdot x} \frac{\sinh(\al(k)t)}
         {\sinh(\al(k)T)} k\otimes \big[\big(1-e^{-2\al(k)T}\big) \hat \Gamma(k)\big]^{1/2} \hat W_1(dk).\notag
\end{align}

For $T>0$ we let 
$
\bbH:=L^2\big([0,T] ;L^2(\bbR^d;\bbR^d)\big)
$
be the Cameron-Martin space of $(W(t))_{t\in[0,T]}$.
Let $X(t;v)$ denote the tracer trajectory:
\begin{equation}
\label{eq:tracer-ODE1}
\dot X(t;v)
=
V(t,X(t;v)),
\qquad
X(0;v)=v.
\end{equation}
In the case $v=0$ we write  $X(t)= X(t;0)$.
Let $T>0$ and
$
F:= X(T).
$
Denote by
\(
\Gamma_F
=
\left(
\langle DF_i,DF_j\rangle_{\bbH}
\right)_{i,j=1}^d
\)
the Malliavin covariance matrix of \(F\).

By the   control we mean any element
\(
  h\in \bbH.
\)
 Let 
\begin{align}
  \label{011609-26}
 V_h(t,x)
  =
   U (t,x ;T)&+   (2\pi)^{-d/2}
  \int_0^t\int_{\bbR^d}e^{ik\cdot x}\big(2\al(k)\hat
   \Gamma(k)\big)^{1/2}\\
  &
    \times  {\cal K}(t,s,T,k) \widehat h(s,k)\,dk\,ds , \notag
\end{align}
For a given $h\in \bbH$
  the associated skeleton equation is given by
\begin{equation}
  \label{eq:skeleton1}
  \dot x(r;h)=V\big(r,x(r;h);h\big),
  \qquad
  x(0;h)=0.
\end{equation}
Denote
\begin{equation}
  \label{Phx}
\Phi(h):=x(T;h).
\end{equation}

\subsubsection{Properties of $\Phi$}

\begin{lemma}
  \label{lm020112-26}
  The mapping
  $\Phi:\bbH\to\bbR^d$
is onto.
\end{lemma}
\proof
To prove the conclusion of the lemma it suffices to show that   for every
$z\in\bbR^d$ and $T>0$, one can find a   control $h\in\bbH$ such
that
\begin{equation}
  \label{eq:skeleton1a}
  X_h(T)=z,\quad  X_h(0)=0.
\end{equation}

\subsubsection*{Construction of an auxiliary path}
Fix a smooth path
\(
  \phi:[0,T]\to\bbR^d
\)
such that
\begin{equation*}
  \begin{split}
    &\phi(0)=0,
  \qquad
  \phi(T)=z,\\
  \qquad&
  \dot\phi(0)=U(0,0;T) ,\qquad
  \dot\phi(T)=U(T,z;T).
  \end{split}
\end{equation*}
Let
\begin{equation}
  \label{Gt}
G(t):=\dot\phi(t)-U(t,\phi(t);T).
\end{equation}
In what follows we shall also need that 
\begin{equation}
  \label{012309-26}
 G(T)=0\quad\mbox{and}\quad  \dot G(T)=0.
  \end{equation}
  This condition leads to
  \begin{equation}
    \label{012309-26a}
       \ddot\phi(T)=\partial_tU(T,z;T)+\nabla
       U(T,z;T)\cdot\dot\phi(T)=U^{(1)}(T,z)+U^{(2)}(T,z) U(T,z;T) ,
     \end{equation}  
We are looking for a path of the form
\begin{equation}
  \label{phi-r}
  \phi(t)=\rho_1(t)z+\rho_2(t) U(0,0;T)+\rho_3(t)
  U(T,z;T)+\rho_4(t)U_{\rm ex},
\end{equation}
where $ \rho_1,\rho_2,\rho_3:[0,T]\to\bbR$ are given by
\begin{align*}
  &\rho_1(t)
  =
  \Big[3\left(\frac tT\right)^2
  -
    2\left(\frac tT\right)^3\Big],\quad 
\rho_2(t)
  =
     t  \Big(1  -   \frac tT\Big)^2, \\
  &
    \rho_3(t)
  =
  T\left(\frac tT\right)^2 \Big(  \frac tT -1\Big)
\end{align*}
and $U_{\rm ex}$ to be defined later on. 
We have then
\begin{align*}
 & \rho_j(0)
   =0,\quad j=1,2,3,\\
  & \rho_1(T)
  =1,\quad \rho_j(T)=0,\quad j=2,3,\\
  &
    \dot \rho_1(0)=0,\quad \dot \rho_2(0)= 1,\quad \dot
    \rho_3(0)=0,\quad j=3,\\
  &
    \dot \rho_1(T)=0,\quad \dot \rho_2(T)=0,\quad \dot
    \rho_3(T)=1     
\end{align*}
and
\begin{align*}
  &\ddot\rho_1(T)
  =- \frac 6{T^2}
   ,\quad 
\ddot\rho_2(T)
  =
    \frac{2}{T} , \quad  
  \ddot \rho_3(T)=\frac{4}{T}  .
\end{align*}
Then, we  take $\rho_4:[0,T]\to\bbR$ given by
$$
\rho_4(t) =
    \frac{t^2}{2}  \Big(1  -   \frac tT\Big)^2.
    $$
    We have
\begin{align*}
 & \rho_4(0)
  =\dot\rho_4(0) =0 ,\quad
   \rho_4(T)
  =\dot\rho_4(T) =0 ,\quad
      \ddot \rho_4(T)= 1     
\end{align*}
and
\begin{align*}
  & U_{\rm ex}:= U^{(1)}(T,z)+U^{(2)}(T,z) U(T,z;T)\\
  &-  \big[ \ddot\rho_1(T)z+\ddot\rho_2(T) U(0,0;T)+\ddot\rho_3(T)
  U(T,z;T)  \big].
\end{align*}

\subsubsection*{Construction of the control}
We shall construct $h\in\bbH$ in such a way that
\begin{equation}
  \label{eq:path-control}
  V_h(t,\phi(t))=\dot\phi(t),
  \qquad
  0\leq t\leq T.
\end{equation}
It then follows from uniqueness for the ODE given by \eqref{eq:skeleton1} that
\begin{equation*}
  X_h(t)=\phi(t),
  \qquad
  0\leq t\leq T,
\end{equation*}
and consequently
\(
  X_h(T)=z,
  \)
  concluding the proof of Lemma \ref{lm020112-26}.

  Suppse that $k_0$ and $r>0$ are such that the matrix $\hat
  \Gamma(k)$ is nonsingular for all $k\in B_r(k_0)$, see   condition V
  4) of  Section \ref{sec1}. 
Choose a nonnegative, even function
\(
  \chi\in C^\infty_c(\bbR^d),
  \)
  such that $\chi(k)\equiv 1$ on a ball   $B_r(k_0)$.
Consider controls of the form
\begin{equation}
  \label{eq:control-h}
  \widehat h(s,k)
  =
  \chi(k)
  e^{-ik\cdot \phi(s)} u(s),
\end{equation}
where
\(
  u:[0,T]\to\bbR^d
\)
is to be determined.
Substituting \eqref{eq:control-h} into the expression for $V_h$, we
obtain
\begin{align*}
  V_h(t,\phi(t))
      =
  U(t,\phi(t);T)+\int_0^t M(t,s)u(s)\,ds,
\end{align*}
where
\begin{equation}
  \label{eq:M-kernel}
  M(t,s)
  :=
   (2\pi)^{-d/2}
  \int_{\bbR^d}e^{ik\cdot (\phi(t)-\phi(s))}
   \big(2\al(k)\hat
   \Gamma(k)\big)^{1/2}\chi(k)   {\cal K}(t,s,T,k)  \,dk
 \end{equation}
 and ${\cal K}(t,s,T,k)$ is given by \eqref{tKst-a}.
Thus, condition \eqref{eq:path-control} amounts to solving the
integral equation
\begin{equation}
  \label{051609-26}
  \begin{split}
  &\dot\phi(t)
  =F(t)+
  \int_0^t M(t,s)u(s)\,ds,\quad\mbox{where}\\
  &
  F(t)=U(t,\phi(t);T).
  \end{split}
\end{equation}
       Therefore, $G(t) $, given by \eqref{Gt}, satisfies
       \begin{align}
         \label{061609-26}
                G(t)=\int_0^t M(t,s)u(s)\,ds .
       \end{align}
       Differentiating over $t$ we get
       \begin{align}
         \label{011809-26}
                &  \dot G(t)=\int_0^t \partial_tM(t,s)u(s)\,ds+M_{\chi}u(t),\quad\mbox{where}\\
         &
             M(t,t) =
   (2\pi)^{-d/2}
  \int_{\bbR^d} 
   \big(2\al(k)\hat
           \Gamma(k)\big)^{1/2}\chi(k)  \,dk
           \equiv M_{\chi} .\notag
       \end{align}
      The matrix $M_{\chi}$ is invertible. Furthermore,
       \begin{align*}
         &
         \partial_tM(t,s)  =
   (2\pi)^{-d/2}
  \int_{\bbR^d}
           e^{ik\cdot(\phi(t)-\phi(s))}  \big(2\al(k)\hat
           \Gamma(k)\big)^{1/2} \big[ik\cdot\dot\phi(t)
           \sinh(\al(k)(T-t))\\
         &
           -\al(k) \cosh(\al(k)(T-t)) \big] \frac{\chi(k)}
    {\sinh(\al(k)(T-s))} \,dk, \notag
       \end{align*}

       \subsubsection*{Solution of equation \eqref{011809-26}}

       Equation \eqref{011809-26} is of the form
        \begin{align}
         \label{011909-26}
          &  V(t)=u(t) -\int_0^tK(t,s)u(s)ds,\quad \mbox{where}\quad V(t):=M_{\chi}^{-1}\dot G(t)\quad  \mbox{and}\notag\\
     &      K(t,s):= (2\pi)^{-d/2} M_{\chi}^{-1}\int_{\bbR^d}
           e^{ik\cdot(\phi(t)-\phi(s))}  \big(2\al(k)\hat
       \Gamma(k)\big)^{1/2} \big[\al(k) \cosh(\al(k)(T-t))\\
          &- ik\cdot\dot\phi(t) \sinh(\al(k)(T-t))\big]\frac{\chi(k) }
    {\sinh(\al(k)(T-s))} \,dk.\notag
        \end{align}
         Thanks to \eqref{012309-26} we have
       \(
         V(T)=0 .
         \)
        This is a Volterra equation with a kernel singular at the
        endpoint $T$ of the interval $[0,T]$, i.e.
        $$
        K(T,t)\sim \frac{1}{T-t},\quad T-t\ll 1.
        $$
 
 Introduce
\[
  q_a(r):=\frac{\sinh(ar)}{ar},
  \qquad a>0,\quad r\geq 0,
\]
where $q_a(0):=1$. Then
\begin{equation}
  \label{eq:bridge-kernel-factorization}
  \frac{\sinh(\alpha(k)(T-t))}
       {\sinh(\alpha(k)(T-s))}
  =
  \frac{T-t}{T-s}\cdot
   \frac{q_{\alpha(k)}(T-t)}
       {q_{\alpha(k)}(T-s)}.
\end{equation}
We can therefore write
\begin{equation}
  \label{eq:M-factorization}
  M(t,s)=\frac{T-t}{T-s}\,\widetilde M(t,s),
\end{equation}
where
\begin{align}
  \widetilde M(t,s)
  &:=
  \frac{1}{(2\pi)^{d/2}}
  \int_{\mathbb R^d}
  e^{ik\cdot(\phi(t)-\phi(s))}
  (2\alpha(k)\widehat\Gamma(k))^{1/2}\chi(k)
  \frac{q_{\alpha(k)}(T-t)}
       {q_{\alpha(k)}(T-s)}
  \,dk .
  \label{eq:M-tilde}
\end{align}
In particular, the kernel $\widetilde M(t,s)$ has no singularity and
\begin{equation}
  \label{eq:M-tilde-diagonal}
  \widetilde M(t,t)=M_\chi.
\end{equation}
Equation \eqref{061609-26} can be rewritten in the form
\begin{equation}
  \label{eq:regular-second-kind}
  \begin{split}
    &\dot H(t)
  =
  M_\chi v(t)
  +
  \int_0^t
  \partial_t\widetilde M(t,s)v(s)\,ds,\quad\mbox{where}\\
  &
  H(t):=\frac{G(t)}{T-t},
  \qquad
  v(t):=\frac{u(t)}{T-t}.
  \end{split}
\end{equation}
Thanks to the assumptions made about $\al(k)\hat \Gamma(k)$ we know
that $M_\chi$ is positive definite. It is therefore invertible. We can
write therefore,
\begin{equation}
  \label{eq:regular-second-kind-2}
  \begin{split}
    &
  v(t)
  =
  {\cal V}(t)
  -
  \int_0^t
  M_\chi^{-1}
  \partial_t\widetilde M(t,s)v(s)\,ds,\quad \mbox{where}\\
  &
  {\cal V}(t) :=M_\chi^{-1}\dot H(t).
  \end{split}
\end{equation}
Here
\begin{align}
  \partial_t\widetilde M(t,s)
  &=
  \frac{1}{(2\pi)^{d/2}}
  \int_{\mathbb R^d}
  e^{ik\cdot(\phi(t)-\phi(s))}
  (2\alpha(k)\widehat\Gamma(k))^{1/2}\chi(k)
  \nonumber\\
  &\qquad\times
  \left[
    ik\cdot\dot\phi(t)
    \frac{q_{\alpha(k)}(T-t)}
         {q_{\alpha(k)}(T-s)}
    -
    \frac{q'_{\alpha(k)}(T-t)}
         {q_{\alpha(k)}(T-s)}
  \right]\,dk .
  \label{eq:dt-M-tilde}
\end{align}
         It is shown below that the kernel
         $\partial_t\widetilde M(t,s)$, $0\le s\le t$, has no singularity.
A standard Volterra theory applied to
\eqref{eq:regular-second-kind-2} then yields a bounded, in fact even continuous, solution
$v(\cdot)$ on $[0,T]$. Consequently,
$
  u(t)=(T-t)v(t) ,
$ satisfies 
\(
  u\in L^2([0,T];\mathbb R^d).
\)
It follows from the definition \eqref{eq:control-h}
that $h\in\bbH$. The only thing yet to be shown is that
$\partial_t\widetilde M(t,s)$ has no singularity.

         \subsubsection*{Regularity of  $\partial_t\widetilde M(t,s)$}
         \label{sec4.4}
         Let us verify that the regularized kernel $\partial_t\widetilde M(t,s)$ has no
singularity.
Indeed, the Taylor expansion at $r=0$ gives
\[
  q_a(r)
  =
  \frac{\sinh(ar)}{ar}
  =
  1+\frac{a^2r^2}{6}+O(r^4),
\]
and therefore
\[
  q_a'(r)
  =
  \frac{a^2r}{3}+O(r^3).
\]
In particular,
\begin{equation}
  q_a(0)=1,\qquad q_a'(0)=0.
  \label{eq:q-at-zero}
\end{equation}
Moreover, an elementary inequality shows that
\[
  q_a(r)\geq 1,\qquad a,r>0.
\]
Since $\alpha(k)$ is continuous, bounded from   below and $\chi$ has
compact support, all the above estimates are uniform for
$k\in\operatorname{supp}\chi$. It follows that
$\partial_t\widetilde M(t,s)$ extends continuously to the closed
triangle
\[
  \{(t,s):0\leq s\leq t\leq T\}.
\]

At the corner $(T,T)$, formula \eqref{eq:dt-M-tilde} and
\eqref{eq:q-at-zero} give
\begin{align}
  \partial_t\widetilde M(T,T)
  &=
  \frac{1}{(2\pi)^{d/2}}
  \int_{\mathbb R^d}
  (2\alpha(k)\widehat\Gamma(k))^{1/2}
  \chi(k)\,
  ik\cdot\dot\phi(T)\,dk .
  \label{eq:dt-M-tilde-corner}
\end{align}
Since $\alpha$, $\widehat\Gamma$ and $\chi$ are even, the integrand
in \eqref{eq:dt-M-tilde-corner} is odd in $k$. Hence
\begin{equation}
  \partial_t\widetilde M(T,T)=0.
  \label{eq:dt-M-tilde-zero}
\end{equation}
This ends the proof of the lemma. \qed

\medskip

Let $\bD\Phi(h)\in \bbH$ be the Fr\'{e}chet derivative of $\Phi$
at $h$. Denote by
\[
\gamma_\Phi(h)
=
\left(
\langle \bD \Phi_i(h),\bD \Phi_j(h)\rangle_{\bbH}
\right)_{i,j=1}^d.
\]

\subsubsection{Local invertibility of $\gamma_\Phi$}

\begin{proposition}
  \label{prop010809-26}
  For any $h\in \bbH$ we have
 \begin{equation}
  \label{010809-26}
  {\rm det}\,\big(\gamma_\Phi(h)\big)>0.
\end{equation} 
\end{proposition}
\proof
Differentiating \eqref{eq:tracer-ODE1} with respect to $h$
gives
\begin{equation}
  \label{eq:linearized-trajectory1}
  \begin{split}
&\frac{d}{dt} \bD x(t;h)
=
\nabla_xV(r,x(t;h);h)\, \bD x(t;h)
+
\bD V(t,x(t;h) ;h),
\\
&
\bD x(0;h)=0,\quad\mbox{with}\\
&
\bD V(t,x;s,y):= 1_{[0,t]}(s)   (2\pi)^{-d/2}
 \int_{\bbR^d}e^{ik\cdot (x-y)}\big(2\al(k)\hat
   \Gamma(k)\big)^{1/2}  {\cal K}(t,s,T,k)  dk .
\end{split}
\end{equation}

Let $J_{t,s}(h)$ denote the fundamental matrix associated with the
linearized flow:
\begin{equation}
\label{eq:Jacobian-flow1}
\frac{d}{dt}J_{t,s}(h)
=
\nabla_xV(t,x(t;h);h)J_{t,s}(h),
\qquad
J_{s,s}(h)=I.
\end{equation}
Variation of constants in
\eqref{eq:linearized-trajectory1} yields
\begin{equation}
\label{eq:Dhx-first1}
\bD x(t;h)
 =
\int_0^t
J_{t,s}(h)\,
\bD V(s,x(s;h);h )\,ds.
\end{equation}
Substituting for $\bD V(t,x;s,y)$ we obtain
\begin{align}
\label{eq:Dhx-double1}
&\bD x_j(t;h)_{\ell}(r,y)
 = (2\pi)^{-d/2} 1_{[0,t]}(r) \sum_{m=1}^d  \int_r^t
                         J_{t,s}^{j,m} (h)ds\\
  &
    \times\Big(
\int_{\bbR^d}
   {\cal K}(s,r,T,k)\cos\left(k(x(s;h)-y)\right)
    \big[2\alpha(k)\hat \Gamma(k)\big]^{1/2}_{m,\ell}\Big)dk\notag.
\end{align}
Let ${\cal G}(t;h):=[{\cal G}_{j,j'}(t;h)]_{j,j'}$, where ${\cal G}_{j,j'}(t;h):=\langle \bD x_j(t;h) , \bD
                 x_{j'}(t;h)\rangle_\bbH$. We have
$$
 {\rm det}\,\big(\gamma_\Phi(h)\big)={\rm det}\,\big({\cal G}(T;h)\Big).
 $$
 After straightforward calculations 
  we get
  \begin{align}
    \label{Gjj}
&{\cal G}_{j,j'}(t;h)
                 =  \sum_{m,m' =1}^d\int_0^tdr \int_r^t \int_r^t
                 J_{t,s}^{j,m} (h) J_{t,s'}^{j',m'} (h) ds ds'\\
  &
  \times\Big(
\int_{\bbR^d}
 {\cal K}(s,r,T,k) {\cal K}(s',r,T,k) \exp\left\{ik\cdot(x(s;h)-x(s';h))\right\}
    \big[2\alpha(k)\hat
    \Gamma(k)\big]_{m,m'}\Big)dk \notag . 
\end{align}

 For a given $\xi\in\bbR^d$ we have
\begin{align*}
&\xi^T\cdot {\cal G}(t;h)\xi 
                 =\int_0^tdr\int_{\bbR^d}|{\frak g}(\xi,r,y)|^2dy,\quad\mbox{where}\\
  &
  {\frak g}(\xi,r,y):= (2\pi)^{-d/2}
      \int_r^t
  \xi J_{t,s} (h)ds \Big(
\int_{\bbR^d}
   {\cal K}(s,r,T,k) \exp\left\{ik(x(s;h)-y)\right\}
    \big[2\alpha(k)\hat
    \Gamma(k)\big]^{1/2}dk \Big)\notag. 
\end{align*}
Suppose that $\det(\gamma_\Phi(h))=0$.
Then, taking $t=T$, there exists $\xi\in\mathbb R^d$,
$\xi\ne 0$, such that ${\frak g} (\xi,r,y)=0$ for a.e.
$(r,y)\in[0,T]\times\mathbb R^d$.
Taking the Fourier transform with respect to $y$
and using (\ref{tKst-a}), we obtain
\[
 0=\int_r^T \xi^\top J_{T,s}(h)
 e^{ik\cdot x(s;h)}
 \frac{\sinh(\alpha(k)(T-s))}
      {\sinh(\alpha(k)(T-r))}
 [2\alpha(k)\widehat\Gamma(k)]^{1/2}\,ds
\]
for a.e. $(r,k)\in[0,T]\times\mathbb R^d$.
Differentiating with respect to $r$ and then multiplying by
$\sinh(\alpha(k)(T-r))$  
we conclude that
\[
 \sinh(\alpha(k)(T-r))
 e^{ik\cdot x(r;h)}
 \xi^\top J_{T,r}(h)
 [2\alpha(k)\widehat\Gamma(k)]^{1/2}=0
\]
for a.e. $(r,k)\in[0,T]\times\mathbb R^d$.
This implies $\xi=0$, since $J_{T,r}(h)$ is
non-singular and $\widehat\Gamma(k)$ is strictly
positive definite in $B_r(k_0)$.
We have thus obtained a contradiction.
\qed

\subsubsection{Positivity of $p_{V(0),V(T)}(T,y)$. The end of the
  proof of Theorem \ref{thm012811-26}}

Define
$$
p_*(T,x):=\liminf_{\delta\to0+}\frac{\bbP\big[x(T)\in
  B(x,\delta)\big]}{{\rm vol}\big(B(x,\delta)\big)}.
$$
Our goal in this section is to  show the following.
\begin{proposition}
  \label{thm011009-26}
  We have
  \begin{equation}
    \label{011009-26}
    p_*(T,x)>0,\quad\mbox{for all } x\in\bbR^d.
    \end{equation}
  \end{proposition}
  This result implies of course that $p_{V(0),V(T)}(T,y)>0$, ${\rm
    m}_d$ a.e., which in turn implies the positivity part of the
  conclusion of Theorem \ref{thm012811-26}.
   
  Since the law of $x(T)$, conditioned on $V(0)$ and $V(T)$, is absolutely continuous w.r.t. the Lebesgue
  measure we have  \cite[e.g. Chapter 3, \S 1, Theorem 1.3 (Lebesgue
   differentiation theorem)]{stein}
 $$
p(T,x):=\lim_{\delta\to 0+}\frac{\bbP\big[x(T)\in
  B(x,\delta)\big]}{{\rm vol}\big(B(x,\delta)\big)},\quad\mbox{for
  ${\rm m}_d$ a.e.  } x\in\bbR^d.
$$
We maintain the convention of omitting the subscripts $V(0)$ and
$V(T)$ in our notation of the conditional density of trajectory.

\subsubsection*{The shifted Wiener process}

In this section we denote by $X(t;W)$ the process obtained by solving
the random ODE \eqref{eq:tracer-ODE1} 
and  by $x(t;h)$ the solution of the skeleton equation \eqref{eq:skeleton1},
Informally speaking, we have $x(t;\dot W)=X(t,W)$.
Recall that $p(T,y)$ is the density of the random vector $X(T)$.
We have
\[
D_{s,y}X(t)
=
 1_{[0,t]}(s)  (2\pi)^{d/2} \int_s^tdr\int_{\bbR^d}{\cal K}(r,s,T,k) e^{ik\cdot (X(r)-y)}
J_{t,r} \big[2\alpha(k)\hat \Gamma(k)\big]^{1/2}
 dk
\]
and $\bD x(t;h)(r,y) $ is given by \eqref{eq:Dhx-double1}.
Recall, that   $\Phi(h)=x(T;h)$.
Suppose that $z=(z_1,\ldots,z_d)\in\bbR^d$ and $h\in
\bbH$. Define
\begin{equation}
  \label{TzW}
  W_{z}(t,x;h):=W(t,x)+\sum_{j=1}^dz_j\int_0^tD
  \Phi_j(h;s,x)ds.
\end{equation}
The law of  $W_{z}$  is
absolutely continuous w.r.t. the cylindrical Wiener measure and for any bounded measurable functional $F$ we have we have
\begin{equation}
  \label{021009-26}
  \begin{split}
& \bbE\Big[F(W)\Big]=\bbE\Big[F(W_z){\frak
  J}_z\Big],\quad\mbox{where}\\
&
{\frak
  J}_z:=\exp\left\{-\sum_{j=1}^dz_j\int_0^Tds\int_{\bbR^d}D
  \Phi_j(h;s,x)\cdot W(ds,dx)-\frac12
  \sum_{j,j'=1}^dz_jz_{j'}{\cal G}_{j,j'}(T)\right\}.
\end{split}
\end{equation}
Here ${\cal G}_{j,j'}(t;h)$ is given by  \eqref{Gjj}.
Define
\begin{equation}
  \label{gX}
g(z;W,h):=X(T;W_z)-X(T;W).
\end{equation}
Note that $g(0)=0$.
We also have
\begin{align}
  \label{011109-26}
&
\partial_{z_j}g_\ell(z;W,h)=\langle D X_\ell(T; W_z ),D
                 \Phi_j(h)\rangle_{\bbH}\\
  &
    =\int_0^Tds\int_{\bbR^d}D X_\ell(T;s,y,W_z )\cdot D
  \Phi_j(h;s,y)dy.\notag
\end{align}
Hence
\begin{align*}
&
\partial_{z_j}g_\ell(0;W,h) 
    =\int_0^Tds\int_{\bbR^d}D X_\ell(T;s,y,W )\cdot D
  \Phi_j(h;s,y)dy.
\end{align*}
Informally, if $ W$ is ''close'' to $t\mapsto \int_0^t h(s)ds$,
then 
\begin{align*}
&
\partial_{z_j}g_\ell(0;W,h)\approx \langle D\Phi_\ell(h),D
                 \Phi_j(h)\rangle_{\bbH} .
\end{align*}
As a result, we should have
$
{\rm det}\,\big(\nabla g(0;W,h)\big)\approx {\rm det}\,\big(\gamma_\Phi(h)\big)>0,
$ thanks to Proposition \ref{prop010809-26}. 
To make this argument rigorous, we use the Sobolev embedding. For any $p>d$ we can find  a deterministic constant $C>0$
such that 
\begin{align*}
&
\sup_{|z|\le 1}|g_\ell(\cdot;W,h)|\le
                 C\Big\{\|g_\ell(\cdot;W,h)\| _{L^p(B_1)}+\sum_{j=1}^d\|\partial_{z_j}g_\ell(\cdot;W,h)\|^p_{L^p(B_1)}\Big\}^{1/p}\\
  &
    \le
    C\Big\{\|g_\ell(\cdot;W,h)\|^p_{L^p(B_1)}+\sum_{j=1}^d \|D
                 \Phi_j(h)\|^p_{
    H}\Big\|\|D X_\ell(T,\tau_zW)\|_{
    H}\Big\|^p_{L^p(B_1)}\Big\}^{1/p}
\end{align*}
Here $B_1:=[z\in\bbR^d:|z|\le 1]$. 
In a similar fashion we get
\begin{align}
  \label{GW}
&
\|g(\cdot;W,h)\|_{C^2(B_1)} \le G,\quad \mbox{where}
  \quad 
    G(W):=C\Big\{\|g_\ell(\cdot;W,h)\|^p_{L^p(B_1)}\\
  &
    +\sum_{m=1}^3\sum_{j_1,j_2,j_3=1}^d \|D
                 \Phi_{j_1}(h)\|^p_{
    \bbH}\|D\Phi_{j_2}(h)\|^p_{
    \bbH}\|D\Phi_{j_3}(h)\|^p_{
    \bbH}\Big\|\|D^m X_\ell(T,\tau_zW)\|_{
    \bbH^{\otimes m} }\Big\|^p_{L^p(B_1)}\Big\}^{1/p}\notag
\end{align}


\subsubsection*{Lower bound. The proof of Proposition \ref{thm011009-26}}

We start with the following fact from analysis. In what follows
$B_r:=[z\in\bbR^d:\,|z|< r]$, see    \cite[Theorem F.4  and Remark
F.5]{feehan} .
\begin{lemma}
  \label{xxx}
  Suppose that $f:B_1\to\bbR^d$ is of $C^2$ class of regularity such
  that $f(0)=0$. Denote
  by $J_f(z)$ its Jacobian at $z\in B_1$. Let
  $M>2$ be such that $\|f\|_{C^2(B_1)}\le M$ and $|J_f(0)|\ge
  1/M$. Then, there exist $c_M\in(0,1/M)$ and $\delta_M>0$ such that
  $f$ restricted to $B_{c_M}$ is a diffeomorphism onto an open set
  containing  $B_{\delta_M}$.
  \end{lemma}

Let $f:\bbR^d\to[0,+\infty)$ be bounded and measurable. Given $M>2$,
suppose that $\phi_M,\,\psi_M:[0,+\infty)\to[0,1]$ are $C^\infty$-smooth
and such that $\phi_M(u)\equiv 0$ for $u\le 1/M$ and
$\phi_M(u)\equiv 1$ for $u\ge 2/M$, and $\psi_M(u)\equiv 1$ for $u\le M-1$ and
$\psi_M(u)\equiv 0$ for $u\ge M$. Let also
\begin{equation}
  \label{fg}
{\frak g}(z;W,h):={\rm det}\,\big(\nabla g(z;W,h)\big).
\end{equation}
From \eqref{011109-26} we conclude that
\begin{equation}
  \label{021109-26}
 |{\frak g}(z;W,h)|<+\infty,\quad \mbox{a.s.}
\end{equation}
Define a random field
\begin{equation}
  \label{var:H}
  H_M(z;W,h):=\phi_M \big(\big|{\frak g}(z;W,h)\big|\big)\psi_M\big(G(W)\big)
\end{equation}
Finally suppose that $\rho:\bbR^d\to(0,+\infty)$ is a
$C^\infty$-smooth and $\int_{\bbR^d}\rho(z)dz=1$.

  We can write, using \eqref{021009-26} and \eqref{gX},
  \begin{align}
    \label{010212-26}
    &
     \bbE\Big[ f\big(X(T)\big)\Big]=\int_{\bbR^d}\bbE\Big[
      f\big(X(T;W_z)\big){\frak J}_z\Big]\rho(z)dz\\
    &
      \ge \int_{\bbR^d}\bbE\Big[H_M(z;W)
      f\big(X(T; W_z)\big){\frak J}_z\Big]\rho(z)dz
  \notag \\
        &
      =\int_{\bbR^d}\bbE\Big[H_M(z;W)
      f\big(g(z;W,h)+X(T;W)\big){\frak J}_z\Big]\rho(z)dz.  \notag
  \end{align}
  Fix $M>2$.  Let $c_M>0$ and $\delta_M>0$ as in Lemma \ref{xxx}. From
  \eqref{010212-26} we
  have
  \begin{align*}
    &
     \bbE\Big[ f\big(X(T)\big)\Big] \ge \int_{|z|\le c_M}\bbE\Big[H_M(z;W,h)
      f\big(g(z;W,h)+X(T;W)\big){\frak J}_z, \, W\in A_M(h)\Big]\rho(z)dz.
  \end{align*}
  Here
\[
A_M(h):=
\left[
G(W)\le M,\quad
|\mathfrak g(0;W,h)|\ge\frac1M
\right].
\]
  Changing variables $y=g(z;W,h)$ and applying Lemma \ref{xxx} to $g(\cdot)$, we have
\begin{align*}
    &
     \bbE\Big[ f\big(X(T)\big)\Big] \ge \bbE\Big[\int_{|y|\le \delta_M} H_M\big(g^{-1}(y);W\big)
      f\big(y+X(T;W)\big)\\
    &
      \times{\frak
      J}_{g^{-1}(y)}\rho\big(g^{-1}(y)\big)\frac{dy}{|{\frak g}\big(g^{-1}(y)\big)|}, \, W\in A_M(h)\Big].
\end{align*}
Changing variables $y':=y+X(T;W)$ we conclude further that
\begin{align*}
         \bbE\Big[ f\big(X(T)\big)\Big] \ge \int_{\bbR^d} f(y) dy&\bbE\Big[1_{[|y-X(T;W)|\le \delta_M]} H_M\big(g^{-1}(y-X(T;W));W\big)
  \\
    &
     \times {\frak
      J}_{g^{-1}(y-X(T;W))}\frac{\rho\big(g^{-1}(y-X(T;W))\big)}{|{\frak g}\big(g^{-1}(y-X(T;W))\big)|}, \, W\in A_M(h)\Big].
\end{align*}
Hence,
\begin{equation}
  \label{basic-p}
  \begin{split}
   & p(T,y)\ge {\frak h}_M(y;h),\quad\mbox{where}\\
     &{\frak h}_M(y;h):= \bbE\Big[1_{[|y-X(T;W)|\le \delta_M]} H_M\big(g^{-1}(y-X(T;W));W\big)\\
  &\qquad \qquad \qquad 
   \times
  {\frak
      J}_{g^{-1}(y-X(T;W))}\frac{\rho\big(g^{-1}(y-X(T;W))\big)}{|{\frak
        g}\big(g^{-1}(y-X(T;W))\big)|}, \, W\in A_M(h)\Big].
    \end{split}
  \end{equation}
  Thanks to the fact that $\rho>0$, formula \eqref{021009-26}, \eqref{021109-26} and
  definition \eqref{var:H} we conclude that ${\frak h}_M(y)>0$, iff
  $\tilde{\frak h}_M(y)>0$, where
  \begin{equation}
  \label{basic-p1}
   \tilde{\frak h}_M(y;h):= \bbE\Big[\chi_M\big(|y-X(T;W)|)
   H_M\big(g^{-1}(y-X(T;W));W\big) , \, W\in A_M(h)\Big].
 \end{equation}
 Here $\chi_M:[0,+\infty)\to[0,1]$ is a $C^\infty$-smooth function, such that
 $$
1_{[0, \delta_M/2]}(u)\le \chi_M(u)\le 1_{[0, \delta_M]}(u),\quad u\in[0,+\infty).
 $$
  Therefore, to prove positivity of $p(T,y)$ we need to show 
  \begin{equation}
  \label{031109-26}
  \sup_{M>2,h} \tilde{\frak h}_M(y;h)>0,\quad \mbox{for all}\,y\in\bbR^d.
\end{equation}
Let $x\in\bbR^d$ and a control $h_x\in \bbH$ be
such that
\(
\Phi(h_x)=x(T;h_x)=x.
\)
Let
\(
M_0:= \Big({\rm det}\,\big(\gamma_\Phi(h_x)\big)\Big)^{-1}.
\)
Define
$
{\cal I}:\bbH\to C\big([0,T];L^2(\bbR^d;\bbR^d)\big),
$
by letting ${\cal I}(h)(t):=\int_0^th(s)ds$. Fix $R>0$. Consider the open set
\begin{align*}
{\cal U}(\kappa):=\Big[w\in \bbH:\,\|w-{\cal
  I}(h_x)\|_{R,3,T}<\kappa\Big].
\end{align*}
where the seminorm $\|\cdot\|_{R,3,T}$ is defined in Section
\ref{secB2} of the Appendix.
Given $\epsilon\in(0,\delta_M/2)$, choosing an appropriately small $\kappa>0$,
one may ensure  simultaneously
\begin{equation}
  \label{050212-26}
    |X(T;W)-\Phi(h_x)|<\varepsilon<\frac{\delta_M}{2} ,
    \qquad
    \|DX(T;W)-D\Phi(h_x)\|_\bbH<\varepsilon,
  \end{equation}
  for
$
    W\in {\cal U}(\kappa) $. Thus,
  uniform bounds on the higher derivatives entering $G(W)$ hold, see
Section \ref{secB2} for details.

Choosing $\kappa>0$ sufficiently small we can guarantee therefore that
for any  $W\in {\cal U}(\kappa)$ we have
\begin{align*}
   G(W)\le M_*\quad\mbox{and}\quad 
    \|\bD_{s,y} X(T;W)-D\Phi(h_x)\|_{H_0}<\frac{1}{M_*}.
\end{align*}
for some constant $M_*>0$.

Hence, by the Cauchy--Schwarz inequality,
\begin{align}
\label{eq:jacobian-difference}
 \|\nabla_z g(0;W,h)-\gamma_\Phi(h)\| 
  \le
 \|DX(T;W)-D\Phi(h)\|_{\bbH}
 \|D\Phi(h)\|_{\bbH}.
\end{align}
According to Proposition \ref{prop010809-26}, the matrix
$\gamma_\Phi(h)$ is strictly positive definite.
Denote by $\lambda_h>0$ its smallest eigenvalue.

Consequently, we can choose $\kappa>0$ so small that for any $W\in
{\cal U}(\kappa)$ and $\xi\in\bbR^d$,
\(
 |\nabla_zg(0;W,h)\xi| \ge   \frac{\lambda_h}{2}|\xi|.
\)
Since all the singular values of
$\nabla_zg(0;W,h)$ are bounded from below
by $\lambda_h/2$, we conclude that
\begin{equation}
\label{eq:jacobian-lower-bound}
 |\det\nabla_zg(0;W,h)|
 \ge \left(\frac{\lambda_h}{2}\right)^d.
\end{equation}
Choose $M:=\max\Big\{2,4\left(\frac {2}{\lambda_h}\right)^{d}, M_*+1\Big\}$. With this choice of $M$ we have $ [W\in{\cal U}(\kappa)]\subset [W\in A_M(h)]$.
Recall that $c_M\in[0,1/M],\,\delta_M>0$ are  as in Lemma \ref{xxx}. For $W\in{\cal U}(\kappa)$ define
\(
 g_W
 :=
 g(\,\cdot\,;W,h)\big|_{B_{c_M}}.
\)
Thanks to \eqref{GW} and  Lemma \ref{xxx} the mapping
\(
 g_W:B_{c_M}\longrightarrow g_W(B_{c_M})
\)
is a diffeomorphism and
\(
 B_{\delta_M}\subset g_W(B_{c_M}).
\)
Therefore $g_W^{-1}$ is well defined on $B_{\delta_M}$ and one may
perform the change of variables
\(
 y=g_W(z).
\)

In addition, thanks to \eqref{eq:jacobian-lower-bound}
and the uniform bound on the $C^2$ norm of
$g(\cdot;W,h_x)$, decreasing, if necessary, the
constants $c_M$ and $\delta_M$, we can guarantee that
\[
 H_M(z;W,h_x)=1,\qquad
 |z|\le c_M,\quad W\in {\cal U}(\kappa).
\]
Here the constants $c_M$ and $\delta_M$ are chosen
before the final choice of $\kappa$.

Let
\(
 q(W):=\inf_{|z|\le c_M}{\frak J}_z\rho(z).
\)
Thanks to the continuity and strict positivity of
the mapping $z\mapsto{\frak J}_z\rho(z)$, we have
$q(W)>0$, $\bbP$ a.s. Furthermore, since
\(
 \|g(\cdot;W,h_x)\|_{C^2(B_1)}\le M\),
 for \( W\in {\cal U}(\kappa),
\)
we have, cf \eqref{fg},
\[
 \sup_{|z|\le c_M}
 |\mathfrak g(z;W,h_x)|\le C_d M^d,
 \qquad W\in {\cal U}(\kappa),
\]
for some constant $C_d>0$ depending only on the
dimension $d$.

Thanks to \eqref{050212-26} we have
\[
 B_{\delta_M/2}(x)
 \subset B_{\delta_M}(X(T;W)),
 \qquad W\in {\cal U}(\kappa).
\]
Therefore, using \eqref{basic-p}, we conclude that
for $m_d$ a.e. $y\in B_{\delta_M/2}(x)$,
\begin{align*}
 p(T,y)
 \ge h_M(y;h_x) \ge \frac{1}{C_d M^d}
 \bbE\left[1_{[W \in{\cal U}(\kappa)]}q(W)\right] =:c_x>0.
\end{align*}
The strict positivity of $c_x$ follows from the
fact that $\bbP[U(\kappa)]>0$ and $q(W)>0$,
$\bbP$ a.s.

Consequently,
\begin{align*}
 p_*(T,x)
  =\liminf_{\delta\to0+}
 \frac{1}{m_d(B_\delta(x))}
 \int_{B_\delta(x)}p(T,y)\,dy 
  \ge c_x>0.
\end{align*}
Since $x\in\bbR^d$ was arbitrary, this ends the
proof of the proposition.\qed


\section{Lagrangian process}
\label{sec4}
Suppose that $m\ge2$, $\beta\in(0,1/2)$  and $\om\in \Om$ is such that
$M_m\big({\cal V}_0(\om)\big)<+\infty$ and  $M^{\beta,m}_T( {\cal V}(\om))<+\infty$ for any $T>0$, see
\eqref{Em} and \eqref{Mm}. Then $x(t;{\cal V})$ is defined using
\eqref{aaab1}. We define  an ${\cal E}$-valued stochastic process over $(\Om,{\cal
  F},\bbP)$
\begin{equation}
  \label{etat}
  \eta_t:=\tau_{x(t)}{\cal V}_t(\om).
\end{equation}
 This process is often referred to as a {\em Lagrangian},
or {\em environment} process.

\subsection{Definition of transition probability semigroup}
Using $\bbE_\bullet$, defined in Section \ref{sec4.4aa}, for any $F\in
L^\infty(\pi)$ and $h\ge0$ we let
  \begin{equation}
    \label{070406-25a}
     Q_hF(w)=\bbE_w\Big[F\big(\eta_{h}\big)\Big],\quad\pi\,\mbox{a.s.},
   \end{equation}
 
   \begin{proposition}
     \label{prop040411-26}
     Operator $Q_h$ is well defined, i.e. for any $A\in {\cal
       B}\big({\cal E}\big)$ such that $\pi(A)=0$ we have
     \begin{equation}
       \label{030411-26}
       \int_{\cal E}Q_h1_A(w)\pi(dw)=0,\quad h\ge0.
       \end{equation}
     \end{proposition}
     \proof
     Using Theorem \ref{AC} we can write
     \begin{align*}
      & \int_{\cal E}Q_h1_A(w)\pi(dw)=\bbE\big[1_A\big(\tau_{x(t)}{\cal
       V}_t\big)\big]=\bbE\Big[\bbE\big[1_A\big(\tau_{x(t)}{\cal
        V}_t\big)\big|{\cal V}_0,\, {\cal V}_t\big]\Big]\\
       &
         =\int_{\bbR^d}dz\bbE\Big[1_A\big(\tau_{z}{\cal
         V}_t\big)p_{{\cal V}_0,{\cal
         V}_t}(t,z)\Big]=\lim_{M\to+\infty}\int_{\bbR^d}dz\bbE\Big[1_A\big(\tau_{z}{\cal
         V}_t\big)p_{{\cal V}_0,{\cal V}_t}(t,z),\, p_{{\cal
         V}_0,{\cal V}_t}(t,z)\le M\Big].
     \end{align*}
     We also have
     \begin{align*}
       \bbE\Big[1_A\big(\tau_{z}{\cal
         V}_t\big)p_{{\cal V}_0,{\cal V}_t}(t,z),\, p_{{\cal
       V}_0,{\cal V}_t}(t,z)\le M\Big]\le M\bbE\Big[1_A\big(\tau_{z}{\cal
         V}_t\big)\Big]=M\pi(A)=0
     \end{align*}
     and 
       \eqref{030411-26} follows.
       \qed

       \begin{proposition}
         \label{Q-markov}
         The family of operators $Q_t:L^\infty(\pi)\to L^\infty(\pi)$,
         $t\ge0$ satisfies
         \begin{itemize}
         \item[i)] $Q_0=I$,
           \item[ii)] $Q_t F\ge0$, if $F\ge0$, $F\in L^\infty(\pi)$ and
             $Q_t1=1$, $t\ge0$ and
             \item[iii)] $Q_{t+s}=Q_tQ_s$, $t,s,\ge0$.
           \end{itemize}
         \end{proposition}
         \proof Only part iii) requires a proof. Using Proposition
         \ref{prop011807-25} for any $F\in L^\infty(\pi)$ we  can write
         \begin{align*}
          &
            Q_{t+s}F(w)=\bbE_w\Big[F\big(\eta_{t+s}\big)\Big]=\bbE_w\Big[F\big(\tau_{x(t+s;{\cal V})}{\cal
            V}_{t+s}\big)\Big] =\bbE_w\Big[F\big(\tau_{x(s;{\cal V})}\tau_{
             x(t;\Theta_{s,x(s;{\cal V})}{\cal V})}{\cal
             V}_{t+s}\big)\Big]\\
           &
             =\bbE_w\Bigg[\bbE_w\Big[F\big(\tau_{x(s;{\cal V})}\tau_{
             x(t;\Theta_{s,x(s;{\cal V})}{\cal V})}{\cal
             V}_{t+s}\big)\Big|{\cal F}_s\Big]\Bigg]=\bbE_w\Bigg[\bbE_w\Big[F\Big(\tau_{
             x(t;\Theta_{s,x(s;{\cal V})}{\cal V})}\big(\Theta_{s,  x(s;{\cal V})}{\cal
             V}\big)_t\Big)\Big|{\cal F}_s\Big]\Bigg].
         \end{align*}
         Invoking \eqref{EPhi} we can rewrite the
         rightmost hand side as being equal to
         \begin{align*}
           &
             \bbE_w\Bigg[\bbE_{{\cal V}_s}\Big[F\Big(\tau_{
             x(t;\Theta_{0,x(s;{\cal V})}{\cal V})}\big(\Theta_{0,  x(s;{\cal V})}{\cal
             V}\big)_t\Big) \Big]\Bigg]=\bbE_w\Bigg[\bbE_{\tau_{x(s;{\cal V})}{\cal V}_s}\Big[F\Big(\tau_{
             x(t; {\cal V})}  {\cal
             V} _t \Big) \Big]\Bigg].
         \end{align*}
         The last equality follows from \eqref{010312-26}. The expression on the right hand side equals
         \begin{align*}
            \bbE_w\big[\bbE_{\eta_s}Q_tF(\eta_s) \big]=Q_sQ_tF(w)
         \end{align*}
         and part iii) follows.
         \qed

  Denote by $\big({\cal F}_t\big) _{t\ge0}$ the natural filtration
  corresponding to $(\eta_t) _{t\ge0}$. It coincides with that of
  $({\cal V}_t)_{t\ge0}$. This
    can be seen from the fact that
    $$
{\cal V}_s=\tau_{-X(s;\eta)}\eta_s,\quad\mbox{where}\quad X(s;\eta)=\int_0^t\eta_s(0)ds.
    $$
\begin{theorem}
  \label{markov}
  The process $(\eta_t)_{t
    \ge0}$ is Markovian, in the following sense for any $F\in L^\infty(\pi)$ we have
  \begin{equation}
    \label{070406-25-1}
    \bbE_w\Big[F\big(\eta_{t+s}\big)\Big|{\cal
      F}_s\Big]=Q_tF\big({\eta}_{s}\big),\quad t,s\ge0.
  \end{equation}
  \end{theorem}
  \proof
  The left hand side of \eqref{070406-25-1} equals 
  \begin{align*}
   &   \bbE_{\tau_{x(s;{\cal V})}{\cal V}_s}\Big[F\Big(\tau_{
             x(t; {\cal V})}  {\cal
             V} _t \Big) \Big] =Q_tF\big({\eta}_{s}\big)
  \end{align*}
  and \eqref{070406-25-1} follows.  
  \qed
  \medskip

  \subsection{Definition of a semigroup on $L^1(\pi)$}

  \label{sec4.2}
  Suppose that $\Phi\in L^1(\pi)$ is such that $\Phi\ge0$ and
  $\int_{\cal E}\Phi d\pi=1$. Then,    there exists a unique density  denoted by
$ Q_t^\star \Phi$ such that
\begin{equation}
  \label{030812-26}
\int_{\cal E}1_A Q_t^\star \Phi d\pi=\int_{\cal E}Q_t1_A\Phi d\pi,\quad A\in {\cal B}({\cal E}).
\end{equation}
This relation can be extended to all $\Phi\in L^1(\pi)$ and $F\in
L^\infty(\pi)$ and takes the form
$$
\int_{\cal E} F Q_t^\star \Phi  d\pi=\int_{\cal E}Q_tF\Phi d\pi,\,t\ge0.
$$
Where  $Q_t^\star  L^1(\pi)\to L^1(\pi)$ is a linear operator. Thanks to Proposition \ref{Q-markov} the family of operators $Q_t^\star:L^1(\pi)\to L^1(\pi)$,
         $t\ge0$ 
  satisfies:
         \begin{itemize}
         \item[i)] $Q^\star_0=I$,
           \item[ii)] $Q_t^\star \Phi  \ge0$, if $\Phi  \ge0$, $\Phi  \in L^1(\pi)$ and
             $\int_{\cal E}Q_t^\star \Phi  d\pi =\int_{\cal E}\Phi  
             d\pi $, $t\ge0$, $\Phi  \in L^1(\pi)$ and
             \item[iii)] $Q_{t+s}^\star =Q_t^\star Q_s^\star $, $t,s,\ge0$.
           \end{itemize}
Condition ii) implies that each $Q_t^\star$ is a contraction on $L^1(\pi)$.
Moreover, since  the trajectories  of $(\eta_t)$ are continuous we
have also the following 
  \begin{equation}
    \label{020511-26}
    \lim_{t\to0+}\int_{\cal E} F Q_t^\star \Phi  d\pi=\int_{\cal
      E}F\Phi d\pi,\quad F\in C_b({\cal E}).
    \end{equation}

  \begin{proposition}
  \label{prop:strong-continuity-Q-star}
  The family $(Q_t^\star)_{t\geq 0}$ forms a strongly
  continuous contraction semigroup on $L^1(\pi)$, i.e.
  \begin{equation}
    \label{eq:strong-continuity-Q-star}
    \lim_{t\to 0^+}
    \|Q_t^\star\Phi-\Phi\|_{L^1(\pi)}=0,
    \qquad \Phi\in L^1(\pi).
  \end{equation}
\end{proposition}

\begin{proof}
  Denote by
  \(
    Y_t(y):=x(t;0,y,{\cal V})\), \( y\in\bbR^d,
  \)
  the flow corresponding to the tracer dynamics, see \eqref{aaab1}. By the
  regularity of the realizations of the velocity field,
  the mapping $Y_t:\bbR^d\to\bbR^d$ is, $\bbP$ a.s.,
  a diffeomorphism. Let
  \[
    Z_t(y):=Y_t^{-1}(y),\qquad
    J_t(y):=\det\nabla_y Z_t(y).
  \]
 By the Liouville theorem $J_t(y)>0$. Furthermore,
  \begin{equation}
    \label{eq:inverse-flow-continuity}
    \lim_{t\to 0^+}Z_t(0)=0,\qquad
    \lim_{t\to 0^+}J_t(0)=1,\qquad \bbP\text{ a.s.}
  \end{equation}
Using the change of variables formula we conclude that  for any bounded Borel measurable functions
  $F,\Phi:{\cal E}\to\bbR$ 
  \begin{equation}
    \label{eq:lagrangian-change-of-variables}
    \begin{split}
      \bbE\left[\Phi({\cal V}_0)F(\eta_t)\right] =
      \bbE\left[
        \Phi(\tau_{Z_t(0)}{\cal V}_0)
        F({\cal V}_t)J_t(0)
      \right].
    \end{split}
  \end{equation}
  Taking $F=\Phi=1$ in
  \eqref{eq:lagrangian-change-of-variables}, we obtain in particular
  \(
    \bbE J_t(0)=1\), for \( t\geq 0.
  \)
  Since $J_t(0)\geq 0$, using
  \eqref{eq:inverse-flow-continuity} and Scheff\'e's
  lemma, we conclude that
  \begin{equation}
    \label{eq:jacobian-L1-convergence}
    \lim_{t\to 0^+}\bbE|J_t(0)-1|=0.
  \end{equation}
  By the density argument it suffices to prove
  \eqref{eq:strong-continuity-Q-star} for $\Phi\in C_b({\cal E})$.
  Since the law of ${\cal V}_t$ equals $\pi$ for any
  $t\geq 0$, by virtue of
  \eqref{eq:lagrangian-change-of-variables}, we have
  \begin{align*}
    \int_{\cal E}F(Q_t^\star\Phi-\Phi)\,d\pi =
      \bbE\left[
        F({\cal V}_t)
        \left\{
          \Phi(\tau_{Z_t(0)}{\cal V}_0)J_t(0)
          -\Phi({\cal V}_t)
        \right\}
      \right]
  \end{align*}
  for any $F\in L^\infty(\pi)$. Taking the supremum
  over all $F$ such that
  $\|F\|_{L^\infty(\pi)}\leq 1$, we obtain
  \begin{equation}
    \label{eq:Q-star-L1-estimate}
    \begin{split}
      &\|Q_t^\star\Phi-\Phi\|_{L^1(\pi)} \leq
      \|\Phi\|_\infty\bbE|J_t(0)-1| +
      \bbE\left|
        \Phi(\tau_{Z_t(0)}{\cal V}_0)
        -\Phi({\cal V}_t)
      \right|.
    \end{split}
  \end{equation}
  The first term on the right hand side of
  \eqref{eq:Q-star-L1-estimate} tends to zero, as
  $t\to 0^+$, by virtue of
  \eqref{eq:jacobian-L1-convergence}.
  Furthermore, thanks to the continuity of the trajectories
  of $({\cal V}_t)$ and the strong continuity of the group
  $(\tau_y)_{y\in\bbR^d}$ on ${\cal E}$, by the Lebesgue dominated convergence theorem,
  the second term on the right hand side of
  \eqref{eq:Q-star-L1-estimate} also tends to zero.
  We have therefore proved
  \eqref{eq:strong-continuity-Q-star} for any
  $\Phi\in C_b({\cal E})$.  This concludes the proof of the proposition. 
\end{proof}

\section{Discrete approximation of  the dynamics}
\label{sec5z}

 \label{sec5}
    

\subsection{Finite Dimensional Approximation  of the Eulerian velocity field}
\label{sec10.1}
In this section we construct
a finite dimensional approximation of the field $\big(V(t,x)\big)$
 and present its basic properties.  

\subsubsection{Finite dimensional approximation of   measure $\pi$.}
\label{sec5.1.1}
For an arbitrary integer
$N\geq1$ let $\Lambda_N:=\{j\in \bZ^d:0<| j|\leq N2^N\}$.
Let \[
\Delta_0^{(N)}:=\{k=(k_1,\cdots,k_d)\in \R^d: -2^{-N-1}\leq
k_\ell<2^{-N-1},\,\ell=1,\ldots,d\}
\]
and $\Delta_{ j}^{(N)}:= j 2^{-N}+\Delta_0^{(N)}$, $ j\in \Lambda_N$.



In   Section \ref{sec8.1} we have shown,
 see in particular \eqref{eq:OU-noise-part-a},  the existence of a
 Gaussian white noise spectral measure
$\hat W_0(dk)$ such that 
 \begin{equation}
  \label{hWt1}
  \begin{split}
    &
   \int_{\bbR^d}   V(0,x)\cdot\varphi(x)dx=\frac{1}{(2\pi)^{d/2}}\int_{\bbR^d} \hat\varphi(k)\cdot
    \hat\Gamma^{1/2}(k)\hat W_0  (dk;w),\quad \varphi \in H .
  \end{split}
\end{equation}
Let  
\begin{align*}
& X_{ j}^{(N)} = (X_{ j,1}^{(N)} ,\ldots, X_{ j,d}^{(N)} ),\quad  Y_{
                 j}^{(N)} = (Y_{ j,1}^{(N)} ,\ldots, Y_{ j,d}^{(N)} )
\end{align*}
be the random vectors given by 
 \[
   \begin{split}
 &X_{ j}^{(N)} :=\frac{1}{(2\pi)^{d/2}}
\operatorname{Re}\int_{\Delta_j^{(N)}}
\hat\Gamma^{1/2}(k)\widehat W_0(dk),\\
&
Y_{ j}^{(N)}  :=-\frac{1}{(2\pi)^{d/2}}
\operatorname{Im}\int_{\Delta_j^{(N)}}
\hat\Gamma^{1/2}(k)\widehat W_0(dk). 
\end{split}\]
Since  $\hat W_0 (-A)=
\hat W_0^\star (A)$ and the structure measure $\hat \Gamma$ is absolutely
continuous w.r.t. the Lebesgue measure, we have
$$X_{-{ j}}^{(N)} =X_{ j}^{(N)} ,\quad
Y_{-{ j}}^{(N)} =-Y_{ j}^{(N)} ,\quad \pi-\mbox{a.s.}
$$
In addition  $X_{ j}^{(N)} $,
$Y_{ j}^{(N)} $, ${ j}\in \Lambda_N^+$ are zero mean, independent
real Gaussian random vectors 
over probability space ${\cal T}:=\big({\cal E},{\cal B}({\cal E}),\pi\big)$. Here
$\La_N^+$ is the subset of $\La_N$ consisting of those
${ j}=(j_1,\cdots,j_d)$ whose last non-vanishing component is
positive.  
The covariance  of each pair  $\big(X_{ j}^{(N)} , X_{ j'}^{(N)} \big)$, or
 $\big(Y_{ j}^{(N)} , Y_{ j'}^{(N)} \big)$ equals $\frac{1}{2}S_{ j,j'}^{(N)} $, where
\begin{equation}
\label{2105}
S_{ j,j'}^{(N)} :=\,\delta_{j,j'}\int\limits_{\Delta^{(N)}_{ j}}
\hat{\Gamma}( k) \,d k, \quad{ j,j'}\in \Lambda_N^+.
\end{equation}
Let $\Upsilon_N$ denote the cardinality of $\La_N^+$. Set ${\cal
  E}^{(N)}:=\mathop{(\bbR^d)}^{2\Upsilon_N}$ and 
${\frak q}_N:{\cal E}\rightarrow {\cal
  E}^{(N)}$
 by
 \begin{equation}
   \label{qN}
{\frak q}_N :=\left(X_{ j}^{(N)} , \,Y_{ j}^{(N)} \right)_{
{ j}\in \Lambda_N^+}.
\end{equation}
\begin{remark}
  To simplify the notation we have assumed above that   
\(
\hat\Gamma(k_j)>0
\)  for some $k_{ j}\in \Delta_j^{(N)}$. Then,  the matrix $S_j^{(N)}:=S_{j,j}^{(N)}$
is strictly positive definite, so its range is entire $\bbR^d$.
Otherwise we could define the finite-dimensional state
space as
\[
 {\cal E}^{(N)}=
 \prod_{j\in\Lambda_N^+}
 \big({\rm Ran} S_j^{(N)}\times {\rm Ran} S_j^{(N)}\big).
\]
Here 
${\rm Ran} S_j^{(N)}$ is the range of the matrix.
\end{remark}
Let
${\frak j}_N:{\cal E}^{(N)}\rightarrow {\cal E}$ be defined by
\begin{equation}
  \label{jN}
{\frak j}_N(\bba,\bbb)( x):=\sum\limits_{{ j}\in\La_N}\,(
a_{ j}\cos( k_{ j}\cdot x)+b_{ j}\sin( k_{ j}\cdot x)), \quad x\in
\bbR^d,
\end{equation}
 with the convention $a_{-{ j}}=a_{ j}$, $b_{-{ j}}=-b_{ j}$. Here
 $k_{ j}\in \Delta_j^{(N)}$ is assumed to satisfy  $k_{ j}=-k_{ -j}$
 and 
\(
\hat\Gamma(k_j)>0.
\)
 To simplify the presentation, throughout this section
we shall assume that the finite dimensional
approximations are constructed in such a way that
\begin{equation}
  \label{eq:embedding-approx}
 {\frak j}_N({\cal E}^{(N)})\subseteq{\cal E},
  \qquad N\geq 1.
\end{equation}
This assumption is made solely for notational
convenience and can be dispensed with, as explained
in Section~\ref{rem:embedding-approx} below.



 For the abbreviation sake we
 write  $\bba$ to denote the entire ensemble
$a_{ j},\,{ j}\in \La_N^+$ and $\bbb$ for $b_{ j},\,{ j}\in \La_N^+$.

Let $\mu^{(N)}:=\pi\,{\frak q}_N^{-1}$. It is a Gaussian measure on
${\cal E}^{(N)}$, which is the joint law of
$\left(X_{ j}^{(N)} ,\, Y_{ j}^{(N)} \right)_{ { j}\in \La_N^+}$. Its characteristic
function equals
\begin{equation}
\label{10115}
\Xi({\bf \xi},{\bf \eta} )=\prod\limits_{{ j}\in\Lambda_N^+}
\exp\left\{-\frac{1}{4}\left(S_{ j}^{(N)}  \xi_{ j}\cdot
\xi_{ j}+S_{ j}^{(N)} \eta_{ j}\cdot \eta_{ j}\right)\right\},
\end{equation}
where $(\xi,{\bf
\eta}):=\left(\xi_{ j},\eta_{ j}\right)_{{ j}\in\La_N^+}\in
{\cal E}^{(N)}$ and
\begin{equation}
\label{2105a}
S_{ j,\ell,\ell'}^{(N)} =\int\limits_{\Delta^{(N)}_{ j}}
\hat{\Gamma}_{\ell,\ell'}( k) \,d k.
\end{equation}
We shall denote by ${\cal
T}^{(N)}$ the probability triple
$({\cal E}^{(N)},{\cal B}_N,\mu^{(N)})$, with ${\cal B}_N$ the Borel
$\sigma$-algebra of subsets of ${\cal E}^{(N)}$.
Let $\pi^{(N)}$ be a Gaussian measure on $({\cal E},{\cal B}({\cal E}))$ that
corresponds to $\mu^{(N)}$ via embedding ${\frak j}_N$, i.e.
\begin{equation}
\label{2315}
\pi^{(N)}:=\mu^{(N)}\,{\frak j}_N^{-1}.
\end{equation}

Checking that covariance matrices corresponding to the measures  $\pi^{(N)}$
converge, as $N\rightarrow+\infty$, to that of $\pi$  we conclude, see
Proposition \ref{prop030412-26} below, that
\begin{equation}
  \label{040511-26}
  \pi^{(N)}\Rightarrow \pi\quad\mbox{ over }{\cal E},\quad\mbox{ as
  }N\uparrow+\infty.
  \end{equation}

For any  $(\bba,\bbb):=(a_{ j},b_{ j})_{{ j}\in\La_N^+}$
and $ x\in \mathbb R^d$ we define
\[
\tau_{ x}^{(N)}(\bba,\bbb):=\left(a_{ j}\,\cos( k_{ j}\cdot x)+
b_{ j}\,\sin( k_{ j}\cdot x),-a_{ j}\,\sin( k_{ j}\cdot x)+
b_{ j}\,\cos( k_{ j}\cdot x)\right)_{{ j}\in\La_N^+}.
\]
Obviously $\mu^{(N)}\tau^{(N)}_ x=\mu^{(N)}$ and
${\frak j}_N\circ\tau^{(N)}_ x=\tau_ x\circ {\frak j}_N$, $ x\in\bbR^d$. We
can introduce the gradient operator
 $\nabla^{(N)}=(D_{1,N},\cdots,D_{d,N})$
 as the $L^2(\mu^{(N)})$--generator of the
 group of motions $U^ x_N F:=F\circ\tau^{(N)}_ {x}$, $ x\in\bbR^d$. 
 The abstract laplacian is given by
\[
\Delta^{(N)}F:=D_{1,N}^2F+\cdots+D_{d,N}^2F,\mbox{ for any }F\in
L^2(\mu^{(N)})\cap C^\infty({\cal E}^{(N)}).
\]

 \subsubsection{Hermite polynomials - Gaussian chaos}
Let $n\geq0$ be an integer. We denote by ${\cal P}_n^{(N)}$ the
space of all polynomials in variables $(\bba,\bbb)$ of degree at most $n$,
${\cal P}^{(N)}$ the space of all polynomials and
 ${\cal H}_n^{(N)}:={\cal P}_n^{(N)}\ominus{\cal P}_{n-1}^{(N)}$ the space of
 all Hermite polynomials of degree $n\geq0$
corresponding to the measure $\mu^{(N)}$. Here ${\cal
P}_{-1}^{(N)}:=\{0\}$. By $\frak p_n^{(N)}$ we denote the
$L^2(\mu^{(N)})$--orthogonal projection onto ${\cal H}_n^{(N)}$.

 Let $F\in {\cal P}^{(N)}$, a direct calculation shows that
\begin{equation}\label{51802}
  \nabla^{(N)}\,F(\bba,\bbb)
=\sum\limits_{{ j}\in\La_N^+}\, k_{ j}\,(b_{ j}\cdot\nabla_{a_{ j}}-
a_{ j}\cdot\nabla_{b_{ j}})F(\bba,\bbb),
\end{equation}
and
\begin{equation}\label{51802b}
  \Delta^{(N)}\,F 
=\sum\limits_{{ j},{ j}'\in\La_N^+}\, k_{ j}\cdot k_{{ j}'}\,(b_{ j}\cdot\nabla_{a_{ j}}-
a_{ j}\cdot\nabla_{b_{ j}})\,(b_{{ j}'}\cdot\nabla_{a_{{ j}'}}-
a_{{ j}'}\cdot\nabla_{b_{{ j}'}})F .
\end{equation}
Here $\nabla_{a_{ j}}$, $\nabla_{b_{ j}}$ correspond to the
"standard"
gradient operators in  $\R^d$ space with respect to the indicated
variables.




\subsubsection{Approximation of the Markovian dynamics.}  Let $\bw_{ j}^{(N)}(\cdot)$, $\tilde{\bw}_{ j}^{(N)}(\cdot)$, ${ j}\in\La_N^+$ be
independent standard $d$ dimensional Brownian motions over ${\cal T}_W:=(\Om,{\cal F},\bbP)$ and
\begin{equation}
\label{2401}
\epsilon_{ j}^{(N)}:=\sqrt{\al(k_{ j})\,S_{ j}^{(N)}},\quad\forall\,{ j}\in \Lambda_N^+.
\end{equation}
 Let also   $(\bba,\bbb):=(a_{ j},b_{ j})_{ { j}\in
\Lambda_N^+}$ be given. We  define
\begin{equation}
  \label{OmN}
\Om^{(N)}(t;\bba,\bbb,\om)\linebreak:=\left(a_{ j}(t;\bba,\bbb,\om),b_{ j}(t;\bba,\bbb,\om)\right)_{
  { j}\in \Lambda_N^+},\quad t\geq0
\end{equation}by
\begin{equation} \label{0311} \left\{ \begin{array}{l} d
a_{ j}(t;\bba,\bbb,\om)=-\al(k_{ j}) a_{ j}(t;\bba,\bbb,\om)d t+\epsilon_{ j}^{(N)} d\bw_{ j}^{(N)}(t;\om),\\
 d b_{ j}(t;\bba,\bbb,\om)=-\al(k_{ j}) b_{ j}(t;\bba,\bbb,\om)d t+\epsilon_{ j}^{(N)} d\tilde{\bw}_{ j}^{(N)}(t;\om),
\end{array}
\right.
\end{equation}
with $a_{ j}(0;\bba,\bbb,\om)=a_{ j}$,  $b_{ j}(0;\bba,\bbb,\om)=b_{ j}$, ${ j}\in
\Lambda_N^+$.
Equations
(\ref{0311}) can be explicitly solved and we can write that
\begin{equation}
  \label{011911-26}
\Om^{(N)}(t;\bba,\bbb,\om)=\Theta(t;\bba,\bbb)+\Xi(t;\om),
\end{equation}
with
\[
\Theta(t;\bba,\bbb):=( e^{-\al(k_{ j})t} a_{ j}, e^{-\al(k_{ j})t} b_{ j})_{{ j}\in\La_N^+},
\]
\[
\Xi(t;\om):=\left(\int\limits_0^t e^{-\al(k_{ j})(t-s)}\epsilon_{ j}^{(N)} d\bw_{ j}^{(N)}(s;\om),
\int\limits_0^t e^{-\al(k_{ j})(t-s)}\epsilon_{ j}^{(N)} d\tilde{\bw}_{ j}^{(N)}(s;\om)\right).
\]

Let
\(
{\cal V}^{(N)}(t;w,\om):={\frak j}_N\circ\Om^{(N)}(t;{\frak q}_N(w),\om)\), \( t\geq0
\)
be an Ornstein-Uhlenbeck process over ${\cal T}_W\otimes{\cal T}$ with values  in ${\cal E}$ and
$V^{(N)}(t,x)$  the corresponding random fields given by
\begin{equation}
  \label{VNx0}
  \begin{split}
    &v^{(N)}(t,x; \bba,\bbb,\om) := {\frak j}_N\circ\Om(t; \bba,\bbb,\om)(x)
    \\
    &
    =\sum\limits_{{ j}\in\La_N}\,(
a_{ j}(t)\cos( k_{ j}\cdot x)+b_{ j}(t)\sin( k_{ j}\cdot x)),\quad
t\geq0,\,x\in\bbR^d.
\end{split}
\end{equation}
Note that 
\begin{equation}
  \label{VNx}
V^{(N)}(t,x;w,\om) :={\frak j}_N\circ\Om(t;{\frak q}_N(w),\om)(x) =v^{(N)}(t,x; {\frak q}_N(w),\om) ,\quad t\geq0.
\end{equation} We define also
\[
W^{(N)}(t;w,\om):={\frak j}_N\circ \Theta(t; {\frak q}_N(w)),
\]
and
\[
S^{(N)}(t;\om):={\frak j}_N\circ \Xi(t;\om),
\]
the respective ${\cal E}$--valued Gaussian processes over ${\cal T}$ and ${\cal T}_W$.
To avoid introducing an additional notation we shall denote the corresponding random fields
by the same symbols.

Recall that we introduced in   Section \ref{sec8.1} Gaussian random fields
$\big( Z(t,x)\big)$
$\big(V_0(t,x)\big)$, see   \eqref{eq:OU-noise-part-a} and \eqref{eq:OU-noise-part-b}.


  \begin{proposition}
  \label{prop030412-26}
  The processes $(W^{(N)}(t))$ and $(S^{(N)}(t))$, can be realized on the same
  probability space as the processes $(V_0(t))$ and
  $(Z(t))$, respectively,
  in such a way that for any $T>0$, $m\in\bbR$ and $s>d$
  we have (see Section \ref{sec2.1a} for the definition of the space $H_{-s,m}$) 
  \begin{equation}
    \label{eq:strong-convergence-eulerian}
    \begin{split}
      &\lim_{N\to+\infty}
      \bbE\sup_{t\in[0,T]}
      \|W^{(N)}(t)-V_0(t)\|_{H_{-s,m}}^2=0,\\
      &\lim_{N\to+\infty}
      \bbE\sup_{t\in[0,T]}
      \|S^{(N)}(t)-Z(t)\|_{H_{-s,m}}^2=0.
    \end{split}
  \end{equation}
  In particular,
  \(
    \pi^{(N)}\Rightarrow\pi\)
     over ${\cal E}$ 
   and
  \(
    {\cal V}^{(N)}\Rightarrow{\cal V}\)
     over $C([0,+\infty);{\cal E})$.
\end{proposition}
The proof of the proposition is  quite standard and is presented in Section \ref{secC1} of the Appendix.

Let $(P^t_N)$, ${\cal M}_N$, ${\cal E}_{{\cal
M}_N}(\cdot,\cdot)$ be  the respective $L^2(\mu^{(N)})$ semigroup
and generator and   Dirichlet form
corresponding to the process
$\Om^{(N)}(\cdot)$ given by (\ref{0311}).
\
\begin{proposition}
\label{083101} ${\cal P}^{(N)}$ forms a core of the generator of
${\cal M}_N$ and
\begin{equation}\label{083101b}
  {\cal M}_NF=\sum\limits_{{ j}\in \La_N^+}\al(k_{ j})({\cal M}_{a_{ j}}+{\cal
  M}_{b_{ j}})F,
\end{equation}
with
\begin{eqnarray}
\label{102401}
{\cal
M}_{a_{ j}}F(\bba,\bbb):=\frac12(S_{ j}^{(N)}\nabla_{a_{ j}},
\nabla_{a_{ j}})F(\bba,\bbb)-a_{ j}\cdot\nabla_{a_{
  j}}F(\bba,\bbb),&\nonumber\\
  \\
 {\cal
M}_{b_{ j}}F(\bba,\bbb):=\frac12 (S_{ j}^{(N)}\nabla_{b_{ j}},\nabla_{b_{ j}})F(\bba,\bbb)
-b_{ j}\cdot\nabla_{b_{ j}}F(\bba,\bbb),&\quad
\forall\, F\in {\cal P}^{(N)} . \nonumber
\end{eqnarray}
Here, as before, $(\bba,\bbb)=(a_{ j},b_{ j})_{{ j}\in\La_N^+}$.
\end{proposition}
\proof
The fact that ${\cal P}^{(N)}$ is a core can be seen from the fact
 that it is a dense subset of $L^2(\mu^{(N)})$ which is invariant
 under the semigroup $\left(P^t_N\right)_{t\geq0}$, see e.g. Proposition 3.3 of
\cite{ethier-kurtz}. Formulas (\ref{083101b}) and (\ref{102401}) follow from a direct calculation using It\^o
formula.
\qed

$V^{(N)}(\cdot)$ is
 an approximation of $V(\cdot)$ in the following sense.
 Let
$\Pi_N:L^2(\mu^{(N)})\rightarrow L^2(\pi )$,  $J_N:{\cal P}^{reg}\rightarrow
{\cal P}^{(N)}$ be the linear maps given by (cf \eqref{qN})
\begin{equation}
  \label{010812-26}
  \begin{split}
   & \Pi_N F(w)=F({\frak q}_N(w)), \quad w\in {\cal E}\quad\mbox{and}\\
 & J_N F(\bba,\bbb)=F({\frak j}
 _N(\bba,\bbb)), \quad (\bba,\bbb)\in  {\cal E}^{(N)}.
\end{split}
\end{equation}
\begin{proposition}
\label{prop2171}
~~~~~~~~~~~\\
\indent$i)$ For any $F\in {\cal P}^{reg} $ we have
\begin{equation}\label{312}
 \lim\limits_{N\uparrow+\infty}\Pi_NP^t_NJ_N F=P^t
F\,\,\mbox{ in any }L^p(\pi), \,p\in[1,+\infty).
\end{equation}

$ii)$ For any  $F\in {\cal P}^{reg}$ we have $F\in D({\cal E}_L)$
and
\begin{equation}\label{326}
\lim\limits_{N\rightarrow+\infty} {\cal E}_{{\cal M}_N}( J_NF,J_NF)={\cal E}_L( F, F).
\end{equation}

$iii)$ {\em The  Logarithmic Sobolev Inequality.} For
any $N\geq1$ and $F\in D({\cal E}_{{\cal M}_N})$
 \begin{equation}
\label{20112} a\int\limits_{}|F|^2\log |F|\,d\mu^{(N)}\leq {\cal
E}_{{\cal M}_N}(F,F)+a\|F\|_{L^2(\mu^{(N)})}^2\log\|F\|_{L^2(\mu^{(N)})} .
\end{equation}

$iv)$
Similarly, for any $F\in D({\cal E}_L)$
\begin{equation}
\label{2011} a\int|F|^2\log |F|d\pi\leq
{\cal E}_L(F,F)+a\|F\|_{L^2}^2\log\|F\|_{L^2} .
\end{equation}

$v)$  {\em Spectral gap estimate.} 
  For any $F\in {\cal H}_{n}^{(N)}$ we have
\begin{equation}
\label{2011b} na\|F\|_{L^2(\mu^{(N)})}^2\leq
{\cal E}_{{\cal M}_N}(F,F)\le \frac{n}{a}\|F\|_{L^2(\mu^{(N)})}^2 .
\end{equation}

\end{proposition}

\begin{proof}
We start with part i). It suffices to consider
\begin{equation}
  \label{Fw}
F(w)=\prod_{\ell=1}^m\mathcal W(\varphi_\ell;w),
\qquad
\varphi_1,\ldots,\varphi_m\in\mathcal S(\mathbb R^d).
\end{equation}
By the Mehler representation,
\[
\Pi_N P_t^N J_NF(w)
=
\mathbb E_W
\left[
F\bigl(W^{(N)}(t;w)+S^{(N)}(t)\bigr)
\right].
\]
Likewise,
\[
P_tF(w)
=
\mathbb E_W
\left[
F\bigl({\frak V}_0(t;w)+{\frak Z}(t)\bigr)
\right].
\]

The spectral approximations defining ${\frak q}_N$, see \eqref{qN}, imply
that, for every $\varphi\in\mathcal S(\mathbb R^d)$,
\[
\mathcal W(\varphi;W^{(N)}(t))
\longrightarrow
\mathcal W(\varphi;{\frak V}_0(t))
\quad\text{in }L^2(\pi).
\]
Moreover, the stochastic convolutions
$S^{(N)}(t)$ and $Z(t)$ can be realized using
the same spectral Wiener noise, so that
\[
\mathcal W(\varphi;S^{(N)}(t))
\longrightarrow
\mathcal W(\varphi;{\frak Z}(t))
\quad\text{in }L^2(\mathbb P).
\]
Both convergences follow from the Gaussian
isometry, the convergence of the spectral
approximations, and the boundedness and
continuity of $\alpha$.

Since the random variables involved are Gaussian,
the convergence holds in every finite $L^p$.
Hölder's inequality then gives convergence of
their polynomial products. Applying Jensen's
inequality to the conditional expectation with
respect to the Wiener noise, we conclude that
\[
\lim_{N\to+\infty}
\|\Pi_NP^t_NJ_NF-P_tF\|_{L^p(\pi)}=0,
\qquad 1\leq p<+\infty.
\]
This proves i) for $F\in {\cal P}^{reg}$.

To prove part  ii), let $F$ be of the form 
\(
F(w)=f\bigl(\mathcal W(\varphi_1;w),
\ldots,\mathcal W(\varphi_m;w)\bigr),
\)
where $f$ is a polynomial and
$\varphi_1,\ldots,\varphi_m\in
\mathcal S(\mathbb R^d)$.
We have  $F\in D(\mathcal E_M)$ and the Dirichlet form can be written as 
\[
\mathcal E_L(F,F)
=
\sum_{r,s=1}^m
\langle A\varphi_r,\varphi_s\rangle_H
\int
\partial_r f(X)\partial_s f(X)\,d\pi,
\]
where
\(
X=(\mathcal W(\varphi_1),\ldots,
\mathcal W(\varphi_m)).
\)
Using (\ref{083101b})--(\ref{102401}) and the chain rule,
we obtain
\[
\mathcal E_{{\cal M}_N}(J_NF,J_NF)
=
\sum_{r,s=1}^m c_{rs}^{(N)}
\int
\partial_r f(X^{(N)})
\partial_s f(X^{(N)})\,d\mu^{(N)},
\]
where
\[
X^{(N)}
=
\bigl(\mathcal W(\varphi_1;{\frak j}_N(\bba,\bbb)),
\ldots,
\mathcal W(\varphi_m; {\frak j}_N(\bba,\bbb))\bigr)
\]
and $c_{rs}^{(N)}$ are some constant coefficients.
By the definitions of ${\frak j}_N$ and $S_j^{(N)}$,
the spectral approximation gives
\[
c_{rs}^{(N)}
\longrightarrow
\langle A\varphi_r,\varphi_s\rangle_H
=
\int_{\mathbb R^d}
\alpha(k)\widehat\Gamma(k)
\widehat\varphi_r(k)\cdot
\overline{\widehat\varphi_s(k)}\,dk,\quad \mbox{as }N\to+\infty.
\]
Furthermore, the covariance matrices of
$X^{(N)}$ converge to that of $X$.
Since the integrands are polynomials,
their Gaussian expectations converge.
Consequently, \eqref{326} follows.  

For iii), recall that $\mu^{(N)}$ is a
Gaussian measure whose covariance matrices
in the $a_j$ and $b_j$ variables equal
$S_j^{(N)}/2$, see \eqref{2105a}.
The classical Gaussian logarithmic Sobolev
inequality yields
\[
\begin{aligned}
&\int |G|^2\log|G|\,d\mu^{(N)}
-\|G\|_{L^2(\mu^{(N)})}^2
 \log\|G\|_{L^2(\mu^{(N)})}\\
&\quad\leq
\frac12\sum_{j\in\Lambda_N^+}
\int\Big[
(S_j^{(N)}\nabla_{a_j}G,\nabla_{a_j}G)
+
(S_j^{(N)}\nabla_{b_j}G,\nabla_{b_j}G)
\Big]\,d\mu^{(N)}.
\end{aligned}
\]
Since $\alpha(k_j)\geq a$, the right hand
side is bounded by
$a^{-1}\mathcal E_{{\cal M}_N}(G,G)$.
This proves (\ref{20112}), first for polynomials
and then for all $G\in D(\mathcal E_{{\cal M}_N})$
by approximation.
Finally, let $F\in\mathcal P^{\rm reg}$.
Applying (\ref{20112}) to $J_NF$ and using
(\ref{326}), we may pass to the limit as
$N\to+\infty$ and obtain \eqref{2011} for $F\in \mathcal P^{\rm reg}$.
By Proposition \ref{prop010412-26}, $\mathcal P^{\rm reg}$
is a form core for $\mathcal E_L$. 
The extension of the preceding inequality
to every $F\in D(\mathcal E_L)$ follows
from approximation in the form norm and
the lower semicontinuity of the entropy
under strong $L^2(\pi)$ convergence.
This proves iv).

{\em Proof of v)}
To prove part v), note that, by Proposition \ref{083101},
${\cal M}_N$ is the generator of a finite-dimensional
Ornstein--Uhlenbeck semigroup. 
Since $a^{-1}\ge \alpha(k_j)\ge a$, we conclude   (\ref{2011b}) from the definition of the Dirichlet form.

\end{proof}

\subsection{Finite dimensional approximation of the Lagrangian process.}
\label{sec5.2}

For $(\bba,\bbb)\in {\cal E}^{(N)}$ we define, cf \eqref{VNx0},
\begin{equation}
\label{kiib1} \left\{
\begin{array}{l}
\dfrac{d x^{(N)}(t; \bba,\bbb,\om)}{dt}=v^{(N)}\big(t, x^{(N)} 
  (t;\bba,\bbb,\om);\bba,\bbb,\om\big) ,\quad t\ge0,
  \\
\\  x^{(N)} (0; \bba,\bbb,\om)=0.
\end{array}
\right. \end{equation}
Then    $ x^{(N)} (t;w,\om):=x^{(N)}(t; {\frak q}_N(w),\om)$ is the solution of the ODE
\begin{equation}
\label{kiib} \left\{
\begin{array}{l}
\dfrac{d x^{(N)}(t;w,\om)}{dt}=V^{(N)}(t, x^{(N)} 
  (t;w,\om);w,\om) ,\quad t\ge0,
  \\
\\  x^{(N)} (0;w,\om)=0.
\end{array}
\right. \end{equation}

 Set
\begin{equation}\label{112701}
   \eta^{(N)} (t;  \bba,\bbb,\om):=
 \tau^{(N)}_{ x^{(N)} 
 (t; \bba,\bbb,\om} \Om^{(N)}(t;\bba,\bbb,\om),\quad
\,(\bba,\bbb,\om )\in {\cal E}^{(N)}\times \Sigma,\quad t\geq0
\end{equation}
 for any $(\bba,\bbb)=(a_j ,b_j )_{j \in
 \La_N^+}\in{\cal E}^{(N)}$.
It is an ${\cal E}^{(N)}$--valued process defined over
${\cal T}_W $.
\begin{proposition}
\label{prop083102}
{\em i}$)$ For any $(\bba,\bbb)\in {\cal E}^{(N)}$ the process
$\eta^{(N)} (\cdot)=(\tilde{a}_j (\cdot;\bba,\bbb),$$
\tilde{b}_j (\cdot;\bba,\bbb))_{j \in\La_N^+}$
is an ${\cal E}^{(N)}$--valued diffusion   described by the
stochastic differential equation
\begin{align}\label{083103}
d\tilde{a}_j (t;\bba,\bbb)&=\left[-\al(k_j)\tilde{a}_j (t;\bba,\bbb)+
2\left(\sum\limits_{j '\in\La_N^+}\tilde{a}_{j '}(t;\bba,\bbb)\right)
\cdot
 k_j \,\tilde{b}_j (t;\bba,\bbb) \right]dt\nonumber\\
&+\epsilon_j ^{(N)}\,d\tilde{\bw}_j (t) \nonumber\\
d\tilde{b}_j (t;\bba,\bbb)&=\left[-\al(k_j)\tilde{b}_j (t;\bba,\bbb)-
2\left(\sum\limits_{j '\in\La_N^+}\tilde{a}_{j '}(t;\bba,\bbb)\right)\cdot
 k_j \,\tilde{a}_j (t;\bba,\bbb) \right]\,dt\nonumber\\
&+\epsilon_j ^{(N)}\,d\tilde{\bw}_j '(t) \nonumber\\
\tilde{a}_j (0;\bba,\bbb)&=a_j ,\quad\tilde{b}_j (0;\bba,\bbb)=b_j ,
\quad\forall\,j \in\La_N^+.\qquad\qquad\qquad\qquad\qquad
\qquad\qquad\end{align} Here
$\left(\tilde{\bw}_j (\cdot),\tilde{\bw}_j '(\cdot)\right)_{j \in\La_N^+}$,
$\tilde{\bw}(\cdot)$ are mutually independent standard
$d$-dimensional Brownian motions $($recall also that
$\epsilon_j ^{(N)}$ is given by $(\ref{2401})$$)$.

{\em ii}$)$  The generator of the diffusion described by $(\ref{083103})$ is
given by
\begin{equation}\label{112807}
  {\cal L}_{N}F=\big(\ {\cal M}_N+{\cal S}_N+{\cal A}_N\big)F,\quad F\in
C_0^\infty({\cal E}^{(N)}),
\end{equation}
where
\begin{eqnarray}
{\cal S}_NF:= -\frac12 \big(\nabla^{(N)}\cdot \mathbb{V}^{(N)}\big)F,&\nonumber\\ {\cal
A}_NF:=\mathbb{V}^{(N)}\cdot\nabla^{(N)} F +\frac12(\nabla^{(N)}\cdot \mathbb{V}^{(N)})F,&\quad F\in
C^\infty_0({\cal E}^{(N)}).\label{112807b}
\end{eqnarray}
 Here $\nabla^{(N)}$ is defined in \eqref{51802} and 
\begin{equation}
\label{2321}
\mathbb{V}^{(N)}(\bba,\bbb):=(\mathbb{V}^{(N)}_1(\bba,\bbb),\cdots,
\mathbb{V}^{(N)}_d(\bba,\bbb)):=2\sum\limits_{j \in \La_N^+}a_j .
\end{equation}

{\em iii}$)$  Let
\begin{equation}\label{112808}
  Q^t_{N}F(\bba,\bbb):=\bbE 
 F(\eta^{(N)} (t;\bba,\bbb)),
\end{equation}
it is the transition of probability semigroup for $(\eta^{(N)}_t)$, 
i.e.
\begin{equation}
\label{9022b}
 \bbE_W\big[F\big(\eta^{(N)} (t+h;\bba,\bbb)\big)\big|{\cal F}_t^{(N)} 
\big]=Q^h_{N}
F\big(\eta^{(N)} (t;\bba,\bbb)\big),\end{equation}$ \forall\,t,h\geq0,\, F\in
C_b({\cal E}^{(N)})$, $(\bba,\bbb)\in {\cal E}^{(N)}$.
 Here $\left({\cal
F}_t^{(N)}\right)_{t\geq0}$ is the natural filtrations corresponding to
$\left(\bw_j (\cdot),\bw_j '(\cdot)\right)_{j \in \La_N^+}$.
\end{proposition}
 The proof of the proposition can be obtained via a standard application of It\^o stochastic calculus so we omit it.

\medskip

Recall that ${\cal E}$ is as in Section \ref{RKHS}.
 The definition of the linear operator $J_N$   in \eqref{010812-26}
 can be  easily extended to 
 $J_N:C_b({\cal E} )\rightarrow C_b({\cal E}^{(N)})$.
We show that
$\left(Q^t_N\right)_{t\geq0}$ approximates
$\left(Q^t\right)_{t\geq0}$, as $N\uparrow+\infty$ in the following sense.
\begin{proposition}
  \label{prop2185}
  For any $F\in C_b({\cal E})$, $T>0$ and
  $p\in[1,+\infty)$ we have
  \begin{equation}
    \label{371}
    \lim_{N\to+\infty}
    \sup_{t\in[0,T]}
    \|\Pi_N Q_t^N J_N F-Q_t F\|_{L^p(\pi)}=0.
  \end{equation}
\end{proposition}

\begin{proof}
  Recall that ${\cal V}(t)=V_0(t)+Z(t)$, where
  $V_0(t)$ and $Z(t)$    are
defined by    \eqref{eq:OU-noise-part-a} and
\eqref{eq:OU-noise-part-b}, respectively. Using the common realization
  of the initial configuration and the driving Wiener
  noises, as in the proof of Proposition 5.1, we have
  \[
    \lim_{N\to+\infty}
    \bbE\sup_{t\in[0,T]}
    \|{\cal V}^{(N)}(t)-{\cal V}(t)\|_{\cal E}^2=0.
  \]
  Since ${\cal E}$ is continuously embedded into
  $C^1_{\rm loc}(\bbR^d;\bbR^d)$, by the continuous
  dependence of solutions of ordinary differential
  equations on their coefficients, we conclude that
  \[
    \sup_{t\in[0,T]}
    |x^{(N)}(t)-x(t)|\longrightarrow 0
    \quad\mbox{in probability}.
  \]
  Thanks to the joint continuity of the mapping
  \(
    \bbR^d\times{\cal E}\ni (x,w)
    \longmapsto\tau_x w\in{\cal E},
  \)
  we conclude that
  \begin{equation}
    \label{2310}
    \sup_{t\in[0,T]}
    \|\tau_{x^{(N)}(t)}{\cal V}^{(N)}(t)
    -\tau_{x(t)}{\cal V}(t)\|_{\cal E}
    \longrightarrow 0
    \quad\mbox{in probability}.
  \end{equation}
  Since $F$ is bounded and continuous, and the
  trajectories of the limiting process are continuous,
  it follows from \eqref{2310} that
  \begin{equation}
    \label{eq:conv-observables-lagrangian}
    \lim_{N\to+\infty}
    \bbE\sup_{t\in[0,T]}
    \left|F(\tau_{x^{(N)}(t)}{\cal V}^{(N)}(t))
    -F(\tau_{x(t)}{\cal V}(t))\right|^p=0.
  \end{equation}

  Recall that in the above realization the initial
  configuration $w$ has law $\pi$, and the driving
  Wiener noise is independent of $w$. By the
  definitions of the respective semigroups, we have
  \begin{align*}
    \Pi_N Q_t^N J_N F(w)
    &=\bbE_W\left[
      F(\tau_{x^{(N)}(t;w,\cdot)}
      {\cal V}^{(N)}(t;w,\cdot))\right],\\
    Q_t F(w)
    &=\bbE_W\left[
      F(\tau_{x(t;w,\cdot)}
      {\cal V}(t;w,\cdot))\right]
  \end{align*}
  for $\pi$ a.e. $w\in{\cal E}$.
  Here $\bbE_W$ denotes the expectation with respect
  to the driving Wiener noise. 
  By Jensen's inequality, we obtain
  \begin{align*}
    &\sup_{t\in[0,T]}
    \|\Pi_N Q_t^N J_N F-Q_t F\|_{L^p(\pi)}^p\\
    &\quad\leq
    \bbE\sup_{t\in[0,T]}
    \left|F(\tau_{x^{(N)}(t)}{\cal V}^{(N)}(t))
    -F(\tau_{x(t)}{\cal V}(t))\right|^p.
  \end{align*}
  The conclusion of the proposition follows from
  \eqref{eq:conv-observables-lagrangian}.
\end{proof}

\subsubsection{Remark concerning assumption \eqref{eq:embedding-approx}}
  \label{rem:embedding-approx}
  We explain how to dispense with assumption
  \eqref{eq:embedding-approx}.
  In general, the range of ${\frak j}_N$ need not be contained
  in ${\cal E}$, although it is contained in the
  ambient Hilbert space $H_{-s,m}$.
  Recall that ${\cal E}$ is a closed subspace of
  $H_{-s,m}$. Denote by
  \(
    {\mathfrak P}_{\cal E}:H_{-s,m}\to{\cal E}
  \)
  the orthogonal projection onto ${\cal E}$.
  Given $F\in C_b({\cal E})$, we extend it to
  $H_{-s,m}$ by letting
  \(
    \widetilde F(w):=F({\mathfrak P}_{\cal E}w),\)
    for \( w\in H_{-s,m}.
  \)
  In the definition of  
  $J_N$ we then let
  \(
    J_NF(a,b):=\widetilde F\big({\frak j}_N(a,b)\big),
    \qquad (a,b)\in{\cal E}^{(N)}.
  \)
  All the convergence arguments presented in this
  section can be carried out in the ambient space
  $H_{-s,m}$ instead of ${\cal E}$.
  Since the limiting Eulerian and Lagrangian processes
  take values in ${\cal E}$, and
  $\widetilde F|_{\cal E}=F$, the conclusions
  concerning the convergence of the respective
  transition probability semigroups remain unchanged.
  The finite dimensional dynamics themselves are
  not affected by this modification. In the case of regular polynomials, considered in
Proposition \ref{prop2171}, we use their natural extensions to
$H_{-s,m}$, obtained by extending the corresponding
linear functionals associated with Schwartz class
test functions.

\section{The existence of a quasi-Gaussian invariant measure. Proof of
Theorem \ref{thm022811-26}}

\label{sec6}

\subsection{Existence of a Lyapunov function}

Define ${\frak V}_N:{\cal E}^{(N)}\to[0,+\infty)$ by letting
\begin{equation}
  \label{fVN}
  {\frak V}_N(\bba,\bbb):=\sum_{j\in \La_N^{+}}(|a_j|^2+|b_j|^2),\quad (\bba, \bbb)=\big(a_{j},b_{j}\big)_{j\in \La_N^{+}}.
\end{equation}
Note that, cf \eqref{0311} and \eqref{112701},
 \begin{equation}
  \label{lyap}
  \begin{split}
    &{\frak V}_N\big(\eta^{(N)}(t)\big)=\sum_{j\in \La_N^{+}}(|\tilde
    a_j(t)|^2+|\tilde b_j(t)|^2) \\
    &=\sum_{j\in \La_N^{+}}(| 
    a_j(t)|^2+| b_j(t)|^2)={\frak V}_N\big(\Om^{(N)}(t)\big).
    \end{split}
  \end{equation}
  We have
  \begin{align*}
    \bbE{\frak V}_N\big(\eta^{(N)}(t)\big)=\bbE{\frak
    V}_N\big(\Om^{(N)}(t)\big)=\int_{{\cal E}^{(N)}} {\frak
    V}_N(\bba,\bbb)d\mu^{(N)}.
    \end{align*}
The above implies in particular that the laws of $\eta^{(N)}(t)$,
$t\ge0$ are tight, as $t\to+\infty$. Therefore
the follwoing result holds.
\begin{theorem}
  Suppose that $a>0$ and $N$ is fixed. Then, the dynamics given by \eqref{083103} has a
  unique invariant probability measure. The measure is equivalent with
  $\mu^{(N)}$ and it has a strictly positive density  $\Phi^{(N)}\in L^1(\mu^{(N)})$.
  \end{theorem}
\proof
Let $\big(Q_t^N\big)^\star \nu^{(N)}$ denote the law of
$\eta^{(N)}(t)$, when its initial distribution
is $\nu^{(N)}$. Since the Ornstein--Uhlenbeck
process $\big(\Omega^{(N)}(t)\big)$, see  \eqref{OmN}, is stationary under
$\mu^{(N)}$, identity (11.37) implies that
\[
\int_{{\cal E}^{(N)}} {\frak V}_N(\bba,\bbb)\,
 \big(Q_t^N\big)^\star \mu^{(N)} (d \bba,d\bbb)
=
\int_{{\cal E}^{(N)}} {\frak V}_N(\bba,\bbb)\,\mu^{(N)}(d \bba,d\bbb),
\qquad t\ge 0.
\]
Since ${\frak V}_N$ is coercive on the finite-dimensional
space ${\cal E}^{(N)}$, using the standard  Krylov--Bogoliubov argument involving the ergodic averages 
\begin{equation}
  \label{050712-26}
\nu_T^{(N)}
:=
\frac1T\int_0^T \big(Q_t^N\big)^\star \mu^{(N)} \,dt,\quad
 T>0,
\end{equation}
we conclude that, any weak
limit of $\nu_T^{(N)}$, as $T\to+\infty$,
is an invariant probability measure   for $\big(\eta^{(N)}(t)\big)$.
Finally, by the nondegeneracy of the diffusion
matrix and the smoothness of the coefficients,
the transition probabilities admit strictly
positive densities with respect to $\mu^{(N)}$
  on ${\cal E}^{(N)}$.
Distinct ergodic invariant probability measures
are mutually singular, so the invariant
probability measure $\nu^{(N)}$ is unique.
Hence \begin{equation}
  \label{inv-dens}
\nu^{(N)}(d \bba,d\bbb)
=
\Phi^{(N)}(\bba,\bbb)\,\mu^{(N)}(d \bba,d\bbb),
\qquad
\Phi^{(N)}>0
\quad \mu^{(N)}\text{-a.e.},
\end{equation}
where
\[
\Phi^{(N)}\in L^1(\mu^{(N)}),
\qquad
\int_{{\cal E}^{(N)}}\Phi^{(N)}\,d\mu^{(N)}=1.
\]
This completes the proof.\qed

  \subsection{Evolution of the relative entropy}
Suppose that
$d\nu^{(N)}=gd \mu^{(N)}$ is a probability measure and  $g: {\cal E}^N\to(0,+\infty)$ is a
$C^2$-smooth density w.r.t. $\mu^{(N)}$. Denote  $\nu^{(N)}(t):=\big(Q_t^N\big)^\star \nu^{(N)}$,
$t\ge0$. Since  $\nu^{(N)}(t)$ is the law of of a non-degenerate
diffusion defined in \eqref{083103} there exists a strictly positive
density $g_N (t):= \frac{d\nu^{(N)}(t)}{d \mu^{(N)}}$. 
It satisfies
the Fokker--Planck equation
\begin{equation}
  \label{FPE}
  \partial_t g_N(t)
=
\mathcal L_N^\ast g_N(t),\quad\mbox{with}\quad 
g_N(0)=g,
\end{equation}
where the adjoint to $\mathcal L_N$, see \eqref{112807}, is taken in
$L^2(\mu^{(N)})$.

Let   
  $$
H_N(t)=H\big(\nu^{(N)}(t)\big|\mu^{(N)}\big):=\int_{{\cal E}^{(N)}}g_N(t)\log g_N (t) d \mu^{(N)}
$$
be the relative entropy of $\nu^{(N)}(t)$ w.r.t. $\mu^{(N)}$. Thanks
to Jensens inequality $H_N(t)\ge0$.
Since
\(
\int_{{\cal E}^{(N)}}g_N(t)\,d\mu^{(N)}=1,
\)
we obtain
\begin{align}
\frac{d}{dt}H_N(t)
&=
\int_{{\cal E}^{(N)}}
\log g_N(t)\,
\mathcal L_N^\ast g_N(t)\,d\mu^{(N)}
\nonumber\\
&=
\int_{{\cal E}^{(N)}}
g_N(t)\,
\mathcal L_N\log g_N(t)\,d\mu^{(N)}.
\end{align}

Let ${\mathbf D}_N$  be the
covariance matrix of the diffusion \eqref{083103} .
The chain rule gives
\begin{equation}
  \label{010712-26}
\mathcal L_N\log g
=
\frac{\mathcal L_Ng}{g}
-
\frac{1}{2g^2}
\langle {\mathbf D}_N\nabla g,\nabla g\rangle.
\end{equation}
Consequently,
\begin{align}
\frac{d}{dt}H_N(t)
={}&
\int_{{\cal E}^{(N)}}
(\mathcal L_N^\ast1)\,
g_N(t)\,d\mu^{(N)}
\nonumber\\
&-
\frac12
\int_{{\cal E}^{(N)}}
\frac{
\langle {\mathbf D}_N\nabla g_N(t),
\nabla g_N(t)\rangle
}{g_N(t)}\,d\mu^{(N)}.
\label{entropy-evolution-general}
\end{align}
Recall that, see \eqref{112807},
\[
\mathcal L_N=\mathcal M_N+B_N,
\qquad\mbox{with}\quad 
B_NF
=
2\sum_{i=1}^d
\left(\sum_{j\in\Lambda_N^+}a_{j,i}\right)
D_{i,N}F.
\]
We have ${\cal M}_N^\ast1=0$, as $\mu^{(N)}$ is invariant under
Ornstein-Uhlenbeck dynamics.  The operators
$D_{i,N}$ are skew-adjoint in
$L^2(\mu^{(N)})$, as the generators of unitary groups $\big(U^
x_N\big)$, see Section \ref{sec5.1.1}. Therefore,
\begin{align}
\mathcal L_N^\ast1
=B_N^\ast1
=
-2\sum_{i=1}^d
D_{i,N}\left(
\sum_{j\in\Lambda_N^+}a_{j,i}
\right)
=
F_N(\bba,\bbb).
\end{align}
where  
\begin{equation}
  \label{FNa}
F_N(\bba,\bbb):=-2\sum_{j\in\Lambda_N^+}k_j\cdot b_j.
\end{equation}

Substituting into
\eqref{entropy-evolution-general}, we obtain
\begin{equation}
\label{entropy-evolution-compact}
\frac{d}{dt}H_N(t)
=
-I_N(t)
+
\int_{{\cal E}^{(N)}}F_Ng_N(t)\,d\mu^{(N)},
\end{equation}
where $F_N$ is given by \eqref{FNa} and
\begin{align}
I_N(t)
:={}&
\frac12\sum_{j\in\Lambda_N^+}\alpha(k_j)
\int_{{\cal E}^{(N)}}
\frac{
\langle S_j^{(N)}\nabla_{a_j}g_N(t),
\nabla_{a_j}g_N(t)\rangle
}{g_N(t)}\,d\mu^{(N)}
\nonumber\\
&+
\frac12\sum_{j\in\Lambda_N^+}\alpha(k_j)
\int_{{\cal E}^{(N)}}
\frac{
\langle S_j^{(N)}\nabla_{b_j}g_N(t),
\nabla_{b_j}g_N(t)\rangle
}{g_N(t)}\,d\mu^{(N)}.
\end{align}
The    term  $I_N(t)$ on the right hand side of 
\eqref{entropy-evolution-compact} represents the
entropy dissipation associated with the
Ornstein--Uhlenbeck dynamics and therefore they are non-positive. The second term
is the contribution of the compressible
Lagrangian drift and has no definite sign.

\subsection{Uniform bound on the relative entropy.}

We show the following.
\begin{proposition}
  \label{prop010712-26}
  Suppose that there exists $H_0<+\infty$ such that
  $$
  \sup_{N\ge1}H\big(\nu^{(N)}(0)\big|\mu^{(N)}\big)\le
  H_0.
  $$
  Then, there exists a constant $H_*<+\infty$ such that
  \begin{equation}
    \label{030712-26}
 \sup_{t\ge0} \sup_{N\ge1}H\big(\nu^{(N)}(t)\big|\mu^{(N)}\big)\le
  H_*<+\infty.
  \end{equation}
\end{proposition}
\proof
Since $\mu^{(N)}$ is Gaussian, the random
variable $F_N$ is centered Gaussian, with
variance
\begin{align*}
\sigma_N^2
:=\int_{{\cal E}^{(N)}}F_N^2\,d\mu^{(N)}
=2\sum_{j\in\Lambda_N^+}
k_j\cdot S_j^{(N)}k_j
=\sum_{j\in\Lambda_N}
\int_{\Delta_j^{(N)}}
k_j\cdot\hat\Gamma(k)k_j\,dk.
\end{align*}
In particular, by the assumption V2) on the
covariance of the velocity field, there exists $C_*>0$ such that
\begin{equation}
\label{variance-uniform}
\sup_N\sigma_N^2\le C_*<+\infty.
\end{equation}

For every $\lambda>0$, the entropy
inequality, see e.g. \cite[Appendix 1, Section 1.8,   pp. 338–339]{KipnisLandim}, gives
\begin{align}
\int_{{\cal E}^{(N)}}F_Ng_N(t)\,d\mu^{(N)}
&\le
\frac{1}{\lambda}H_N(t)
+
\frac{1}{\lambda}
\log\int_{{\cal E}^{(N)}}
e^{\lambda F_N}\,d\mu^{(N)}
\nonumber\\
&=
\frac{1}{\lambda}H_N(t)
+
\frac{\lambda\sigma_N^2}{2}.
\label{entropy-inequality-F}
\end{align}

On the other hand, the Gaussian logarithmic
Sobolev inequality, see e.g. \cite[Section 5.5.1]{BakryGentilLedoux}, implies
\[
H_N(t)
\le
 \sum_{j\in\Lambda_N^+}
\int_{{\cal E}^{(N)}}\big[
\langle S_j^{(N)}\nabla_{a_j}g_N^{1/2}(t),
\nabla_{a_j}g_N^{1/2}(t)\rangle
+
\langle S_j^{(N)}\nabla_{b_j}g_N^{1/2}(t),
\nabla_{b_j}g_N^{1/2}(t)\rangle\big]
 \,d\mu^{(N)}.
\]
Using $\alpha(k)\ge a>0$, we obtain
\begin{equation}
\label{entropy-dissipation-bound}
I_N(t)\ge 2aH_N(t).
\end{equation}

Combining
\eqref{entropy-evolution-compact},
\eqref{entropy-inequality-F}, and
\eqref{entropy-dissipation-bound}, we conclude
that
\[
\frac{d}{dt}H_N(t)
\le
-\left(2a-\frac1\lambda\right)H_N(t)
+\frac{\lambda\sigma_N^2}{2}.
\]
Choosing $\lambda=a^{-1}$ and using
\eqref{variance-uniform}, we get
\begin{equation}
\label{entropy-differential-inequality}
\frac{d}{dt}H_N(t)
\le
-aH_N(t)+\frac{C_*}{2a}.
\end{equation}
Gronwall's inequality therefore yields
\begin{equation}
\label{entropy-uniform-bound}
H_N(t)
\le
e^{-at}H_N(0)
+
\frac{C_*}{2a^2}(1-e^{-at}),
\qquad t\ge0.
\end{equation}
\qed

\medskip

\begin{corollary}
  \label{cor010712-26}
Let $\nu_*^{(N)}$ be an invariant probability
measure obtained as a weak limit of the
Krylov--Bogoliubov averages  $\nu_T^{(N)}$, $T>0$ (see \eqref{050712-26}) and \(
d\nu_*^{(N)}
=
\Phi^{(N)}d\mu^{(N)}
\), see \eqref{inv-dens}.
Then,
\begin{equation}
\label{invariant-entropy-bound}
\sup_{N\ge1}
\int_{{\cal E}^{(N)}}
\Phi^{(N)}\log\Phi^{(N)}
\,d\mu^{(N)}
\le
\frac{1}{2a^2}\sup_N\sigma_N^2=:C_a.
\end{equation}
\end{corollary}
\proof
If
$\nu^{(N)}(0)=\mu^{(N)}$, then
$H_N(0)=0$, and from \eqref{entropy-uniform-bound} we get
\begin{equation}
\label{entropy-uniform-bound-zero}
\sup_{N\ge1}\sup_{t\ge0}
H_N(t)
\le
\frac{C_*}{2a^2}.
\end{equation}
By convexity of the relative entropy, we get 
\[
H\bigl( \nu_T^{(N)}\mid\mu^{(N)}\bigr)
\le
\frac1T\int_0^T H_N(t)\,dt
\le
\frac{C_*}{2a^2}.
\]
Lower semicontinuity of relative entropy
under weak convergence implies further that
\begin{equation}
  \label{invariant-entropy-bound1}
\sup_{N\ge1}
H\bigl(\nu_*^{(N)}\mid\mu^{(N)}\bigr)
\le
\frac{C_*}{2a^2}=:C_a.
\end{equation}
and \eqref{invariant-entropy-bound} follows.\qed



\subsection{Construction of an invariant density
for the limiting Lagrangian process}

We show  how the uniform entropy estimate
obtained in Corollary \ref{cor010712-26} can be used to construct an
invariant probability measure for the
Lagrangian process that is absolutely
continuous with respect to the Gaussian
measure $\pi$.

Let $\nu_*^{(N)}$ be an invariant probability
measure for the finite-dimensional Lagrangian
process. We have
\(
d\nu_*^{(N)}
=
\Phi^{(N)}d\mu^{(N)},
\) where the densities \(\Phi^{(N)}\) satisfy estimate \eqref{invariant-entropy-bound}.
where $C_a$ depends on the spectral gap
parameter $a>0$, but is independent of $N$.
Recall that ${\frak j}_N:{\cal E}^{(N)}\to{\cal E}$ is
the embedding introduced in \eqref{jN},
and define 
\(
\bar\nu_*^{(N)}
:= \nu_*^{(N)}{\frak j}_N^{-1}\) - the Borel probability measure on
${\cal E}$. Let  also
\(
\pi^{(N)}
=\mu^{(N)}{\frak j}_N^{-1}\) (see \eqref{2315}).
Recall that, see \eqref{040511-26},
\begin{equation}
\label{gaussian-approximation-weak}
\pi^{(N)}\Longrightarrow\pi,
\qquad\text{as }N\to+\infty.
\end{equation}



We first show that the family
$(\bar\nu_*^{(N)})_{N\ge1}$ is tight
on ${\cal E}$.
Since $\pi^{(N)}\Longrightarrow\pi$,
the family $(\pi^{(N)})$ is tight.
Consequently, for every $\delta>0$
there exists a compact set
$K_\delta\subset{\cal E}$ such that
\(
\sup_N\pi^{(N)}(K_\delta^c)
\le\delta.
\)
Applying the entropy inequality,  see e.g. \cite[Proposition 8.2,
Appendix 1]{KipnisLandim}, the contraction principle for relative
entropy, see \cite[Lemma A.1]{Fischer}
  and  using \eqref{invariant-entropy-bound1}
we obtain
\[
\sup_N\bar\nu_*^{(N)}(K_\delta^c)\le 
\frac{
H(\bar\nu_*^{(N)}\mid \pi^{(N)})+\log 2
}{
\log\big(1/\pi^{(N)}(K_\delta^c)\big)}
\le
\frac{C_a+\log 2}{\log(1/\delta)}.
\]
Letting $\delta\downarrow0$, we conclude
that $(\bar\nu_*^{(N)})$ is tight.

By Prokhorov's theorem, there exist
a subsequence $(N_k)$ and a probability
measure $\nu_*$ on ${\cal E}$ such that
\begin{equation}
\label{invariant-measure-subsequence}
\bar\nu_*^{(N_k)}
\Longrightarrow\nu_*,\quad \mbox{as }\quad k\to+\infty.
\end{equation}



Since the relative entropy is jointly
lower semicontinuous with respect to weak
convergence of probability measures, from
\eqref{invariant-entropy-bound},
\eqref{gaussian-approximation-weak}
and \eqref{invariant-measure-subsequence},
we obtain
\begin{align}
H(\nu_*\mid\pi)
&\le
\liminf_{k\to+\infty}
H\bigl(\bar\nu_*^{(N_k)}
\mid\pi^{(N_k)}\bigr)
 \le C_a<+\infty.
\label{limiting-entropy-bound}
\end{align}
In particular,
\(
\nu_*\ll\pi.
\)
Thus there exists a density
$\Phi_*\in L^1(\pi)$ such that
\(
\nu_*(dw)=\Phi_*(w)\pi(dw).
\)
Moreover, $\Phi_*$ is a weak limit in $L^1(\pi)$ of  a subsequence
$\big(\widetilde\Phi^{(N_k)}\big)$ of \(
\widetilde\Phi^{(N)}
:=
\Pi_N\Phi^{(N)}.
\) It satisfies
\begin{equation}
\label{limiting-density-entropy}
\int_{\cal E}\Phi_*\log\Phi_*\,d\pi
\le C_a.
\end{equation}

We show that $\Phi_*$ is invariant under the semigroup
$(Q_t^\star)_{t\ge 0}$, see \eqref{030812-26}. Fix an arbitrary $F\in C_b({\cal E})$
and $t\ge 0$. Let
\[
h_N:=\Pi_N Q_t^{(N)}J_NF,\qquad
f_N:=\Pi_N J_NF.
\]
By virtue of Proposition \ref{prop2185}, applied at times $t$ and
$0$, respectively, we have
\begin{equation}
\label{convergence-hN-fN}
\lim_{N\to+\infty}\|h_N-Q_tF\|_{L^1(\pi)}
=
\lim_{N\to+\infty}\|f_N-F\|_{L^1(\pi)}
=0.
\end{equation}
In addition, thanks to the definitions of $\Pi_N $ and $J_N$, see \eqref{010812-26},
\[
\max\left\{
\|h_N\|_{L^\infty(\pi)},
\|f_N\|_{L^\infty(\pi)}
\right\}\le\|F\|_\infty.
\]
This allows us to conclude that
\begin{equation}
\label{weighted-convergence}
\begin{split}
&\lim_{N\to+\infty}
\int_{\cal E}|h_N-Q_tF|
\widetilde\Phi^{(N)}\,d\pi=0,\\
&\lim_{N\to+\infty}
\int_{\cal E}|f_N-F|
\widetilde\Phi^{(N)}\,d\pi=0.
\end{split}
\end{equation}
Indeed, for any $M>0$ we have
\begin{align*}
&\int_{\cal E}|h_N-Q_tF|
\widetilde\Phi^{(N)}\,d\pi\\
&\quad\le
M\|h_N-Q_tF\|_{L^1(\pi)}
+2\|F\|_\infty
\int_{[\widetilde\Phi^{(N)}>M]}
\widetilde\Phi^{(N)}\,d\pi.
\end{align*}
Letting first $N\to+\infty$ and then $M\to+\infty$,
we conclude the first equality in
\eqref{weighted-convergence}, thanks to
\eqref{convergence-hN-fN} and the uniform integrability
of $(\widetilde\Phi^{(N)})$. The proof of the second
equality is analogous.

By virtue of the invariance of $\nu_*^{(N)}$ under
the semigroup $(Q_t^{(N)})_{t\ge 0}$, we have
\[
\int_{{\cal E}^{(N)}}Q_t^{(N)}J_NF\,
\Phi^{(N)}\,d\mu^{(N)}
=
\int_{{\cal E}^{(N)}}J_NF\,
\Phi^{(N)}\,d\mu^{(N)}.
\]
Hence,
\begin{equation}
\label{lifted-invariance}
\int_{\cal E}h_N\widetilde\Phi^{(N)}\,d\pi
=
\int_{\cal E}f_N\widetilde\Phi^{(N)}\,d\pi,\quad N=1,2,\ldots.
\end{equation}
Using \eqref{weighted-convergence} and
the weak convergence of $\big(\widetilde\Phi^{(N_k)}\big)$, we conclude that
\begin{align*}
&\lim_{k\to+\infty}
\int_{\cal E}h_{N_k}\widetilde\Phi^{(N_k)}\,d\pi=
\lim_{k\to+\infty}
\int_{\cal E}Q_tF\widetilde\Phi^{(N_k)}\,d\pi
=\int_{\cal E}Q_tF\Phi_*\,d\pi.
\end{align*}
Likewise,
\begin{align*}
&\lim_{k\to+\infty}
\int_{\cal E}f_{N_k}\widetilde\Phi^{(N_k)}\,d\pi =
\lim_{k\to+\infty}
\int_{\cal E}F\widetilde\Phi^{(N_k)}\,d\pi
=\int_{\cal E}F\Phi_*\,d\pi.
\end{align*}
Passing to the limit in \eqref{lifted-invariance}
along the subsequence $(N_k)$, we conclude that
\begin{equation}
\label{invariance-limit}
\int_{\cal E}Q_tF\,d\nu_*
=
\int_{\cal E}F\,d\nu_*,
\qquad F\in C_b({\cal E}),\quad t\ge 0.
\end{equation}
This implies the invariance of $\Phi_*$
under $(Q_t^\star)_{t\ge 0}$.


\medskip

\subsection{Argument for positivity of $\Phi_*$. The end of the proof
  of Theorem \ref{thm010812-26}}

\label{sec6.5}

We prove that $\Phi_*>0$, $\pi$-a.s. Indeed, let
\(
A_*:=\{w\in\mathcal E:\Phi_*(w)>0\}.
\) We have $\pi(A_*)>0$ and
$\int_{\cal E}Q^t1_{A_*^c}\Phi_*d\pi=0$ for all $t\geq0$.   In
consequence,
\[
\bbE\Big[\int\limits_{\R^d}1_{A^c_*}(\tau_y(v_1))p_{v_0,v_1}(t,y)1_{A_*}(v_0)\,d
y\Big| V(0)=v_0,\, V(t)=v_1\Big]=0
\]
which in turn, thanks to Proposition  \ref{thm011009-26}, implies
\begin{equation}\label{112402}
 \bbE\Big[ 1_{A^c_*}(\tau_y(V(t)) 1_{A_*}(V(0)) \Big]=0 
\end{equation}
for a.e. $y\in\R^d$ w.r.t. the Lebesgue measure.   $C_0$-continuity of
the group of translation in space
  implies  that (\ref{112402}) holds for all $y\in\R^d$
and in particular also for $y=0$. Therefore,
$P^t1_{A^c_*}\leq1_{A^c_*}$, where $P^t$ is the transition semigroup
for the O-U process $({\cal V}_t)$. Self-adjointness of $P^t$
implies that also $P^t1_{A_*}\leq 1_{A_*}$. Thus,
$1_{A_*}$ is invariant under $P^t$, and thanks to ergodicity of
that semigroup $A_*$ must be of full $\pi$ measure.

Summarizing, we have shown the following.
\begin{theorem}
  \label{thm010812-26} There exists a unique density $\Phi_*$, w.r.t. the
  measure $\pi$,  that is invariant under the semigroup
  $\big(Q_t^\star\Big)_{t\ge0}$ defined in Section
  \ref{sec4.2}. Moreover,  $\Phi_*>0$, $\pi$-a.e., thus the
  corresponding invariant measure is ergodic.   
  \end{theorem}

\subsection{The law of large numbers. The proof of Theorem \ref{thm022811-26}}

\label{sec6.6}
Let ${\cal V}=({\cal V}_1,\ldots, {\cal V}_d):{\cal E}\to\bbR^d$ be defined as
  ${\cal V}(w)=w(0)$, $w\in{\cal E}$. We have ${\cal V}_\ell\in L^1(\nu_*)$.
Indeed, since ${\cal V}_\ell$ is Gaussian under $\pi$, by the entropy  inequality and
\eqref{limiting-density-entropy} we have
\begin{align*}
 &\int_{\cal E} |{\cal V}_\ell|d\nu_*=\int_{\cal E} |{\cal V}_\ell|\Phi_*d\pi\le
   \int_{\cal E} \Phi_*\log\Phi_*d\pi+\log\Big(\int_{\cal
   E}e^{|w_\ell(0)|}\pi(dw)\Big)  <+\infty.
\end{align*}
From \eqref{aaab1}, with $y=0$,
  we get
  \(
    x(t)=\int_0^t {\cal V}(\eta_s)ds.
  \)
  The individual ergodic theorem implies that
  \begin{equation}
    \label{071911-26a}
    \lim_{t\to+\infty}\frac{x(t)}{t}=v_*,\quad\bbP\,\mbox{a.s.}
  \end{equation}
  for some constant vector $v_*\in\bbR^d$. Hence, $y(t)=-x(t)$ satisfies
  \begin{equation}
    \label{071911-26b}
    \lim_{t\to+\infty}\frac{y(t)}{t}=-v_*,\quad\bbP\,\mbox{a.s.}
  \end{equation}
  We also have
  \begin{equation}
\label{aaab2}\left\{
\begin{array}{l}
  \dfrac{d y(t)}{dt}=-V\big(t,-y(t)\big),\,\quad t\geq0,\\
  \\
  y(0)=0.
\end{array}\right.  \end{equation}
  Since the law of the field
  $\big(-V(t,-x)\big)_{(t,x)\in\bbR^{1+d}}$ is the same as that of
  $\big(V(t,x)\big)_{(t,x)\in\bbR^{1+d}}$
  we also have
  \begin{equation}
    \label{071911-26b}
    \lim_{t\to+\infty}\frac{y(t)}{t}=v_*,\quad\bbP\,\mbox{a.s.},
  \end{equation}
  which proves that $v_*=0$.
  \qed

\appendix

\section{Proofs of the results from Section \ref{sec3}}

\subsection{Proof of Proposition \ref{condition}}
\label{AppB.1}

We calculate the covariance
of the field \eqref{VW0W1}.
Let
\begin{align*}
      & U_1(t,x;T):=(2\pi)^{-d/2}\int_{\bbR^d}e^{ik\cdot x}e^{-\al(k)t}\hat\Gamma^{1/2}(k)\hat
  W_0(dk),\\
  &
  U_2(t,x;T):=
 (2\pi)^{-d/2} \int_{\bbR^d}e^{ik\cdot x} \frac{\sinh(\al(k)t)}
         {\sinh(\al(k)T)}\big[\big(1-e^{-2\al(k)T}\big) \hat
    \Gamma(k)\big]^{1/2} \hat W_1(dk).
\end{align*}
   We have $U(t,x;T):= U_1(t,x;T)+U_2(t,x;T)$.
   Let
   \begin{equation}
\begin{split}
 &R_1(t,x;r,y)=\bbE\left[
 U_1(t,x;T)\otimes U_1(r,y;T)
 \right]
 =
 \int_{\bbR^d}
 e^{ik\cdot(x-y)}
 e^{-\al(k)(t+r)}
 \hat\Gamma(k)\,dk.
\end{split}
\label{eq:cov-U1m}
\end{equation}
 and 
\begin{equation}
 R_2(t,x;r,y)
  =
 \int_{\bbR^d}
 e^{ik\cdot(x-y)}
 \frac{
 2e^{-\al(k)T}
 \sinh(\al(k)t)\sinh(\al(k)r)
 }{
 \sinh(\al(k)T)
 }
 \hat\Gamma(k)\,dk.
\label{eq:cov-U2m}
\end{equation}

For the centered bridge term, see \eqref{eq:centered-bridge}, we obtain
\begin{equation}
\begin{split}
 &R_3(t,x;r,y)
  =\bbE\left[
 \widehat Z(t,x)\otimes\widehat Z(r,y)
 \right]
 \\
 &\qquad =
 \int_{\bbR^d}
 e^{ik\cdot(x-y)}
 2\al(k)\hat\Gamma(k)
 \left\{
 \int_0^T
 {\cal K}(t,s,T,k)
 {\cal K}(r,s,T,k)\,ds
 \right\}\,dk.
\end{split}
\label{eq:cov-Z-1a}
\end{equation}
To calculate \eqref{eq:cov-Z-1a} we need the following.
\begin{lemma}
  \label{lm010112-26} For the Ornstein--Uhlenbeck bridge kernel,
\begin{equation}
  2\al(k)\int_0^T
  {\cal K}(t,s,T,k)
  {\cal K}(r,s,T,k)\,ds
  =
  \frac{
  2\sinh(\al(k)(t\wedge r))
  \sinh(\al(k) (T-t\vee r))
  }{
  \sinh(\al(k) T)
  } .
\label{eq:bridge-covariance-1}
\end{equation}
\end{lemma}
\proof
With the notation $a=\alpha(k)$ and $0\leq r\leq t<T$, we can  write
the left hand side of \eqref{eq:bridge-covariance-1} as being equal to
\begin{align*}
 & 
 2a\sinh(a(T-t))\sinh(a(T-r))
 \int_0^r\frac{ds}{\sinh^2(a(T-s))}\\
 &\quad =
 2\sinh(a(T-t))\sinh(a(T-r))
 \big[\coth(a(T-r))-\coth(aT)\big]\\
 &\quad =
 \frac{2\sinh(ar)\sinh(a(T-t))}{\sinh(aT)}
\end{align*}
and formula \eqref{eq:bridge-covariance-1} follows.
\qed

\medskip
From Lemma \ref{lm010112-26}  we get
\begin{equation}
\begin{split}
 &R_3(t,x;r,y)=\bbE\left[
 \widehat Z(t,x)\otimes\widehat Z(r,y)
 \right]
 \\
 &\quad =
 \int_{\bbR^d}
 e^{ik\cdot(x-y)}
 \frac{
 2\sinh(\al(k)(t\wedge r))
 \sinh(\al(k)(T-t\vee r))
 }{
 \sinh(\al(k)T)
 }
 \hat\Gamma(k)\,dk.
\end{split}
\label{eq:cov-Z-1}
\end{equation}

With $a=\al(k)$, the scalar factor in the last formula can also be written as
\begin{equation}
\begin{split}
 &\frac{
 2\sinh(a(t\wedge r))
 \sinh(a(T-t\vee r))
 }{
 \sinh(aT)
 }
 \\
 &\qquad =
 e^{-a|t-r|}
 -
 e^{-a(t+r)}
 -
 \frac{
 2e^{-aT}\sinh(at)\sinh(ar)
 }{
 \sinh(aT)
 }.
\end{split}
\label{eq:bridge-identity-1}
\end{equation}
It follows from \eqref{eq:cov-U2m} and \eqref{eq:bridge-identity-1}
that
\begin{equation}
\begin{split}
 &\bbE\left[
 U_2(t,x;T)\otimes U_2(r,y;T)
 \right]
 +
 \bbE\left[
 \widehat Z(t,x)\otimes\widehat Z(r,y)
 \right]
 \\
 &\qquad =
 \int_{\bbR^d}
 e^{ik\cdot(x-y)}
 \left\{
 e^{-\al(k)|t-r|}
 -
 e^{-\al(k)(t+r)}
 \right\}
 \hat\Gamma(k)\,dk.
\end{split}
\label{eq:cov-U2-Z}
\end{equation}
Combining this with \eqref{eq:cov-U1m}, we conclude that
\begin{equation}
\begin{split}
 &\bbE\left[
 V_{\hat W_0,\hat W_1}(t,x)\otimes V_{\hat W_0,\hat W_1}(r,y)
 \right]
  =
 \int_{\bbR^d}
 e^{ik\cdot(x-y)}
 e^{-\al(k)|t-r|}
 \hat\Gamma(k)\,dk.
\end{split}
\label{eq:cov-U}
\end{equation}
This ends the proof of the proposition.
 
\qed

\subsection{Continuous dependence on the driving Wiener path}

 \label{secB2}

From \eqref{VW0W1}, performing integration by parts in the stochastic
convolution and   using the fact that $W(0)=0$, we obtain
\begin{equation}
\label{eq:convolution-IBP}
 V(t;W)=U(t)+{\cal B}_0 W(t)
 -\int_0^t\partial_s{\cal B}(t,s)W(s)\,ds,
\end{equation}
where  
\begin{align*}
 &({\cal B}(t,s)v)(x)
:=(2\pi)^{-d/2}\int_{\bbR^d}
 e^{ik\cdot x} {\cal K}(t,s,T,k)
 [2\alpha(k)
                \hat\Gamma(k)]^{1/2} \hat v(k)\,dk,\quad 0\le s\le t<T
  ,\\
  &
  {\cal B}_0:=  {\cal B}(t,t)
 \end{align*}
and $ {\cal K}(t,s,T,k)$ is given by \eqref{tKst-a} and $v\in L^2(\bbR^d;\bbR^d)$.

Equality \eqref{eq:convolution-IBP} can be rewritten as
\begin{equation}
\label{eq:convolution-pathwise}
\begin{split}
 & V(t;W)=U(t)+{\cal B}_0W(t)
 -\int_0^t\frac{T-t}{(T-s)^2}
 {\cal R}(T-t,T-s)W(s)\,ds,\quad\mbox{where}\\
 &
 ({\cal R}(r,u)v)(x)
  =(2\pi)^{-d/2}\int_{\bbR^d}
 e^{ik\cdot x}   q(r,u,\alpha(k))
 [2\alpha(k)\hat\Gamma(k)]^{1/2}\hat v(k)\,dk.
\end{split}
\end{equation}
Here also 
\[
 q(r,u,b):=
 \frac{\sinh(br)}{br}
 \left(\frac{bu}{\sinh(bu)}\right)^2
 \cosh(bu),
\]
for $0\le r,u\le T$ and $b\in[a,a^{-1}]$. The quotients appearing above are extended
continuously to $r=0$ and $u=0$.

Given $R>0$ and an integer $m\ge 0$, introduce
the seminorm for $w\in C([0,T];L^2( \bbR^d;\bbR^d))$ given as follows:
\begin{align*}
 \|w\|_{R,m,T}
  :=
 \sup_{t\in[0,T]}
 \|{\cal B} _0w(t)\|_{C^m(\bar B_R)} +
 \sup_{r,u,t\in[0,T]}
 \|{\cal R}(r,u)w(t)\|_{C^m(\bar B_R)}.
\end{align*}

Thanks to assumption V 2), the Gaussian fields
\[
 (t,x)\mapsto ({\cal B}_0W(t))(x)
\quad\mbox{and}\quad 
 (r,u,t,x)\mapsto ({\cal R}(r,u)W(t))(x)
\]
possess modifications that are jointly continuous
in their arguments and arbitrarily many times
continuously differentiable in the spatial variable.

For $h\in\bbH$ let
\[
 I(h)(t):=\int_0^t h(s)\,ds,\qquad t\in[0,T].
\]
The Cameron--Martin formula and the Gaussian
small ball property imply that
\begin{equation}
\label{eq:positive-neighborhood}
 \bbP\big[ {\cal A}(\kappa)\big]>0,
 \qquad\mbox{for any } \kappa>0,
\end{equation}
where  ${\cal A}(\kappa):=\big[\big\|W-I(h)\big\|_{R,m,T}<\kappa\big]$.
Using \eqref{eq:convolution-pathwise} and the fact that
$\int_0^t\frac{T-t}{(T-s)^2}\,ds\le 1$ for all $t\in[0,T]$, we conclude
that 
\begin{equation}
\label{eq:velocity-continuity}
 \sup_{t\in[0,T]}
 \|V(t;W)-V_h(t)\|_{C^m(\bar B_R)}
 \le \|W-I(h)\|_{R,m,T}.
\end{equation}
Using \eqref{eq:velocity-continuity} and the
Gronwall inequality, we conclude that
\begin{equation}
\label{eq:tracer-continuity}
 \sup_{t\in[0,T]}|X(t;W)-x(t;h)|
 \longrightarrow 0,\quad\mbox{ as }\|W-I(h)\|_{R,1,T}\to 0.
\end{equation}
Using the representations of the Malliavin
derivative of $X(T;W)$ and the Frechet derivative
of $\Phi(h)$, together with the dominated
convergence theorem, we obtain that then also
\begin{equation}
\label{eq:DX-continuity}
 \|DX(T;W)-D\Phi(h)\|_{\bbH}
 \longrightarrow 0.
\end{equation}
Let $h_z:=h+\sum_{j=1}^d z_jD\Phi_j(h)$, $|z|\le 1$.
Choose $R>0$ sufficiently large so that all the
corresponding skeleton trajectories are contained in
$B_{R-1}$. Since $W_z-I(h_z)=W-I(h)$, it follows
from \eqref{eq:velocity-continuity} and the Gronwall
inequality that, for sufficiently small $\kappa>0$,
the trajectories $X(\cdot;W_z)$, $|z|\le 1$, remain
in $B_R$ on the event
\(
{\cal U}(\kappa):=
[\|W-I(h)\|_{R,3,T}<\kappa].
\)
Differentiating the tracer equation successively up
to the third order in the Malliavin sense and using
\eqref{eq:velocity-continuity} with $m=3$, together
with the Gronwall inequality, we conclude that
\[
\sup_{W\in{\cal U}(\kappa)}
\sup_{|z|\le 1}\sup_{t\in[0,T]}
\|D^\ell X(t;W_z)\|_{\bbH^{\otimes\ell}}
<+\infty,\qquad \ell=1,2,3.
\]
Here the norms are understood componentwise.
In particular, $G(W)$, defined in \eqref{GW},
is uniformly bounded for all $W\in {\cal U}(\kappa)$.

\section{Proofs of results from Section \ref{sec10.1}}

\subsection{Proof of Proposition \ref{prop030412-26}}
\label{secC1}

  We present the argument for the second convergence in
  \eqref{eq:strong-convergence-eulerian}. The proof of
  the first one is analogous and somewhat simpler.

  Let
  \(
    D_N:=\bigcup_{j\in\Lambda_N}\Delta_j^{(N)}
  \)
  and define
  \[
  k_N(k):=
  \begin{cases}
    k_j, & \text{if } k\in\Delta_j^{(N)},\
    j\in\Lambda_N,\\
    & \\
    k,   & \text{if } k\notin D_N.
  \end{cases}
\]
  Note that
  \(
    1_{D_N}(k)\longrightarrow 1\)  and 
    \(k_N(k)\longrightarrow k
  \)
  for Lebesgue a.e. $k\in\bbR^d$.

  Using the same spectral Wiener noise as in (\ref{eq:OU-noise-part-b}),
  we can realize $S^{(N)}$ in the form
  \begin{equation}
    \label{eq:spectral-convolution-approx}
    \begin{split}
      S^{(N)}(t,x)
      &=(2\pi)^{-d/2}
      \int_0^t\int_{D_N}
      e^{ik_N(k)\cdot x}
      e^{-\alpha(k_N(k))(t-r)} 
      \sqrt{2\alpha(k_N(k))}
      \hat\Gamma^{1/2}(k)\hat W(dr,dk).
    \end{split}
  \end{equation}
  For brevity, denote (cf \eqref{ts})
  \begin{align*}
    G_N(u,k,x)
    &:=1_{D_N}(k)\theta_m(k_N(k))
    e^{ik_N(k)\cdot x}
    e^{-\alpha(k_N(k))u}
    \sqrt{2\alpha(k_N(k))},\\
    G(u,k,x)
    &:=\theta_m(k)e^{ik\cdot x}
    e^{-\alpha(k)u}\sqrt{2\alpha(k)}.
  \end{align*}
  By the Gaussian isometry, we have
  \begin{equation}
    \label{eq:fixed-time-convergence-approx}
    \begin{split}
      &\bbE\|S^{(N)}(t)-Z(t)\|_{H_{-s,m}}^2\\
      &\quad=\int_{\bbR^d}\theta_{-s}^2(x)dx
      \int_0^t dr\int_{\bbR^d}
      {\rm tr}\,\hat\Gamma(k)
      |G_N(t-r,k,x)-G(t-r,k,x)|^2dk.
    \end{split}
  \end{equation}
  Note that there exists a constant $C>0$,
  independent of $N$, such that
  \[
    |G_N(u,k,x)|^2+|G(u,k,x)|^2
    \leq C(1+|k|^2)^{\max\{m,0\}}.
  \]
  Since $s>d$, by virtue of assumptions (1.2) and
  (1.3), the dominated convergence theorem yields
  \begin{equation}
    \label{eq:fixed-time-convergence-limit}
    \lim_{N\to+\infty}
    \bbE\|S^{(N)}(t)-Z(t)\|_{H_{-s,m}}^2=0,
    \qquad t\geq 0.
  \end{equation}

  On the other hand, using again the Gaussian isometry
  and the boundedness of $\alpha(\cdot)$, we obtain
  \[
    \bbE\|S^{(N)}(t)-S^{(N)}(r)\|_{-s,m}^2
    \leq C_T|t-r|,\qquad t,r\in[0,T],
  \]
  with a constant $C_T>0$ independent of $N$.
  An analogous estimate holds for $Z$.

  Since the processes under consideration are jointly
  Gaussian, denoting
  \(
    R^{(N)}(t):=S^{(N)}(t)-Z(t),
  \)
  we conclude that for any integer $p\geq 2$
  there exists a constant $C_{p,T}>0$ such that
  \begin{equation}
    \label{eq:increment-estimate-approx}
    \bbE\|R^{(N)}(t)-R^{(N)}(r)\|_{H_{-s,m}}^{2p}
    \leq C_{p,T}|t-r|^p,
    \qquad t,r\in[0,T].
  \end{equation}
  It follows from the quantitative version of the
  Kolmogorov continuity theorem that for any
  $\beta\in(0,(p-1)/(2p))$ we have
  \begin{equation}
    \label{eq:holder-estimate-approx}
    \sup_{N\geq 1}
    \bbE\left[
      \sup_{\substack{t,r\in[0,T]\\t\neq r}}
      \frac{\|R^{(N)}(t)-R^{(N)}(r)\|_{-s,m}^2}
      {|t-r|^{2\beta}}
    \right]<+\infty.
  \end{equation}
 From  
  \eqref{eq:fixed-time-convergence-limit} and
  \eqref{eq:increment-estimate-approx} we conclude that
  \[
    \lim_{N\to+\infty}
    \bbE\sup_{t\in[0,T]}
    \|S^{(N)}(t)-Z(t)\|_{-s,m}^2=0.
  \]
 \qed

\bibliographystyle{amsalpha}

\end{document}